\documentclass[11pt,twoside,a4paper]{amsart}

\usepackage[section]{placeins}
\usepackage{bbm}
\usepackage{array}

\usepackage[utf8]{inputenc}
\usepackage[english]{babel}
\usepackage[T1]{fontenc}
\usepackage{lmodern}
\usepackage{geometry}
\usepackage{amssymb,latexsym}
\usepackage{amsmath,amsthm,amsfonts}
\usepackage[mathscr]{euscript}
\usepackage{mathtools}
\usepackage{enumerate}
\usepackage{hyperref}
\usepackage[capitalize,noabbrev,nameinlink]{cleveref}
\usepackage[compress]{natbib}
\setcitestyle{authoryear,circle,citesep={;},aysep={,},yysep={,}}

\usepackage{graphicx}
\usepackage{subfigure}
\usepackage{booktabs}
\usepackage{placeins}
\usepackage{flafter}
\usepackage{algorithm}
\usepackage{algpseudocode}

\usepackage{footnote}

\usepackage{xcolor}
\colorlet{inlinkcolor}{purple!80!black}
\colorlet{exlinkcolor}{purple}
\colorlet{citecolor}{teal}
\hypersetup{colorlinks=true,
 linkcolor=inlinkcolor,
 citecolor=citecolor,
 urlcolor=exlinkcolor,
 linktoc=page,
 breaklinks=true,
 plainpages=false}

\newtheorem{theorem}{Theorem}[section]

\newtheorem{lemma}[theorem]{Lemma}
\newtheorem{corollary}[theorem]{Corollary}
\theoremstyle{definition}
\newtheorem{definition}[theorem]{Definition}

\newtheorem{assumption}{Assumption}
\newtheorem{condition}{Condition}
\theoremstyle{remark}
\newtheorem{remark}[theorem]{Remark}

\crefname{equation}{}{}
\crefname{itemi}{}{}
\crefname{enumi}{}{}
\crefname{assumption}{Assumption}{Assumptions}
\crefname{condition}{Condition}{Conditions}

\numberwithin{equation}{section}

\usepackage{bm}

\def\vx{{\bm{x}}}

\def\calA{{\mathcal{A}}}\def\calB{{\mathcal{B}}}\def\calD{{\mathcal{D}}}
\def\calE{{\mathcal{E}}}\def\calF{{\mathcal{F}}}

\def\calO{{\mathcal{O}}}\def\calP{{\mathcal{P}}}

\def\calV{{\mathcal{V}}}\def\calX{{\mathcal{X}}}
\def\calY{{\mathcal{Y}}}

\def\bbE{{\mathbb{E}}}

\def\bbN{{\mathbb{N}}}\def\bbP{{\mathbb{P}}}
\def\bbQ{{\mathbb{Q}}}\def\bbR{{\mathbb{R}}}

\usepackage{mathrsfs}

\def\scrG{{\mathscr{G}}}\def\scrH{{\mathscr{H}}}
\def\scrL{{\mathscr{L}}}
\def\scrP{{\mathscr{P}}}

\def\scrU{{\mathscr{U}}}

\def\euD{{\EuScript{D}}}

\def\euS{{\EuScript{S}}}
\def\euX{{\EuScript{X}}}

\DeclareMathOperator*{\argmax}{arg\,max}
\DeclareMathOperator*{\argmin}{arg\,min}
\DeclareMathOperator{\sign}{sign}

\ifdefined\GDLCLReview\else\hypersetup{hidelinks}\fi
\ifdefined\GDLCLReview
  \definecolor{WordingInk}{RGB}{193,21,35}
  \newcommand{\wordedit}[1]{{\color{WordingInk}\hypersetup{linkcolor=WordingInk,citecolor=WordingInk}#1}}
\else
  \newcommand{\wordedit}[1]{#1}
\fi
\ifdefined\GDLCLReview
  \definecolor{IntroReviewNavy}{RGB}{25,56,151}
  \newcommand{\introreview}[1]{{\color{IntroReviewNavy}%
    \hypersetup{linkcolor=IntroReviewNavy,citecolor=IntroReviewNavy}#1}}
\else
  \newcommand{\introreview}[1]{#1}
\fi
\ifdefined\GDLCLReview
  \definecolor{PrelimReview}{RGB}{0,124,97}
  \newcommand{\prelimink}{\color{PrelimReview}}
  \newcommand{\prelimedit}[1]{{\prelimink
    \ifmmode\else\hypersetup{linkcolor=PrelimReview,citecolor=PrelimReview}\fi#1}}
\else
  \newcommand{\prelimink}{}
  \newcommand{\prelimedit}[1]{#1}
\fi
\newcommand{\gradbounds}{\prelimedit{\mathbf{G}_1}}
\theoremstyle{remark}
\newtheorem*{optimalityremark}{Remark}
\ifdefined\GDLCLReview
  \definecolor{OptimalityOchre}{RGB}{133,82,0}
  \newcommand{\optimalityink}{\color{OptimalityOchre}}
\else
  \newcommand{\optimalityink}{\color{black}}
\fi
\newenvironment{optimalityrevision}{\optimalityink
  \ifdefined\GDLCLReview
    \hypersetup{linkcolor=OptimalityOchre,citecolor=OptimalityOchre}%
  \fi\ignorespaces}{\par}
\newcommand{\optimalitychange}[1]{{\optimalityink #1}}
\ifdefined\GDLCLReview
  \definecolor{RevisionRed}{RGB}{158,25,50}
  \definecolor{ApplicationBlue}{RGB}{16,72,156}
  \definecolor{IntroductionGreen}{RGB}{0,104,66}
  \definecolor{PrelimOrange}{RGB}{167,66,0}
  \definecolor{OrganizationMagenta}{RGB}{164,13,114}
  \newcommand{\prelimchange}[1]{\textcolor{PrelimOrange}{#1}}
  \definecolor{ContributionsPurple}{RGB}{106,47,145}
  \newcommand{\gdlclrevision}[1]{\textcolor{RevisionRed}{#1}}
  \newcommand{\appblue}{\color{ApplicationBlue}}
\else
  \newcommand{\prelimchange}[1]{#1}
  \newcommand{\gdlclrevision}[1]{#1}
  \newcommand{\appblue}{\color{black}}
\fi
\newcommand{\appchange}[1]{{\appblue #1}}
\newenvironment{apprevision}{\appblue\ignorespaces}{\par}
\definecolor{ExperimentTeal}{RGB}{0,103,117}
\ifdefined\GDLCLReview
  \newcommand{\expteal}{\color{ExperimentTeal}}
\else
  \newcommand{\expteal}{\color{black}}
\fi
\newcommand{\expchange}[1]{{\expteal #1}}
\newenvironment{exprevision}{\expteal\ignorespaces}{\par}
\ifdefined\GDLCLReview
  \definecolor{DensityReview}{RGB}{172,68,0}
  \newcommand{\densityreview}[1]{{\color{DensityReview}#1}}
\else
  \newcommand{\densityreview}[1]{#1}
\fi
\ifdefined\GDLCLReview
  \definecolor{DesignIndigo}{RGB}{64,52,166}
  \newcommand{\designink}{\color{DesignIndigo}}
\else
  \newcommand{\designink}{\color{black}}
\fi
\newcommand{\designchange}[1]{{\designink #1}}
\ifdefined\GDLCLReview
  \definecolor{QuantileWine}{RGB}{141,24,76}
  \newcommand{\quantileink}{\color{QuantileWine}}
\else
  \newcommand{\quantileink}{\color{black}}
\fi
\newcommand{\quantilechange}[1]{{\quantileink #1}}
\ifdefined\GDLCLReview
  \definecolor{LogisticGreen}{RGB}{46,101,22}
  
\else
  
\fi

\ifdefined\GDLCLReview
  \definecolor{FormalViolet}{RGB}{91,39,155}
  \newcommand{\formalink}{\color{FormalViolet}}
\else
  \newcommand{\formalink}{\color{black}}
\fi
\newcommand{\formalchange}[1]{{\formalink #1}}
\ifdefined\GDLCLReview
  \definecolor{RankingOrange}{RGB}{177,71,9}
  \newcommand{\rankingink}{\color{RankingOrange}}
\else
  \newcommand{\rankingink}{\color{black}}
\fi
\newcommand{\rankingchange}[1]{{\rankingink #1}}
\ifdefined\GDLCLReview
  \definecolor{AccuracyBlue}{RGB}{0,78,132}
  \newcommand{\accuracyink}{\color{AccuracyBlue}}
\else
  \newcommand{\accuracyink}{\color{black}}
\fi
\newcommand{\accuracychange}[1]{{\accuracyink #1}}
\hypersetup{
  pdftitle={Gradient-Penalized Deep Learning under Convex Losses: Joint Estimation of Functions and Their Gradients},
  pdfauthor={Yi Xu and Jerry Zhijian Yang}}

\DeclareMathOperator{\pr}{Pr}
\DeclareMathOperator{\vcdim}{\prelimchange{VCdim}}
\DeclareMathOperator{\app}{app}
\DeclareMathOperator{\sta}{sta}

\DeclareMathOperator{\Ber}{Bernoulli}
\DeclareMathOperator{\sigmoid}{sigmoid}

\newcommand{\what}{\widehat}

\begin{document}

\title[Gradient-Penalized Deep Learning under Convex Losses]{%
  \gdlclrevision{Gradient-Penalized Deep Learning under Convex Losses:}\\
  \gdlclrevision{Joint Estimation of Functions and Their Gradients}}

\author{Yi Xu}
\author{Jerry Zhijian Yang}

\makeatletter
\renewcommand{\@setauthors}{%
  \begingroup
  \centering
  \author@andify\authors
  \medskip
  {\normalsize\authors\par}
  \smallskip
  {\small School of Mathematics and Statistics, Wuhan University,
    \texttt{\{yixu.math,zjyang.math\}@whu.edu.cn}\par}
  \medskip
  {\normalsize December 20, 2026\par}
  \endgroup}
\makeatother

\begin{abstract}
\optimalitychange{We propose GDLCL (Gradient-Penalized Deep Learning under Convex Losses) for jointly estimating a function and its gradient. GDLCL penalizes the squared norm of the input gradient and can use unlabeled covariates to estimate the penalty. We establish oracle inequalities for smooth and nonsmooth convex losses and derive joint convergence rates over bounded polynomial sieves exactly representable by deep ReQU networks. For losses with Lipschitz continuous derivatives, a single tuning rule yields the classical nonparametric function rate up to logarithmic factors and a consistent gradient estimator. We recover both rates for conditional quantiles without smoothing the check loss, provided the conditional distribution function satisfies local upper and lower growth conditions. We treat density estimation separately using normalization. In the Gaussian, quantile, logistic and density models studied, the faster function rates match minimax lower bounds up to logarithmic factors, as do the gradient rates at smoothness order two. \wordedit{In paired simulations, penalization reduced gradient error in all 100 runs of the three-dimensional density experiment and in 408 of 480 runs of the supervised logistic regression experiment.}}
\end{abstract}

\keywords{Derivative estimation, Gradient penalty, Semi-supervised learning, Density estimation, Quantile regression, Logistic regression}

\maketitle

\section{Introduction}

\begingroup
\setlength{\emergencystretch}{1.5em}
\ifdefined\GDLCLReview
  \color{IntroductionGreen}
  \hypersetup{linkcolor=IntroductionGreen,citecolor=IntroductionGreen}
\else
  \color{black}
\fi
\par In nonparametric estimation, the gradient of a target function describes how its value changes locally with the inputs. In quantile regression, for example, a partial derivative measures how a conditional quantile varies with one covariate when the others are held fixed. In logistic regression, the corresponding derivative describes a change in conditional log-odds. For a probability density function, the gradient characterizes the direction and magnitude of local variation. Although automatic differentiation provides a convenient way to compute the gradient of a fitted neural network, accurate estimation of the target function does not, in general, guarantee accurate estimation of its gradient.

\par \wordedit{The choice of loss matters even when two losses target the same function. For example, suppose the noise is independent of the covariates and follows a scaled Student's t-distribution with two degrees of freedom. The conditional mean and median coincide, yet the expected squared loss is infinite and the expected absolute loss is finite. Median regression thus offers a useful alternative. Its loss is nonsmooth in the prediction even when the conditional median is smooth in the covariates.}

\par \wordedit{Under squared loss, \citet{ding2024semi} proposed SDORE, a semi-supervised estimator based on deep rectified quadratic unit (ReQU) networks. SDORE uses unlabeled covariates to estimate a first-order Sobolev penalty. With the population penalty, their Theorem~1 gives the classical function rate up to logarithmic factors and bounds the norm of the fitted gradient. Under stronger assumptions and a different choice of regularization parameter and network size, their Theorem~2 establishes gradient consistency with a slower upper bound on the function error. We ask whether, for a broader class of losses, a single tuning rule can yield both the classical function rate and gradient consistency.}

\par \citet{liu2023derivatives} studied derivative estimation using kernel ridge regression, while \citet{kalogridis2022asymptotics} analyzed smoothing splines under nonsmooth losses. For neural networks, \citet{atchade2026pde} obtained near-minimax rates for a regression function and its derivatives using higher-order Sobolev regularization under squared loss. \citet{padilla2021risk} established rates for estimating conditional quantiles with ReLU networks. \introreview{Our objective is a unified theory of joint function and gradient estimation under smooth and nonsmooth convex losses using only first-order gradient regularization.}

\par \introreview{We propose Gradient-Penalized Deep Learning under Convex Losses (GDLCL) for jointly estimating a function and its gradient. GDLCL incorporates first-order gradient regularization into empirical risk minimization with deep ReQU networks. For a given network, the penalty depends only on the covariates. We can therefore estimate it from both labeled and unlabeled data without observing the target derivatives.}

\par \introreview{We establish oracle inequalities for joint estimation under convex losses. For losses with Lipschitz continuous derivatives, a single choice of regularization parameter and network size yields the classical nonparametric function rate up to logarithmic factors and a consistent gradient estimator. Under suitable conditions on the conditional distribution, we obtain the same rates for quantile regression without smoothing the check loss.} \wordedit{Our rate results concern global minimizers over bounded polynomial sieves that deep ReQU networks represent exactly.}
\par
\endgroup

\subsection{Contributions}

\begingroup
\setlength{\emergencystretch}{1.5em}
\ifdefined\GDLCLReview
  \color{ContributionsPurple}
  \hypersetup{linkcolor=ContributionsPurple,citecolor=ContributionsPurple}
\else
  \color{black}
\fi
\begin{enumerate}[(i)]
\item \textbf{Joint estimation under convex losses.}
Our oracle inequalities separate regularization bias, approximation error and sampling error (\cref{lemma:oracle:inequality:bound,lemma:oracle:inequality:lip}). We derive joint rates under bounded subgradient differences and sharper rates for losses with Lipschitz continuous derivatives (\cref{theorem:rate:bound,theorem:rate:lip}). \introreview{In the latter case, a single choice of regularization parameter and sieve size gives the classical function rate up to logarithmic factors and ensures gradient consistency.}

\item \introreview{\textbf{Fast convergence rates under nonsmooth quantile loss.}}
A local lower growth condition on the conditional distribution function gives joint bounds for a conditional quantile and its gradient (\cref{corollary:rate:quantile}). \introreview{An additional local upper growth bound yields the rates for smooth losses without smoothing the check loss (\cref{corollary:rate:quantile:fast}). We require a finite first absolute moment of the noise, but not a finite variance.}

\item \textbf{The role of unlabeled data.}
\introreview{We separate the sampling errors in the empirical loss and the gradient penalty. When labeled and unlabeled covariates share a distribution, additional unlabeled observations reduce the second term in our bounds without changing the leading rate determined by the labeled sample size (\cref{corollary:unlabeled:bound,corollary:unlabeled:lip}).}

\item \textbf{Density estimation and logistic regression.}
\introreview{We exploit normalization to derive joint rates for a density and its gradient (\cref{corollary:rate:density,lemma:density:tangent}). For logistic regression, we derive rates for the conditional log-odds and its gradient, as well as for class probability estimation and excess classification risk, without an additional classification margin condition (\cref{corollary:rate:logit,corollary:logit:classification}).}
\end{enumerate}
\noindent \introreview{\Cref{table:summary} summarizes our upper bounds. For the models in \cref{app:optimality}, we prove that the faster function rates are minimax optimal up to logarithmic factors. The same holds for the gradient rates on classes of smoothness order two.}\par
\endgroup

\begin{table}[ht]
\centering
\caption{\appchange{Upper bounds on expected squared $L^2(\mu_X)$ errors for $g_*\in C^{\varsigma}([0,1]^d)$, $\varsigma\geq2$, up to logarithmic factors. Each row uses the assumptions and tuning in the indicated result.}}
\label{table:summary}
\begingroup
\appblue
\footnotesize
\setlength{\tabcolsep}{3pt}
\renewcommand{\arraystretch}{1.3}
\newcolumntype{L}[1]{>{\raggedright\arraybackslash}p{#1}}
\begin{tabular*}{\textwidth}{@{\extracolsep{\fill}}L{2.65cm}L{4.6cm}ccL{2.25cm}@{}}
\toprule
\textbf{Target} & \textbf{Key condition or argument} & \textbf{Function} & \textbf{Gradient} & \textbf{Result} \\
\midrule
Density & Positive lower bound and normalization
  & $n^{-\frac{2\varsigma}{d+2\varsigma}}$ & $n^{-\frac{\varsigma}{d+2\varsigma}}$ & \cref{corollary:rate:density} \\[3pt]
Conditional quantile & Local lower growth of the conditional CDF
  & $n^{-\frac{\varsigma}{d+\varsigma}}$ & $n^{-\frac{\varsigma}{2(d+\varsigma)}}$ & \cref{corollary:rate:quantile} \\[3pt]
Conditional quantile & Local lower and upper growth of the conditional CDF
  & $n^{-\frac{2\varsigma}{d+2\varsigma}}$ & $n^{-\frac{\varsigma}{d+2\varsigma}}$ & \cref{corollary:rate:quantile:fast} \\[3pt]
Log-odds & Bounded logits and Lipschitz loss derivative
  & $n^{-\frac{2\varsigma}{d+2\varsigma}}$ & $n^{-\frac{\varsigma}{d+2\varsigma}}$ & \cref{corollary:rate:logit} \\
\bottomrule
\end{tabular*}
\par\smallskip
\noindent \optimalitychange{\wordedit{The two quantile rows use the same check loss with different tuning rules. The log-odds row gives rates for the real-valued score and its gradient.}}\par
\endgroup
\end{table}
\FloatBarrier

\subsection{Preliminaries and Notation}

\begingroup
\setlength{\emergencystretch}{1.5em}
\ifdefined\GDLCLReview
  \color{PrelimOrange}
  \hypersetup{linkcolor=PrelimOrange,citecolor=PrelimOrange}
\fi
\par We first introduce some notation for Sobolev spaces. Throughout the theoretical sections, $\calX=[0,1]^d$ and $\mu_X$ denotes the distribution of $X$ on $\calX$. The inner product and squared norm on $L^2(\mu_X)$ are
\begin{equation*}
(u,v)_{L^{2}(\mu_{X})}=\int_{\calX}uv\,d\mu_{X}
\quad\text{and}\quad
\|u\|_{L^{2}(\mu_{X})}^{2}=(u,u)_{L^{2}(\mu_{X})}.
\end{equation*}
\prelimedit{Under \cref{assumption:bounded:score}, the density of $\mu_X$ is bounded above and bounded away from zero.} For $r=1,2$, the weighted Sobolev space $H^r(\mu_X)$ consists of functions in $L^2(\mu_X)$ whose weak partial derivatives through order $r$ also belong to $L^2(\mu_X)$. We take weak derivatives on $(0,1)^d$ and write $D_k$ for differentiation in the $k$th coordinate. \prelimedit{The weighted norm is then equivalent to the norm on $H^r(\calX)$ defined using Lebesgue measure.}

\par For $u,v\in H^1(\mu_X)$, the weighted first-order Sobolev semi-inner product and squared seminorm are
\begin{equation*}
(u,v)_{H^{1}(\mu_{X})}=\int_{\calX}\sum_{k=1}^{d}D_{k}uD_{k}v\,d\mu_{X} \quad\text{and}\quad |u|_{H^{1}(\mu_{X})}^{2}=(u,u)_{H^{1}(\mu_{X})}.
\end{equation*}
Writing $\nabla u=(D_1u,\ldots,D_du)^\top$, we have
\[
(\nabla u,\nabla v)_{L^2(\mu_X)}=(u,v)_{H^1(\mu_X)}
\quad\text{and}\quad
\|\nabla u\|_{L^2(\mu_X)}=|u|_{H^1(\mu_X)}.
\]
We use the following full norms on $H^1(\mu_X)$ and $H^2(\mu_X)$:
\begin{align*}
\|u\|_{H^1(\mu_X)}^2&:=\|u\|_{L^2(\mu_X)}^2+\|\nabla u\|_{L^2(\mu_X)}^2,\\
\|u\|_{H^2(\mu_X)}^2&:=\|u\|_{H^1(\mu_X)}^2+\sum_{j,k=1}^d\|D_jD_ku\|_{L^2(\mu_X)}^2.
\end{align*}

\par For nonnegative quantities, $a\lesssim b$ (or $a=\calO(b)$) means $a\leq Cb$, where $C$ may depend on fixed model and regularity parameters but not on $n,m,N$ or $\beta$. We write $a\asymp b$ if $a\lesssim b$ and $b\lesssim a$. \prelimedit{Write $\ell_t=\log(2et)$ for $t\geq1$. We omit logarithmic factors only in rate summaries that explicitly say so.}

\par We recall two notions from convex analysis; see \citet[Section~23]{Rockafellar2015Convex} and \citet[Section~2.5]{Ruszczynski2006nonlinear} for the finite-dimensional case.
\begin{definition}[Subgradient]\label{def:subgradient}
Let $\scrU$ be a nonempty open convex subset of a real Hilbert space $\scrH$, and let $F:\scrU\to\bbR$ be convex. A continuous linear functional $\xi\in\scrH^*$ is a subgradient of $F$ at $u\in\scrU$ if
\[
 F(v)\geq F(u)+\langle\xi,v-u\rangle_{\scrH^*,\scrH}
 \quad\text{for all }v\in\scrU.
\]
The set of all such subgradients is the subdifferential $\partial F(u)$. We say that $F$ is subdifferentiable at $u$ if $\partial F(u)\ne\varnothing$. For a loss $L(t,y)$, $\partial L(t,y)$ denotes the subdifferential with respect to the prediction $t$. \prelimedit{The penalty instead uses $\nabla g(x)$, the gradient of the fitted function with respect to the input $x$.}
\end{definition}

\begin{remark}[Subgradient and directional derivative]\label{remark:directional}
If $F$ in \cref{def:subgradient} is continuous at $u$, then for every $v\in\scrH$,
\[
 F'(u;v):=\lim_{t\downarrow0}\frac{F(u+tv)-F(u)}{t}
 =\sup_{\xi\in\partial F(u)}\langle\xi,v\rangle_{\scrH^*,\scrH}.
\]
\prelimedit{This follows by applying the Hahn--Banach theorem to the continuous sublinear map $F'(u;\cdot)$; see \citet[Lemma~2.75]{Ruszczynski2006nonlinear} for the finite-dimensional case.}
\end{remark}

\begin{definition}[Deep ReQU neural network]\label{def:dnn}
A deep ReQU neural network $\psi:\bbR^{N_0}\to\bbR^{N_{L+1}}$ is a function of the form
\[
 \psi(x)=T_L\bigl(\varrho(T_{L-1}(\cdots\varrho(T_0(x))\cdots))\bigr),
\]
where the activation $\varrho(t)=(\max\{0,t\})^2$ acts componentwise. For $\ell=0,\ldots,L$, the affine map $T_\ell(x)=A_\ell x+b_\ell$ has $A_\ell\in\bbR^{N_{\ell+1}\times N_\ell}$ and $b_\ell\in\bbR^{N_{\ell+1}}$. We take $N_0=d$ and $N_{L+1}=1$. The depth $L$ is the number of hidden layers, and
\[
 S:=\sum_{\ell=0}^L\bigl(\|A_\ell\|_0+\|b_\ell\|_0\bigr)
\]
\prelimedit{counts all nonzero weights and biases.}
\end{definition}
\endgroup

\begin{definition}[\prelimedit{Space of continuously differentiable functions of order $\varsigma$}]\label{def:continuous}
For $\calX=[0,1]^d$ and an integer $\varsigma\geq1$, let $C^{\varsigma}(\calX)$ be the space of continuous functions on $\calX$ whose partial derivatives through order $\varsigma$ exist on $(0,1)^d$ and extend continuously to $\calX$. We use these extensions to define the derivatives on the boundary. This is a Banach space with norm
\begin{equation*}
\|g\|_{C^{\varsigma}(\calX)}:=\max_{\|\alpha\|_{1}\leq\varsigma}\sup_{x\in\calX}|D^{\alpha}g(x)|,
\end{equation*}
where $D^{\alpha}=D_{1}^{\alpha_{1}}\cdots D_{d}^{\alpha_{d}}$ with multi-index $\alpha=(\alpha_{1},\ldots,\alpha_{d})^{T}\in\bbN_{0}^{d}$. \prelimedit{See \citet{Adam2003Sobolev}.}
\end{definition}

\begingroup
\setlength{\emergencystretch}{1.5em}
\ifdefined\GDLCLReview
  \color{PrelimOrange}
  \hypersetup{linkcolor=PrelimOrange,citecolor=PrelimOrange}
\fi
\begin{definition}[VC-dimension]\label{def:vcdim}
Let $\scrG$ be a nonempty class of functions from $\calX$ to $\{-1,1\}$. For a nonnegative integer $\ell$, the growth function of $\scrG$ is
\begin{equation*}
\Pi_{\scrG}(\ell)=\max_{\{x_{i}\}_{i=1}^{\ell}\subseteq\calX}\big|\{(g(x_{1}),\ldots,g(x_{\ell})):g\in\scrG\}\big|.
\end{equation*}
The class $\scrG$ shatters a set of $\ell$ points if it realizes all $2^\ell$ possible labelings on that set. Its Vapnik--Chervonenkis dimension is
\[
 \vcdim(\scrG):=\sup\{\ell\in\bbN_0:\Pi_{\scrG}(\ell)=2^\ell\},
\]
which may be infinite. For a real-valued function class $\scrG$, we use $\vcdim(\scrG)$ to denote the VC dimension of its subgraph class:
\[
 \vcdim(\scrG):=\vcdim\bigl(\{(x,t)\mapsto\sign(g(x)-t):g\in\scrG\}\bigr),
 \quad (x,t)\in\calX\times\bbR,
\]
where $\sign(z)=1$ for $z>0$ and $-1$ otherwise. See \citet[Sections~3.2, 3.3 and 11.2]{Anthony1999neural}.
\end{definition}

\par For a hypothesis class $\scrG\subseteq H^1(\mu_X)$, let $D_k\scrG=\{D_kg:g\in\scrG\}$ be the class of first partial derivatives in coordinate $k$. We write
\[
 \vcdim(\nabla\scrG):=\max_{1\leq k\leq d}\vcdim(D_k\scrG).
\]
For pointwise evaluations, we fix measurable representatives of the functions and their weak derivatives, respecting the stated bounds. For polynomials we use their classical derivatives.

\begin{assumption}[Controlled smooth extension]\label{assumption:smooth:extension}
For the rate results with integer smoothness $\varsigma\geq2$, assume that $g_*$ is the restriction to $\calX$ of a compactly supported function $\widetilde g_*\in C^\varsigma(\bbR^d)$ with $\|\widetilde g_*\|_{C^\varsigma(\bbR^d)}\leq C_{\mathrm{ext}}$, where $C_{\mathrm{ext}}$ is independent of $n,m$ and $N$. We use this extension in \cref{lemma:polynomial:approximation}.
\end{assumption}

\begin{definition}[Polynomial sieve]\label{def:polynomial:sieve}
For an integer $N\geq1$, let $\Pi_N^d$ be the space of $d$-variate polynomials of total degree at most $N$:
\[
\Pi_N^d:=\operatorname{span}\{x^\alpha:\alpha\in\bbN_0^d,\ \|\alpha\|_1\leq N\},
\qquad D_N:=\dim(\Pi_N^d)=\binom{N+d}{d}.
\]
Here $x^\alpha=\prod_{k=1}^d x_k^{\alpha_k}$. Fix $G_0>0$ and $G_{1,k}>0$ for $1\leq k\leq d$. \prelimedit{Write $\mathbf{G}_1=(G_{1,1},\ldots,G_{1,d})^\top$ for the vector of derivative bounds and $G_1=\|\mathbf{G}_1\|_2$ for its Euclidean norm. Define}
\[
\scrP_N(G_0,\gradbounds):=\left\{p\in\Pi_N^d:
\|p\|_{L^\infty(\calX)}\leq G_0,
\ \|D_kp\|_{L^\infty(\calX)}\leq G_{1,k},\ 1\leq k\leq d\right\}.
\]
This sieve is a closed convex subset of $\Pi_N^d$. Each of its elements can be represented exactly by a ReQU network~\citep[Theorem~3.1]{li2019better}.
\end{definition}
\endgroup

\enlargethispage{\baselineskip}
\subsection{Organization}

\begingroup
\ifdefined\GDLCLReview
  \color{OrganizationMagenta}
  \hypersetup{linkcolor=OrganizationMagenta}
  \definecolor{RoadmapReview}{RGB}{26,95,185}
  \def\roadmapedit#1{{\color{RoadmapReview}\hypersetup{linkcolor=RoadmapReview}#1}}
\else
  \def\roadmapedit#1{#1}
\fi
\par \Cref{section:regularized:estimator} introduces the GDLCL estimator.
\roadmapedit{\Cref{section:analysis} establishes oracle inequalities for general hypothesis classes and uses them to derive joint convergence rates for a function and its gradient over bounded polynomial sieves.}
\Cref{section:applications} studies three applications of GDLCL: density estimation, quantile regression, and logistic regression.
\roadmapedit{\Cref{section:numerical} examines how gradient penalization and unlabeled data affect estimation accuracy and explores the use of estimated gradients for variable ranking.}
\Cref{section:conclusion} summarizes our main findings and discusses several open questions.
\roadmapedit{The appendices provide additional definitions, auxiliary lemmas, and proofs. \Cref{app:optimality} gives minimax lower bounds, and \cref{app:experiments} presents experimental details and supplementary results.}\par
\endgroup

\section{Gradient-Penalized Deep Learning}\label{section:regularized:estimator}

\par Let $\calX=[0,1]^{d}$ be the covariate space, and let $\calY\subseteq\bbR$ be the set of labels. Let $\mu$ be a joint probability measure on $\calX\times\calY$ and denote by $\mu_{X}$ the marginal distribution on $\calX$. In the context of supervised learning, we consider a measurable loss function $L:\bbR\times\calY\rightarrow\bbR$, $(g(x),y)\mapsto L(g(x),y)$, whose expectation is finite for the candidates under consideration. Then the population supervised risk of a function $g:\calX\rightarrow\bbR$ is defined as
\begin{equation}\label{eq:population:risk:supervised}
R(g)=\bbE_{(X,Y)\sim\mu}\big[L(g(X),Y)\big].
\end{equation}
For unsupervised learning, let $I\subseteq\bbR$ be the prediction domain and let $L:I\rightarrow\bbR$ be a measurable loss. For a measurable function $g:\calX\rightarrow I$ with finite risk, define
\begin{equation}\label{eq:population:risk:unsupervised}
R(g)=\bbE_{X\sim\mu_{X}}\big[L(g(X))\big].
\end{equation}
Let $\scrL(\calX)$ denote the set of all measurable functions from $\calX$ to $\bbR$. For either risk, choose an application-specific feasible class $\calA\subseteq\scrL(\calX)$ on which the loss is defined and the risk is finite. In supervised learning, $\calA$ may be the full class of finite-risk measurable predictors. For density estimation with $L(t)=-\log t$, it consists of positive densities satisfying $\int_{\calX}g(x)\,dx=1$ and having finite cross-entropy risk. Assuming the minimum is attained, the Bayes decision function is any minimizer
\begin{equation}\label{eq:Bayes}
g_{*}\in\argmin_{g\in\calA}R(g).
\end{equation}
\wordedit{We estimate the population risk by its empirical average~\citep{Geer2009Empirical,mohri2018foundations,Bach2023learning}. Given $n$ independent labeled observations $\{(X_{i},Y_{i})\}_{i=1}^{n}$ from $\mu$, empirical risk minimization takes the form}
\begin{equation*}
\min_{g\in\scrG}\frac{1}{n}\sum_{i=1}^{n}L(g(X_{i}),Y_{i}),
\end{equation*}
\wordedit{where $\scrG\subseteq\calA$ is the hypothesis class. For an unlabeled sample $\{X_{i}\}_{i=1}^{n}$ drawn independently from $\mu_X$, the corresponding problem is}
\begin{equation*}
\min_{g\in\scrG}\frac{1}{n}\sum_{i=1}^{n}L(g(X_{i})).
\end{equation*}

\par \wordedit{The partial derivatives of $g_*$ describe how it varies with each covariate. To estimate $g_*$ and its gradient jointly, we add a gradient penalty to the population risk:}
\begin{equation}
R^{\beta}(g)=R(g)+\frac{\beta}{2}\|\nabla g\|_{L^{2}(\mu_{X})}^{2},
\end{equation}
where $\beta>0$ is the regularization parameter. For a supervised learning task, we construct an extended data sample as $\euS=\{(X_{i},Y_{i})\}_{i=1}^{n}\cup\{X_{i}\}_{i=n+1}^{m}$, where $m\geq n$ and $\{X_{i}\}_{i=n+1}^{m}$ are sampled i.i.d. from $\mu_{X}$, independently of the complete labeled sample $\{(X_{i},Y_{i})\}_{i=1}^{n}$. We then define the empirical supervised risk with data-driven regularization as
\begin{equation*}
\what{R}_{\euS}^{\beta}(g)=\frac{1}{n}\sum_{i=1}^{n}L(g(X_{i}),Y_{i})+\frac{\beta}{2m}\sum_{i=1}^{m}\sum_{k=1}^{d}|D_{k}g(X_{i})|^{2}.
\end{equation*}
For later use, write
\[
\|h\|_n^2:=\frac1n\sum_{i=1}^n h(X_i)^2,
\qquad
\|\nabla h\|_m^2:=\frac1m\sum_{i=1}^m\|\nabla h(X_i)\|_2^2.
\]
Then the regularized empirical estimator is defined as
\begin{equation}\label{eq:empirical:risk:SemiSL}
\what{g}_{\euS}^{\beta}\in\argmin_{g\in\scrG}\what{R}_{\euS}^{\beta}(g).
\end{equation}
\wordedit{In \cref{eq:empirical:risk:SemiSL}, the labeled observations determine the empirical loss, while all $m$ covariates contribute to the gradient penalty.}

\par \wordedit{For an unlabeled sample $\euS=\{X_{i}\}_{i=1}^{n}$, the regularized estimator is}
\begin{equation}\label{eq:empirical:risk:unsupervised}
\what{g}_{\euS}^{\beta}\in\argmin_{g\in\scrG}\what{R}_{\euS}^{\beta}(g),
\end{equation}
where $\what{R}_{\euS}^{\beta}(g)=\frac{1}{n}\sum_{i=1}^{n}L(g(X_{i}))+\frac{\beta}{2n}\sum_{i=1}^{n}\sum_{k=1}^{d}|D_{k}g(X_{i})|^{2}$.

\section{Main Results}\label{section:analysis}

\par \wordedit{We state the oracle inequalities for supervised pointwise losses. For unsupervised problems, the score-centering and empirical-process arguments depend on the model. \Cref{section:app:density} gives both arguments for the normalized density likelihood.}

\begin{assumption}[Regularity of Bayes decision function]\label{assumption:regularity:bayes}
The target $g_{*}$ under consideration---the Bayes decision function in the supervised applications and the true density in the density application---belongs to $H^{2}(\calX)$, and its normal trace satisfies $\nabla g_{*}\cdot\bm{n}=0$ a.e. on $\partial\calX$, where $\bm{n}$ is the unit outward normal. This is a technical boundary condition used in the weighted integration-by-parts step.
\end{assumption}

\par \wordedit{The homogeneous Neumann condition in \cref{assumption:regularity:bayes} eliminates the boundary term in Green's formula.}

\begin{assumption}[Regular design density]\label{assumption:bounded:score}
Let $p$ be the density of $\mu_X$ with respect to Lebesgue measure. Assume $p\in W^{1,\infty}(\calX)$ and that constants $0<p_{\min}\leq p_{\max}<\infty$ exist with $p_{\min}\leq p(x)\leq p_{\max}$ a.e. on $\calX$. Consequently, $\nabla\log p\in L^{\infty}(\calX)$ and the weighted and unweighted Sobolev norms through order two are equivalent.
\end{assumption}

\begin{assumption}[Upper-bounded hypothesis]\label{assumption:boundedness:hypothesis}
There exist constants $G_{0}\geq1$, $G_{1,k}>0$, and a fixed margin $\eta>0$ such that $\|g_{*}\|_{L^{\infty}(\calX)}\leq G_{0}-\eta$ and $\|D_{k}g_{*}\|_{L^{\infty}(\calX)}\leq G_{1,k}-\eta$ for each $1\leq k\leq d$. Every $g\in\scrG$ satisfies $\|g\|_{L^{\infty}(\calX)}\leq G_{0}$ and $\|D_{k}g\|_{L^{\infty}(\calX)}\leq G_{1,k}$. The strict margin ensures that sufficiently accurate simultaneous polynomial approximants belong to the bounded sieve.
\end{assumption}

\par \wordedit{For bounded responses, classical least-squares procedures can enforce an output bound by truncation~\citep{gyorfi2002distribution}. We also bound each partial derivative and require the target to lie strictly within the prescribed bounds.} \prelimedit{In the notation of \cref{def:polynomial:sieve}, $G_1^2=\|\mathbf{G}_1\|_2^2=\sum_{k=1}^d G_{1,k}^2$ bounds the squared gradient norm of both the target and every $g\in\scrG$.}

\begin{assumption}[Convexity of hypothesis class]\label{assumption:convexity:hypothesis}
The hypothesis class $\scrG$ is nonempty, closed, and convex in its finite-dimensional ambient space. The empirical objective is proper and continuous on $\scrG$ and attains its minimum there; throughout, $\what g_{\euS}^{\beta}$ denotes a measurable global-minimizer selection.
\end{assumption}

\par \wordedit{The oracle inequalities follow by comparing a global minimizer with a fixed candidate. For the rate results, we use the bounded polynomial sieve $\scrP_N(G_0,\gradbounds)$ in \cref{def:polynomial:sieve}. This class is convex in function space, and each of its elements has an exact ReQU representation.}

\begin{condition}\label{condition:loss}
Consider the following conditions on the loss and risk:
\begin{enumerate}[(i)]
\item\label{item:condition:convex} (Quadratic-margin condition) For each $y\in\calY$, the loss $L(\cdot,y)$ is convex, and the population risk $R$ defined in \cref{eq:population:risk:supervised,eq:population:risk:unsupervised} is convex. Further, there exists a constant $\kappa>0$ such that
\begin{equation*}
R(g)\geq R(g_{*})+\kappa\|g-g_{*}\|_{L^{2}(\mu_{X})}^{2},\quad\text{for each}~g\in\scrG.
\end{equation*}
\item\label{item:condition:subgaussian} (Centered measurable score) There exists a fixed measurable selection $\xi_{*}(X,Y)\in\partial L(g_{*}(X),Y)$ such that $\bbE[\xi_{*}|X]=0$ and $\xi_{*}$ is $\sigma^{2}$-sub-Gaussian conditional on $X$ for some constant $\sigma>0$, that is,
\begin{equation*}
\bbE[\exp(\lambda\xi_*)|X]\leq\exp\Big(\frac{\sigma^{2} \lambda^{2}}{2}\Big),\quad\text{for each}~\lambda\in\bbR.
\end{equation*}
\item\label{item:condition:bound} (Bounded subgradient differences) There exists a constant $M>0$ possibly depending on $G_{0}$, such that $\sup_{s_{1}\in\partial L(t_{1},y),\,s_{2}\in\partial L(t_{2},y)}|s_{1}-s_{2}|\leq M$ for each $|t_{1}|,|t_{2}|\leq G_{0}$ and $y\in\calY$.
\item\label{item:condition:lip} \prelimedit{(Lipschitz derivative) There exists a constant $\gamma>0$, possibly depending on $G_0$, such that}
$\sup_{s_{1}\in\partial L(t_{1},y),\,s_{2}\in\partial L(t_{2},y)}|s_{1}-s_{2}|\leq\gamma|t_{1}-t_{2}|$ for each $|t_{1}|,|t_{2}|\leq G_{0}$ and $y\in\calY$.
\end{enumerate}
\end{condition}

\begin{remark}
\wordedit{For an unsupervised pointwise loss, we omit the labels in parts~(\ref{item:condition:subgaussian})--(\ref{item:condition:lip}) of \cref{condition:loss} and check score centering under the sampling distribution. For normalized densities, see \cref{lemma:density:tangent}.}
\end{remark}

\begin{remark}
\wordedit{A proper convex functional $R$ is} $(2\kappa)$-strongly convex if, for every $g_{1},g_{2}$ in its domain and every $\zeta\in\partial R(g_{2})$,
\begin{equation*}
R(g_{1})\geq R(g_{2})+(\zeta,g_{1}-g_{2})_{L^{2}(\mu_{X})}+\kappa\|g_{1}-g_{2}\|_{L^{2}(\mu_{X})}^{2}.
\end{equation*}
If $0\in\partial R(g_{*})$, choosing $g_{2}=g_{*}$ and $\zeta=0$ yields \cref{item:condition:convex}. The quadratic-margin condition at $g_*$ is weaker than global strong convexity.
\end{remark}

\begin{remark}
\wordedit{The score bound in \cref{condition:loss}(\ref{item:condition:subgaussian}) depends on both the loss and the conditional distribution of $Y$ given $X$; see \cref{section:applications}.}
\end{remark}

\begin{remark}
\wordedit{In \cref{condition:loss}, the Lipschitz property in part~(\ref{item:condition:lip}) implies the bound in part~(\ref{item:condition:bound}) because}
\[
\sup_{s_1\in\partial L(t_1,y),\,s_2\in\partial L(t_2,y)}|s_1-s_2|
\leq2G_0\gamma
\]
for each $|t_{1}|,|t_{2}|\leq G_{0}$ and $y\in\calY$.
\end{remark}

\par \wordedit{Our first oracle inequality covers losses with bounded subgradient differences.}

\begin{lemma}[Oracle inequality]\label{lemma:oracle:inequality:bound}
Suppose \cref{assumption:regularity:bayes,assumption:bounded:score,assumption:boundedness:hypothesis,assumption:convexity:hypothesis} hold and conditions \cref{item:condition:convex}, \cref{item:condition:subgaussian} and \cref{item:condition:bound} in \cref{condition:loss} are met. Let $g_{*}$ be the Bayes decision function defined as \cref{eq:Bayes}, and let $\what{g}_{\euS}^{\beta}$ be a global minimizer in \cref{eq:empirical:risk:SemiSL}. Assume $0<\beta\leq1$, $n\geq\vcdim(\scrG)\vee1$, and $m\geq\vcdim(\nabla\scrG)\vee1$. Then it follows that
\begin{align*}
\bbE_{\euS}\Big[\|\what{g}_{\euS}^{\beta}-g_{*}\|_{L^{2}(\mu_{X})}^{2}\Big]
&\lesssim\frac{\alpha\beta^{2}}{\kappa}+\frac{1}{\kappa}\Big(\calE_{1,\beta}^{\app}+\calE_{1}^{\sta}\Big), \\
\bbE_{\euS}\Big[\|\nabla(\what{g}_{\euS}^{\beta}-g_{*})\|_{L^{2}(\mu_{X})}^{2}\Big]
&\lesssim\alpha\beta+\frac{1}{\beta}\Big(\calE_{1,\beta}^{\app}+\calE_{1}^{\sta}\Big),
\end{align*}
where the constants $\alpha$ and $A_{*}$, approximation error $\calE_{1,\beta}^{\app}$ and statistical error $\calE_{1}^{\sta}$ are defined as
\begin{align*}
\alpha&=\frac{1}{\kappa}\|\Delta g_{*}\|_{L^{2}(\mu_{X})}^{2}+\frac{1}{\kappa}\|\nabla g_{*}\cdot\nabla(\log p)\|_{L^{2}(\mu_{X})}^{2}+G_{1}^{2}, \\
A_{*}&=\|\Delta g_{*}+\nabla g_{*}\cdot\nabla(\log p)\|_{L^{2}(\mu_{X})}, \\
\calE_{1,\beta}^{\app}&=\inf_{g\in\scrG}\Big\{M\|g-g_{*}\|_{L^{2}(\mu_{X})}+\beta A_{*}\|g-g_{*}\|_{L^{2}(\mu_{X})}+\beta\|\nabla(g-g_{*})\|_{L^{2}(\mu_{X})}^{2}\Big\}, \\
\calE_{1}^{\sta}&=\Big((1+\kappa^{-1})\sigma^{2}+G_{0}^{2}+G_{0}M\Big)\frac{(\vcdim(\scrG)\vee1)\prelimedit{\ell_n}}{n}\\
&\quad{}+G_{1}^{2}\frac{(\vcdim(\nabla\scrG)\vee1)\prelimedit{\ell_m}}{m}.
\end{align*}
\end{lemma}

\par \wordedit{\Cref{lemma:oracle:inequality:bound} bounds the expected squared $L^2(\mu_X)$ errors of the fitted function and its gradient. The bounds separate regularization bias, approximation error and sampling error.}

\par \wordedit{The two sampling terms arise from estimating the loss with $n$ labeled pairs and the penalty with all $m$ covariates. Their sizes depend on the complexities of the function and derivative classes, respectively. For polynomial sieves, both complexities admit upper bounds of the same order.}

\par For a fixed class, the two remainders scale as complexity divided by sample size, up to logarithmic factors. For the growing sieves below, the complexity is itself sample-size dependent.

\par We now specialize the oracle inequality to the explicit convex ReQU-representable polynomial sieve in \cref{def:polynomial:sieve}.

\begin{theorem}[Convergence rates]\label{theorem:rate:bound}
Suppose \cref{assumption:regularity:bayes,assumption:bounded:score,assumption:boundedness:hypothesis,assumption:convexity:hypothesis,assumption:smooth:extension} hold and conditions \cref{item:condition:convex}, \cref{item:condition:subgaussian} and \cref{item:condition:bound} in \cref{condition:loss} are met. Let $g_{*}\in C^{\varsigma}(\calX)$ with integer $\varsigma\geq2$. For all sufficiently large $n$, choose an integer $N\asymp n^{1/(d+\varsigma)}$, set $\scrG=\scrP_N(G_0,\gradbounds)$, and take $\beta\asymp n^{-\varsigma/[2(d+\varsigma)]}$. Assume the sample sizes satisfy the finite-dimensional requirements of \cref{lemma:oracle:inequality:bound}. Then
\begin{align*}
\bbE_{\euS}\Big[\|\what{g}_{\euS}^{\beta}-g_{*}\|_{L^{2}(\mu_{X})}^{2}\Big]
&\mathrel{\prelimedit{\lesssim}}\prelimedit{n^{-\frac{\varsigma}{d+\varsigma}}\ell_n+n^{\frac{d}{d+\varsigma}}m^{-1}\ell_m}, \\
\bbE_{\euS}\Big[\|\nabla(\what{g}_{\euS}^{\beta}-g_{*})\|_{L^{2}(\mu_{X})}^{2}\Big]
&\mathrel{\prelimedit{\lesssim}}\prelimedit{n^{-\frac{\varsigma}{2(d+\varsigma)}}\ell_n+n^{\frac{2d+\varsigma}{2(d+\varsigma)}}m^{-1}\ell_m}.
\end{align*}
\end{theorem}

\begin{optimalityrevision}
\begin{optimalityremark}[What the general bound implies]
In \cref{theorem:rate:bound} the approximation term is linear in the function error. \prelimedit{Balancing $N^{-\varsigma}$ against $N^d/n$ gives the polynomial exponent in the function bound,} and taking $\beta^2\asymp N^{-\varsigma}$ balances the leading terms in the gradient bound. \wordedit{For the same check loss, \cref{corollary:rate:quantile:fast} gives faster rates under an additional upper growth condition on the conditional distribution function.}
\end{optimalityremark}
\end{optimalityrevision}

\begin{corollary}[Absorption of the penalty-estimation term, bounded case]\label{corollary:unlabeled:bound}
Under the conditions of \cref{theorem:rate:bound}, \prelimedit{we have $m\geq n$ by construction and hence}
\begin{align*}
\bbE_{\euS}\Big[\|\what{g}_{\euS}^{\beta}-g_{*}\|_{L^{2}(\mu_{X})}^{2}\Big]
&\mathrel{\prelimedit{\lesssim}}\prelimedit{n^{-\frac{\varsigma}{d+\varsigma}}\ell_n},\\
\bbE_{\euS}\Big[\|\nabla(\what{g}_{\euS}^{\beta}-g_{*})\|_{L^{2}(\mu_{X})}^{2}\Big]
&\mathrel{\prelimedit{\lesssim}}\prelimedit{n^{-\frac{\varsigma}{2(d+\varsigma)}}\ell_n}.
\end{align*}
Thus the penalty-estimation components are absorbed into the corresponding labeled-sample rates. Here $m-n$ is the number of additional unlabeled covariates.
\end{corollary}

\par Replacing bounded subgradient differences by the Lipschitz condition yields a sharper oracle inequality. We assume conditions \cref{item:condition:convex}, \cref{item:condition:subgaussian} and \cref{item:condition:lip} of \cref{condition:loss}.

\begin{lemma}[Oracle inequality]\label{lemma:oracle:inequality:lip}
Suppose \cref{assumption:regularity:bayes,assumption:bounded:score,assumption:boundedness:hypothesis,assumption:convexity:hypothesis} hold and conditions \cref{item:condition:convex}, \cref{item:condition:subgaussian} and \cref{item:condition:lip} in \cref{condition:loss} are met. Let $\what{g}_{\euS}^{\beta}$ be a global minimizer in \cref{eq:empirical:risk:SemiSL}. Assume $0<\beta\leq1$, $n\geq\vcdim(\scrG)\vee1$, and $m\geq\vcdim(\nabla\scrG)\vee1$. Then it follows that
\begin{align*}
\bbE_{\euS}\Big[\|\what{g}_{\euS}^{\beta}-g_{*}\|_{L^{2}(\mu_{X})}^{2}\Big]
&\lesssim\frac{\alpha\beta^{2}}{\kappa}+\frac{1}{\kappa}\Big(\calE_{2,\beta}^{\app}+\calE_{2}^{\sta}\Big), \\
\bbE_{\euS}\Big[\|\nabla(\what{g}_{\euS}^{\beta}-g_{*})\|_{L^{2}(\mu_{X})}^{2}\Big]
&\lesssim\alpha\beta+\frac{1}{\beta}\Big(\calE_{2,\beta}^{\app}+\calE_{2}^{\sta}\Big),
\end{align*}
where the constants $\alpha$ and $A_{*}$, the approximation error $\calE_{2,\beta}^{\app}$ and statistical error $\calE_{2}^{\sta}$ are defined as
\begin{align*}
\alpha&=\frac{1}{\kappa}\|\Delta g_{*}\|_{L^{2}(\mu_{X})}^{2}+\frac{1}{\kappa}\|\nabla g_{*}\cdot\nabla(\log p)\|_{L^{2}(\mu_{X})}^{2}+G_{1}^{2}, \\
A_{*}&=\|\Delta g_{*}+\nabla g_{*}\cdot\nabla(\log p)\|_{L^{2}(\mu_{X})}, \\
\calE_{2,\beta}^{\app}&=\inf_{g\in\scrG}\Big\{\gamma\|g-g_{*}\|_{L^{2}(\mu_{X})}^{2}+\beta A_{*}\|g-g_{*}\|_{L^{2}(\mu_{X})}+\beta\|\nabla(g-g_{*})\|_{L^{2}(\mu_{X})}^{2}\Big\}, \\
\calE_{2}^{\sta}&=\Big((1+\kappa^{-1})\sigma^{2}+(1+\gamma)G_{0}^{2}\Big)\frac{(\vcdim(\scrG)\vee1)\prelimedit{\ell_n}}{n}\\
&\quad{}+G_{1}^{2}\frac{(\vcdim(\nabla\scrG)\vee1)\prelimedit{\ell_m}}{m}.
\end{align*}
\end{lemma}

\par The Lipschitz condition changes the leading approximation term from $M\|g-g_*\|_{L^2(\mu_X)}$ to $\gamma\|g-g_*\|_{L^2(\mu_X)}^2$. This follows from the quadratic upper bound on the loss remainder. The mixed term $\beta A_*\|g-g_*\|_{L^2(\mu_X)}$ comes from the gradient-penalty comparison and is no larger in order under the choices below. Balancing these terms with the statistical remainder gives the faster rates in the next theorem.

\begin{theorem}[Convergence rates]\label{theorem:rate:lip}
Suppose \cref{assumption:regularity:bayes,assumption:bounded:score,assumption:boundedness:hypothesis,assumption:convexity:hypothesis,assumption:smooth:extension} hold and conditions \cref{item:condition:convex}, \cref{item:condition:subgaussian} and \cref{item:condition:lip} in \cref{condition:loss} are met. Let $g_{*}\in C^{\varsigma}(\calX)$ with integer $\varsigma\geq2$. For all sufficiently large $n$, choose an integer $N\asymp n^{1/(d+2\varsigma)}$, set $\scrG=\scrP_N(G_0,\gradbounds)$, and take $\beta\asymp n^{-\varsigma/(d+2\varsigma)}$. Assume the sample sizes satisfy the finite-dimensional requirements of \cref{lemma:oracle:inequality:lip}. Then
\begin{align*}
\bbE_{\euS}\Big[\|\what{g}_{\euS}^{\beta}-g_{*}\|_{L^{2}(\mu_{X})}^{2}\Big]
&\mathrel{\prelimedit{\lesssim}}\prelimedit{n^{-\frac{2\varsigma}{d+2\varsigma}}\ell_n+n^{\frac{d}{d+2\varsigma}}m^{-1}\ell_m}, \\
\bbE_{\euS}\Big[\|\nabla(\what{g}_{\euS}^{\beta}-g_{*})\|_{L^{2}(\mu_{X})}^{2}\Big]
&\mathrel{\prelimedit{\lesssim}}\prelimedit{n^{-\frac{\varsigma}{d+2\varsigma}}\ell_n+n^{\frac{d+\varsigma}{d+2\varsigma}}m^{-1}\ell_m}.
\end{align*}
\end{theorem}

\begin{optimalityrevision}
\begin{optimalityremark}[Rate optimality for the function and its gradient]
\wordedit{For $m\geq n$, we compare the exponents in \cref{theorem:rate:lip} with those of \citet{stone1982optimal}. Squaring the classical $L^2$ rates for the function and its first derivatives gives the following benchmarks:}
\[
 n^{-2\varsigma/(d+2\varsigma)}
 \qquad\text{and}\qquad
 n^{-2(\varsigma-1)/(d+2\varsigma)}.
\]
\wordedit{For Gaussian regression under squared loss, \cref{app:optimality} establishes the corresponding lower bounds on expected squared error under our smoothness and boundary conditions, even with additional unlabeled covariates. In this model the function rate is minimax optimal up to logarithmic factors. The gradient exponent $\varsigma/(d+2\varsigma)$ matches the second benchmark when $\varsigma=2$. For $\varsigma>2$, the gap of $(\varsigma-2)/(d+2\varsigma)$ leaves the sharpness of the gradient bound open.}
\end{optimalityremark}
\end{optimalityrevision}

\begin{corollary}[Absorption of the penalty-estimation term, Lipschitz case]\label{corollary:unlabeled:lip}
Under the conditions of \cref{theorem:rate:lip}, \prelimedit{we have $m\geq n$ by construction and hence}
\begin{align*}
\bbE_{\euS}\Big[\|\what{g}_{\euS}^{\beta}-g_{*}\|_{L^{2}(\mu_{X})}^{2}\Big]
&\mathrel{\prelimedit{\lesssim}}\prelimedit{n^{-\frac{2\varsigma}{d+2\varsigma}}\ell_n},\\
\bbE_{\euS}\Big[\|\nabla(\what{g}_{\euS}^{\beta}-g_{*})\|_{L^{2}(\mu_{X})}^{2}\Big]
&\mathrel{\prelimedit{\lesssim}}\prelimedit{n^{-\frac{\varsigma}{d+2\varsigma}}\ell_n}.
\end{align*}
\wordedit{Both penalty-estimation terms are absorbed into the labeled-sample bounds, so increasing $m$ leaves the leading exponents in $n$ unchanged.}
\end{corollary}

\section{Applications}\label{section:applications}

\begin{apprevision}
\wordedit{In density estimation, normalization centers the likelihood score along admissible directions. In quantile regression, local growth of the conditional distribution function lets us apply \cref{theorem:rate:bound} to the nonsmooth check loss. In logistic regression, we use the log-odds bound from \cref{theorem:rate:lip} to control probability estimation and classification errors.}
\end{apprevision}

\subsection{Density Estimation}\label{section:app:density}

\begin{apprevision}
\par Let $\euS=\{X_i\}_{i=1}^n$ be i.i.d.\ draws from $\mu_X$ on $\calX=[0,1]^d$. We seek to estimate its Lebesgue density $g_*$~\citep{Wasserman2006all}, assumed bounded above and bounded away from zero. Consider the class of positive densities with finite cross-entropy:
\[
\calD=\left\{g:\calX\to(0,\infty)\ \text{measurable}:
\int_{\calX}g(x)\,dx=1,\quad \bbE_{\mu_X}|\log g(X)|<\infty\right\}.
\]
For a candidate class $\scrG\subseteq\calD$, a maximum likelihood estimator~\citep{Geer2009Empirical}, when it exists, satisfies
\begin{equation*}
\what{g}_{\euS}\in\argmax_{g\in\scrG}\frac{1}{n}\sum_{i=1}^{n}\log g(X_{i}),
\end{equation*}
and the corresponding population risk is
\begin{equation*}
R_{0}(g)=\bbE_{X\sim\mu_{X}}\big[-\log g(X)\big].
\end{equation*}
The true density belongs to $\calD$ and minimizes $R_0$ over this class:
\begin{equation}\label{eq:bayes:density}
g_{*}\in\argmin_{g\in\calD}R_{0}(g).
\end{equation}
\end{apprevision}

\par \appchange{To estimate both $g_*$ and $\nabla g_*$, we restrict $\scrG$ to continuously differentiable densities and penalize the squared norm of the input gradient:}
\begin{equation*}
R^{\beta}(g)=R_{0}(g)
+\frac{\beta}{2}\|\nabla g\|_{L^{2}(\mu_{X})}^{2}.
\end{equation*}
Consequently, the regularized empirical risk minimizer based on $\euS$ is defined as
\begin{equation}\label{eq:rerm:density}
\what{g}_{\euS}^{\beta}\in\argmin_{g\in\scrG}
\left\{-\frac{1}{n}\sum_{i=1}^{n}\log g(X_{i})
+\frac{\beta}{2n}\sum_{i=1}^{n}\sum_{k=1}^{d}|D_{k}g(X_{i})|^{2}\right\},
\end{equation}
where the normalization is built into the hypothesis class.

\subsubsection{Convergence Rate Analysis}

\begin{apprevision}
\par Here the design density $p$ in \cref{assumption:bounded:score} is $g_*$ itself. For continuous $g_*$, its almost-everywhere lower bound holds everywhere on $\calX$. We specify the bound used to construct the density sieve below.
\end{apprevision}

\begin{assumption}\label{assumption:lower:bound}
\appchange{Fix $\nu>0$ such that $g_*(x)\geq\nu$ for all $x\in\calX$. One may take $\nu=p_{\min}$ in \cref{assumption:bounded:score}.}
\end{assumption}

\par On the density class, the Bayes property of $g_{*}$ follows from the Kullback--Leibler identity
\begin{align*}
R_{0}(g)-R_{0}(g_{*})
&=\int_{\calX}g_{*}(x)\log\frac{g_{*}(x)}{g(x)}\,dx
=\mathrm{KL}(g_{*}\,\|\,g)\geq0,
\end{align*}
with equality if and only if $g=g_{*}$ a.e. \appchange{The derivative of the negative log-likelihood at $g_*(X)$ is $-1/g_*(X)$, which is not conditionally centered given $X$. For each fixed $g\in\calD$, however, the direction $h=g-g_*$ has zero integral, so}
\[
\bbE\left[-\frac{h(X)}{g_{*}(X)}\right]=-\int_{\calX}h(x)\,dx=0.
\]
\appchange{\wordedit{\Cref{lemma:density:tangent} uses this identity for normalized perturbations.}}

\par \wordedit{We impose a positive lower bound and unit integral directly on the polynomial sieve. Define}
\begin{equation}\label{eq:polynomial:density:class}
\begin{aligned}
\scrP_N^{\mathrm{den}}(\nu,G_0,\gradbounds)
:=\bigg\{g\in\Pi_N^d:;&
\int_{\calX}g(x)\,dx=1,\quad
\frac{\nu}{2}\leq g(x)\leq G_0,\\[-2pt]
&\|D_kg\|_{L^\infty(\calX)}\leq G_{1,k},\quad 1\leq k\leq d\bigg\}.
\end{aligned}
\end{equation}
\begin{apprevision}
This is a compact convex subset of the finite-dimensional space $\Pi_N^d$. \prelimchange{By \cref{lemma:polynomial:capacity}, the sieve and each of its partial derivative classes have VC dimension at most $D_N$.} The constant density $1$ is feasible since $\nu\leq1\leq G_0$, and the continuous empirical objective attains its minimum on the sieve.

\par To construct a normalized comparator under the hypotheses of \cref{corollary:rate:density}, let $\widetilde p_N$ be the simultaneous approximant to $g_*$ from \cref{lemma:polynomial:approximation} and put
\[
p_N(x)=\widetilde p_N(x)+1-\int_{\calX}\widetilde p_N(u)\,du.
\]
\end{apprevision}
Because $|\calX|=1$ and $\int g_*=1$, the added constant is $\calO(N^{-\varsigma})$. Hence $p_N$ is normalized, its derivative is unchanged, and its function and derivative approximation orders remain $N^{-\varsigma}$ and $N^{-(\varsigma-1)}$. The lower bound $g_*\geq\nu$ and the strict upper/derivative margins in \cref{assumption:boundedness:hypothesis} imply $p_N\in\scrP_N^{\mathrm{den}}(\nu,G_0,\gradbounds)$ for all sufficiently large $N$. \wordedit{By \citet[Theorem~3.1]{li2019better}, each such polynomial has an exact ReQU representation.}

\begin{corollary}\label{corollary:rate:density}
Suppose \cref{assumption:regularity:bayes,assumption:bounded:score,assumption:boundedness:hypothesis,assumption:lower:bound,assumption:smooth:extension} hold. Let $g_{*}\in C^{\varsigma}(\calX)$ with integer $\varsigma\geq2$ be the density in \cref{eq:bayes:density}. For all sufficiently large $n$, choose an integer $N\asymp n^{1/(d+2\varsigma)}$ and set $\scrG=\scrP_N^{\mathrm{den}}(\nu,G_0,\gradbounds)$. Assume $n\geq D_N$, and let $\what{g}_{\euS}^{\beta}$ be a measurable global minimizer in \cref{eq:rerm:density} with $\beta\asymp n^{-\varsigma/(d+2\varsigma)}$. Then
\begin{align*}
\bbE_{\euS}\Big[\|\what{g}_{\euS}^{\beta}-g_{*}\|_{L^{2}(\mu_{X})}^{2}\Big]
&\mathrel{\prelimedit{\lesssim}}\prelimedit{n^{-\frac{2\varsigma}{d+2\varsigma}}\ell_n}, \\
\bbE_{\euS}\Big[\|\nabla(\what{g}_{\euS}^{\beta}-g_{*})\|_{L^{2}(\mu_{X})}^{2}\Big]
&\mathrel{\prelimedit{\lesssim}}\prelimedit{n^{-\frac{\varsigma}{d+2\varsigma}}\ell_n}.
\end{align*}
\end{corollary}

\begin{optimalityrevision}
\begin{remark}[Optimality under normalization]
The function rate in \cref{corollary:rate:density} has the classical smooth-density exponent~\citep{Yang1999information}. The lower bound in \cref{app:optimality} uses perturbations of the uniform density that integrate to zero and vanish near the boundary. \wordedit{Up to logarithmic factors, the density rate is minimax optimal on these classes for every $\varsigma\geq2$, and the gradient rate is minimax optimal at $\varsigma=2$.}
\end{remark}
\end{optimalityrevision}

\begin{remark}[Score centering under normalization]
\label{remark:density:subgaussian}
\begin{apprevision}
Let $\what h=\what g_{\euS}^{\beta}-g_*$ and let $X'$ be an independent draw from $\mu_X$. Normalization implies
\[
\bbE\left[-\frac{\what h(X')}{g_*(X')}\,\middle|\,\euS\right]=0.
\]
This does not imply that the empirical score evaluated at the same observations used to fit $\what g_{\euS}^{\beta}$ has mean zero. \Cref{lemma:density:tangent} controls that term without sample splitting.
\end{apprevision}
\end{remark}

\subsubsection{Numerical Experiments}

\par \expchange{\Cref{section:numerical:exp1} compares normalized ReQU density estimates with and without a gradient penalty. \Cref{app:polyden} reports a separate comparison under common polynomial constraints.}

\subsection{Quantile Regression}\label{section:app:quantile}

\par \wordedit{Under heavy-tailed noise, the expected quantile loss can be finite even when the expected squared loss is infinite. Following the quantile regression framework of \citet{Koenker1978regression,Koenker2005Quantile}, we consider the nonparametric model}
\begin{equation}\label{eq:noise:quantile}
Y=g_{*}(X)+\varepsilon,
\end{equation}
where $X\in\calX$ is a covariate vector, $Y\in\calY$ is a real-valued response random variable, and $g_{*}$ is the unknown regression function. We assume $\pr\{\varepsilon\leq0\mid X\}=\tau$ with $\tau\in(0,1)$. Together with \cref{assumption:noise:quantile}, this makes $0$ the unique conditional $\tau$-quantile of $\varepsilon$, and hence makes $g_{*}(x)$ the conditional $\tau$-quantile of $Y$ given $X=x$, defined by
\begin{equation*}
g_{*}(x)=F_{Y|X=x}^{-1}(\tau)=\inf\big\{y:F_{Y|X=x}(y)\geq\tau\big\},
\end{equation*}
where $F_{Y|X=x}$ denotes the cumulative distribution function (CDF) of $Y$ given $X=x$. Quantile regression is associated with an asymmetric absolute loss function
\begin{equation*}
L(g(x),y)=\varrho_{\tau}(y-g(x)),
\end{equation*}
where $\varrho_{\tau}(z)=z(\tau-\chi\{z<0\})$ and $\chi\{A\}$ denotes the indicator of event $A$. \appchange{For measurable predictors, let $R(g)=\bbE[\varrho_\tau(Y-g(X))]$ and set $\calA_\tau=\{g\in\scrL(\calX):R(g)<\infty\}$. Under \cref{assumption:noise:quantile}, the conditional quantile minimizes this risk:}
\begin{equation}\label{eq:bayes:quantile}
\appblue g_{*}\in\argmin_{g\in\calA_\tau}R(g).
\end{equation}

\par \wordedit{To estimate the conditional quantile and its gradient jointly, we add a gradient penalty to the population quantile risk:}
\begin{equation*}
R^{\beta}(g)=\bbE_{(X,Y)}\Big[\varrho_{\tau}(Y-g(X))\Big]+\frac{\beta}{2}\|\nabla g\|_{L^{2}(\mu_{X})}^{2},
\end{equation*}
where $\beta>0$ is the regularization parameter. Let $\{(X_{i},Y_{i})\}_{i=1}^{n}$ be $n$ i.i.d. random copies of $(X,Y)$ defined in \cref{eq:noise:quantile} with $X\sim\mu_{X}$. Further, suppose we also have unlabeled covariates $\{X_{i}\}_{i=n+1}^{m}$, drawn i.i.d. from $\mu_X$ and independently of the labeled sample. Then the empirical estimator with data-driven regularization is given by
\begin{equation}\label{eq:rerm:quantile}
\what{g}_{\euS}^{\beta}\in\argmin_{g\in\scrG}
\left\{\frac{1}{n}\sum_{i=1}^{n}\varrho_{\tau}(Y_{i}-g(X_{i}))+\frac{\beta}{2m}\sum_{i=1}^{m}\sum_{k=1}^{d}|D_{k}g(X_{i})|^{2}\right\}.
\end{equation}

\subsubsection{Convergence Rate Analysis}

\begin{assumption}\label{assumption:noise:quantile}
\appchange{Let $F_x(t)=\pr\{\varepsilon\leq t\mid X=x\}$ in \cref{eq:noise:quantile}. Assume $\bbE|\varepsilon|<\infty$ and $F_x(0)=\tau$ for $\mu_X$-almost every $x$. There exist constants $\kappa_q,B>0$ such that, for almost every $x$ and every $0\leq a\leq B$,}
\begin{equation*}
\appblue F_x(a)-F_x(0)\geq\kappa_q a
\quad\text{and}\quad F_x(0)-F_x(-a)\geq\kappa_q a.
\end{equation*}
\end{assumption}
\begin{remark}
\appchange{The lower bounds in \cref{assumption:noise:quantile} identify the conditional quantile uniquely. The equality $F_x(0)=\tau$ centers the particular subgradient used below; uniqueness alone would not imply this equality if the noise had an atom at zero. The first moment suffices for finite risk at every bounded predictor.}
\end{remark}

\begin{corollary}\label{corollary:rate:quantile}
Suppose \cref{assumption:regularity:bayes,assumption:bounded:score,assumption:boundedness:hypothesis,assumption:convexity:hypothesis,assumption:noise:quantile,assumption:smooth:extension} hold. Let $g_{*}\in C^{\varsigma}(\calX)$ with integer $\varsigma\geq2$ be the Bayes decision function in \cref{eq:bayes:quantile}. For all sufficiently large $n$, choose an integer $N\asymp n^{1/(d+\varsigma)}$, set $\scrG=\scrP_N(G_0,\gradbounds)$, and take $\beta\asymp n^{-\varsigma/[2(d+\varsigma)]}$. \appchange{Let $\what g_{\euS}^{\beta}$ be a measurable global minimizer in \cref{eq:rerm:quantile}, with $m\geq n\geq D_N$.} Then
\begin{align*}
\bbE_{\euS}\Big[\|\what{g}_{\euS}^{\beta}-g_{*}\|_{L^{2}(\mu_{X})}^{2}\Big]
&\mathrel{\prelimedit{\lesssim}}\prelimedit{n^{-\frac{\varsigma}{d+\varsigma}}\ell_n+n^{\frac{d}{d+\varsigma}}m^{-1}\ell_m}, \\
\bbE_{\euS}\Big[\|\nabla(\what{g}_{\euS}^{\beta}-g_{*})\|_{L^{2}(\mu_{X})}^{2}\Big]
&\mathrel{\prelimedit{\lesssim}}\prelimedit{n^{-\frac{\varsigma}{2(d+\varsigma)}}\ell_n+n^{\frac{2d+\varsigma}{2(d+\varsigma)}}m^{-1}\ell_m}.
\end{align*}
\prelimedit{Since $m\geq n$ and $\ell_t/t$ decreases for $t\geq1$, the second term in each bound is no larger than the first.}
\end{corollary}

\begin{remark}[From local identification to global sieve curvature]
\wordedit{The conditional distribution determines the radius $B$ in \cref{assumption:noise:quantile}.} The proof treats separately $|g-g_*|\leq B$ and $B<|g-g_*|\leq2G_0$. Monotonicity of the conditional distribution then gives the global quadratic-margin constant
\[
\kappa_{\mathrm{eff}}
=\frac{\kappa_q}{2}\min\left\{1,\frac{B^2}{4G_0^2}\right\}>0
\]
on the entire bounded sieve; see the proof of \cref{corollary:rate:quantile}.
\end{remark}

\begin{remark}[Semi-supervised benefit]
\prelimedit{In each bound in \cref{corollary:rate:quantile}, the ratio of the penalty-sampling term to the labeled-sample term is $n\ell_m/(m\ell_n)$. For $u=m/n\geq1$, this ratio is $(1+\log u/\ell_n)/u$. \wordedit{The ratio stays bounded away from zero when $m\asymp n$ and tends to zero when $m/n\to\infty$.}}
\end{remark}

\begin{apprevision}
\begin{optimalityrevision}
\begin{remark}[Scope of the quantile bound]
\wordedit{The local lower growth condition gives the quadratic lower bound on excess risk used in \cref{corollary:rate:quantile}. The faster rate below also uses a quadratic upper bound for a fixed approximant. For related benchmarks in function estimation, see \citet{padilla2021risk,zhao2023minimax}.}
\end{remark}
\end{optimalityrevision}

\begin{assumption}[Local upper growth at the quantile]\label{assumption:quantile:upper}
There exist constants $b>0$ and $C_q<\infty$ such that, for $\mu_X$-almost every $x$ and all $|t|\leq b$,
\[
  |F_x(t)-F_x(0)|\leq C_q|t|.
\]
\end{assumption}

\quantilechange{A conditional noise density uniformly bounded near zero suffices for \cref{assumption:quantile:upper}. This condition gives a quadratic upper bound on the excess population risk without smoothing the check loss.}

\begin{corollary}\label{corollary:rate:quantile:fast}
Suppose \cref{assumption:smooth:extension,assumption:regularity:bayes,assumption:bounded:score,assumption:boundedness:hypothesis,assumption:convexity:hypothesis,assumption:noise:quantile,assumption:quantile:upper} hold. Let $g_*\in C^{\varsigma}(\calX)$, with integer $\varsigma\geq2$, be the conditional $\tau$-quantile in \cref{eq:noise:quantile}. Use the estimator in \cref{eq:rerm:quantile} with $m\geq n\geq D_N$ and
\[
  N\asymp n^{1/(d+2\varsigma)},\qquad
  \scrG=\scrP_N(G_0,\gradbounds),\qquad
  \beta\asymp n^{-\varsigma/(d+2\varsigma)}.
\]
For all sufficiently large $n$, \prelimedit{we have}
\begin{align*}
\bbE_{\euS}\|\what g_{\euS}^{\beta}-g_*\|_{L^2(\mu_X)}^2
&\lesssim n^{-2\varsigma/(d+2\varsigma)}\prelimedit{\bigl(\ell_n+(n/m)\ell_m\bigr)},\\
\bbE_{\euS}\|\nabla(\what g_{\euS}^{\beta}-g_*)\|_{L^2(\mu_X)}^2
&\lesssim n^{-\varsigma/(d+2\varsigma)}\prelimedit{\bigl(\ell_n+(n/m)\ell_m\bigr)}.
\end{align*}
\end{corollary}
\end{apprevision}

\begin{optimalityrevision}
\begin{optimalityremark}[Optimality for conditional quantiles]
With both growth conditions, \cref{corollary:rate:quantile:fast} matches the function lower bound in \cref{app:optimality} for every $\varsigma\geq2$ and the gradient lower bound for $\varsigma=2$, up to logarithms. The lower bound already holds for a Gaussian location family shifted to have error quantile zero. The upper bound also covers heavy-tailed errors satisfying the stated conditions. The improvement over \cref{corollary:rate:quantile} uses the additional growth condition and changes both $N$ and $\beta$.
\end{optimalityremark}
\end{optimalityrevision}

\subsubsection{Numerical Experiments}

\par \quantilechange{\Cref{section:numerical:exp2} examines the effect of gradient penalization in median regression and compares pinball and squared losses under heavy-tailed noise.}

\subsection{Classification with Logistic Loss}\label{section:app:logit}

\begin{apprevision}
For binary labels $Y\in\{-1,1\}$, let $\sigmoid(t)=(1+\exp(-t))^{-1}$ and write
\begin{equation}
\pi(x):=\pr\{Y=1\mid X=x\}=\sigmoid(g_*(x)),
\qquad \pr\{Y=-1\mid X=x\}=1-\pi(x).
\end{equation}
The target is the conditional log-odds $g_*(x)=\log\{\pi(x)/(1-\pi(x))\}$. Its partial derivative $D_k g_*(x)$ measures how the log-odds changes with the $k$-th covariate. For the logistic loss $L(t,y)=\log(1+\exp(-yt))$, write $R(g)=\bbE[L(g(X),Y)]$ and let $\calA_{\mathrm{logit}}=\{g\in\scrL(\calX):R(g)<\infty\}$. The derivative of the conditional risk at $t$ is $\sigmoid(t)-\pi(x)$, so its unique minimizer is $g_*(x)$. Since the zero predictor has risk $\log 2$, $g_*$ has finite risk and
\begin{equation}\label{eq:bayes:logit}
g_*\in\argmin_{g\in\calA_{\mathrm{logit}}} R(g),
\end{equation}
with uniqueness up to $\mu_X$-null sets.
\end{apprevision}

\par To estimate both the log-odds function and its gradient, we introduce a gradient penalty into the population logistic risk:
\begin{equation*}
R^{\beta}(g)=\bbE_{(X,Y)\sim\mu}\Big[\log(1+\exp(-Yg(X)))\Big]+\frac{\beta}{2}\|\nabla g\|_{L^{2}(\mu_{X})}^{2}.
\end{equation*}
Given $n$ i.i.d. labeled samples $\{(X_i, Y_i)\}_{i=1}^n$ drawn from $\mu$, the gradient-penalized empirical estimator is
\begin{equation}\label{eq:rerm:logit}
\what{g}_{\euS}^{\beta}\in\argmin_{g\in\scrG}
\left\{\frac{1}{n}\sum_{i=1}^{n}\log(1+\exp(-Y_{i}g(X_{i})))+\frac{\beta}{2n}\sum_{i=1}^{n}\sum_{k=1}^{d}|D_{k}g(X_{i})|^{2}\right\}.
\end{equation}
\begin{apprevision}
The logistic loss has a globally Lipschitz derivative. On the bounded prediction range, its curvature is also bounded away from zero. These two properties and the conditional centering of the score allow us to apply \cref{theorem:rate:lip}.
\end{apprevision}

\subsubsection{Convergence Rate Analysis}

\begin{corollary}\label{corollary:rate:logit}
Suppose \cref{assumption:regularity:bayes,assumption:bounded:score,assumption:boundedness:hypothesis,assumption:convexity:hypothesis,assumption:smooth:extension} hold. Let $g_{*}\in C^{\varsigma}(\calX)$ with integer $\varsigma\geq2$ be the Bayes decision function in \cref{eq:bayes:logit}. For all sufficiently large $n$, choose an integer $N\asymp n^{1/(d+2\varsigma)}$, set $\scrG=\scrP_N(G_0,\gradbounds)$, and take $\beta\asymp n^{-\varsigma/(d+2\varsigma)}$. Assume $n\geq D_N$ and use the same $n$ covariates for the penalty. Then
\begin{align*}
\bbE_{\euS}\Big[\|\what{g}_{\euS}^{\beta}-g_{*}\|_{L^{2}(\mu_{X})}^{2}\Big]
&\mathrel{\prelimedit{\lesssim}}\prelimedit{n^{-\frac{2\varsigma}{d+2\varsigma}}\ell_n}, \\
\bbE_{\euS}\Big[\|\nabla(\what{g}_{\euS}^{\beta}-g_{*})\|_{L^{2}(\mu_{X})}^{2}\Big]
&\mathrel{\prelimedit{\lesssim}}\prelimedit{n^{-\frac{\varsigma}{d+2\varsigma}}\ell_n}.
\end{align*}
\end{corollary}

\begin{apprevision}
\begin{optimalityrevision}
\begin{remark}[Optimality for log-odds]
For the bounded logit classes of \cref{app:optimality}, the function rate in \cref{corollary:rate:logit} is minimax optimal up to logarithms. The same holds for the gradient rate when $\varsigma=2$. These comparisons concern the real-valued log-odds. Classification requires a separate comparison because only the sign determines the decision.
\end{remark}
\end{optimalityrevision}

For $m>n$, draw $m-n$ additional covariates independently from $\mu_X$ and independently of the labeled sample. Use all $m$ covariates in the penalty in \cref{eq:rerm:logit}, replacing its factor $\beta/(2n)$ by $\beta/(2m)$, and retain the $n$ labeled pairs in the loss. Then \cref{theorem:rate:lip,corollary:unlabeled:lip} give the same leading exponents.

\begin{corollary}[Class probabilities and excess classification risk]\label{corollary:logit:classification}
Under the assumptions of \cref{corollary:rate:logit}, write $\what g=\what g_{\euS}^{\beta}$ and $\what\pi=\sigmoid(\what g)$. Define $\what C(x)=1$ if $\what g(x)\geq0$ and $\what C(x)=-1$ otherwise. Define the Bayes classifier $C_*$ by the same rule with $g_*$ in place of $\what g$. For a fresh pair $(X,Y)\sim\mu$ independent of $\euS$, let $R_{01}(C)=\pr\{C(X)\ne Y\mid\euS\}$. \prelimedit{Then}
\begin{align*}
\bbE_{\euS}\|\what\pi-\pi\|_{L^2(\mu_X)}^2
&\lesssim n^{-2\varsigma/(d+2\varsigma)}\prelimedit{\ell_n},\\
\bbE_{\euS}\big[R_{01}(\what C)-R_{01}(C_*)\big]
&\lesssim n^{-\varsigma/(d+2\varsigma)}\prelimedit{\sqrt{\ell_n}}.
\end{align*}
\wordedit{These bounds hold without a margin condition on $\pi(X)$ near $1/2$.}
\end{corollary}
\end{apprevision}

\begin{optimalityrevision}
\begin{optimalityremark}[Classification without a margin condition]
On the bounded logit range the sigmoid derivative is bounded away from zero, so probability estimation and logit estimation have the same squared-error exponent. For classification, \cref{app:optimality} instead compares opposite Bayes decisions near the threshold. Both rates in \cref{corollary:logit:classification} match the resulting lower bounds up to logarithms. Additional assumptions on the probability mass near the threshold can change the classification rate~\citep{audibert2007fast}.
\end{optimalityremark}
\end{optimalityrevision}

\subsubsection{Numerical Experiments}

\par \Cref{section:numerical:exp3} examines logit and gradient estimation, first by increasing the labeled sample and then by increasing the penalty sample at a fixed label budget; see \cref{fig:logistic,fig:ssl}.

\clearpage
\section{Numerical Experiments}\label{section:numerical}

\begin{exprevision}
\noindent \designchange{We study how accurately GDLCL estimates a function and its gradient in the three problems of \cref{section:applications}: density estimation, quantile regression and logistic regression. We also examine whether unlabeled data improve estimation and whether estimated derivatives identify relevant variables.}

\par We compare ReQU networks trained without (NP) and with (WP) a gradient penalty. Each pair shares the data, initialization and test points. \densityreview{WP penalizes the average squared norm of the fitted function's gradient with respect to the input.} Neither method uses true derivatives in training.

\par \accuracychange{We report squared errors for the function and its gradient separately. \wordedit{For the neural network error curves in this section, lines show medians across runs and shaded bands show interquartile ranges.} Experiments~1 and~2 use $500$, $1{,}000$, $2{,}000$, $5{,}000$ and $10{,}000$ observations. Experiment~3 uses larger supervised samples and holds out data for validation.} \Cref{app:experiments} gives the training details, target functions and supplementary results.
\end{exprevision}

\subsection{Experiment 1: Density Estimation}\label{section:numerical:exp1}
\begin{figure}[!htbp]
\centering
\includegraphics[width=\textwidth]{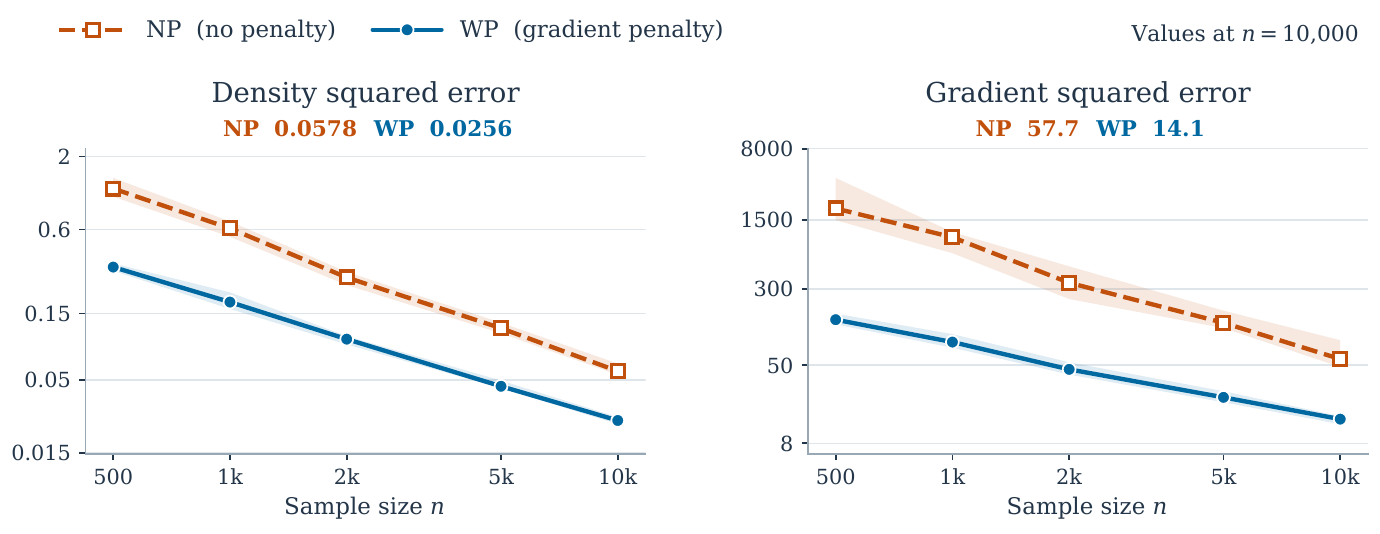}
\caption{\accuracychange{Density estimation with ReQU networks, $d=3$, $\varsigma=2$. Errors are weighted by the true density. Each sample size has $20$ paired runs.}}
\label{fig:density}
\end{figure}

\begin{exprevision}
\wordedit{\Cref{corollary:rate:density} bounds the errors of a density and its gradient over a constrained polynomial sieve. We test whether the gradient penalty improves both estimates when we train ReQU networks directly.}

\par \densityreview{We fit a three-dimensional nonseparable density with smoothness $\varsigma=2$ using the negative log-likelihood term in \cref{eq:rerm:density}.} \designchange{We normalize each network's positive output by numerical integration and train all parameters without explicit derivative bounds. \wordedit{For WP, the penalty coefficient scales as $n^{-2/7}$, matching the exponent in \cref{corollary:rate:density}.}}

\par \accuracychange{WP gives smaller errors than NP for both the density and its gradient in all $100$ paired runs (\cref{fig:density}). At $n=10{,}000$, the median squared errors are $56\%$ lower for the density and $76\%$ lower for its gradient. The penalty also reduces local gradient spikes (\cref{app:design}).} \designchange{\Cref{app:polyden} compares NP and WP under the same polynomial constraints.}
\end{exprevision}

\FloatBarrier

\subsection{Experiment 2: Quantile Regression}\label{section:numerical:exp2}
\begin{figure}[!htbp]
\centering
\includegraphics[width=\textwidth]{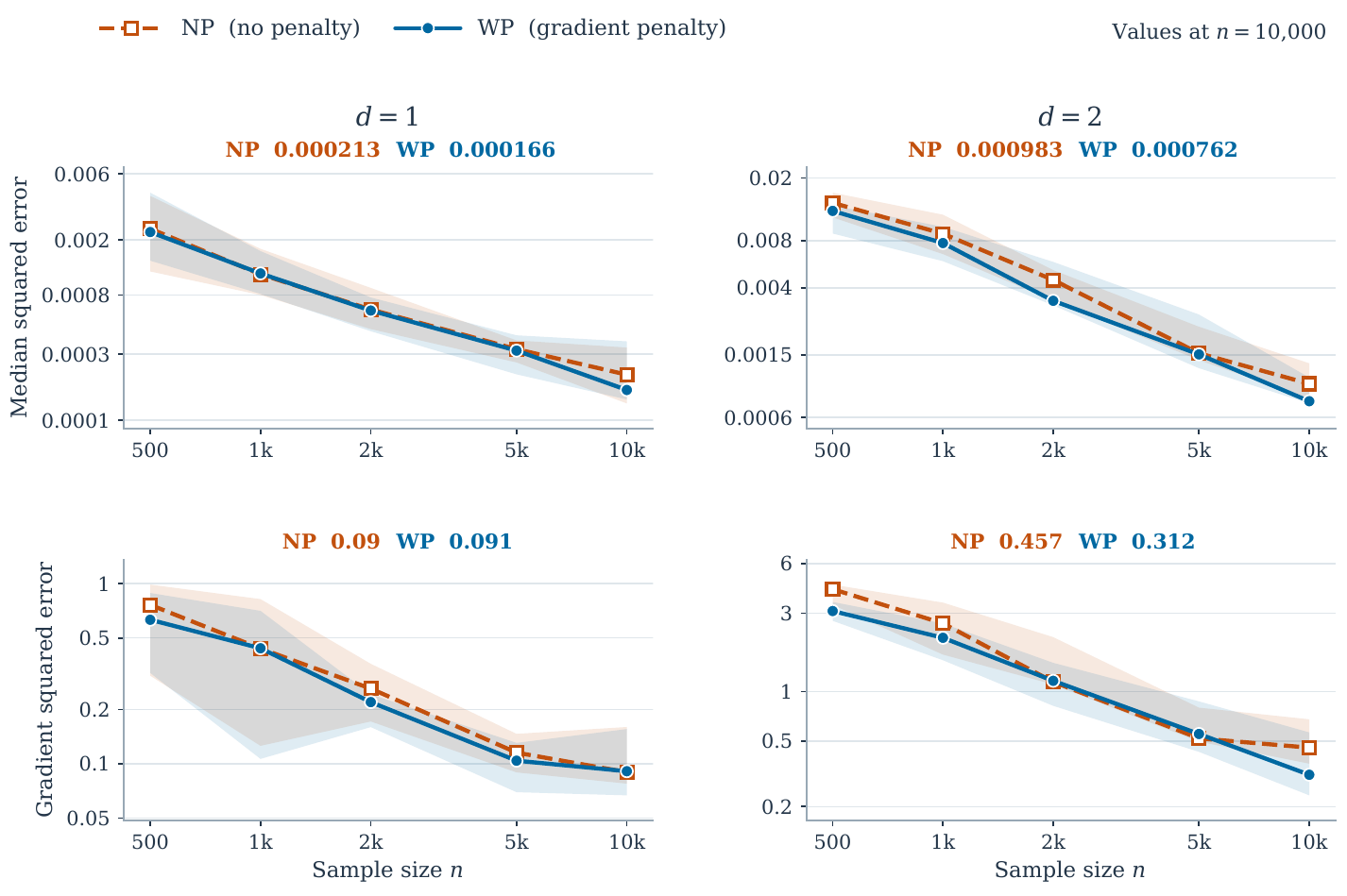}
\caption{\accuracychange{Conditional median regression with $t_2$ noise, $\varsigma=2$. Each sample size has $10$ paired runs per dimension.}}
\label{fig:quantile}
\end{figure}

\begin{exprevision}
\designink
\accuracychange{We ask whether gradient penalization improves estimation of a conditional median and its gradient under the nonsmooth pinball loss.}

\par \quantilechange{We generate $Y=g_*(X)+\varepsilon$ with $X$ uniform on $[0,1]^d$ and independent noise $\varepsilon\sim0.3t_2$. The noise has a finite first moment but infinite variance. We run $10$ pairs per sample size for each $d\in\{1,2\}$ and $\varsigma\in\{2,3\}$.}

\paragraph{Effect of the gradient penalty.}
\accuracychange{Both networks use the pinball loss at $\tau=0.5$. \wordedit{For WP, we use the sample-size exponent from \cref{corollary:rate:quantile} under the lower growth condition and the constant specified in \cref{app:training}.} At $n=10{,}000$, WP gives smaller errors in $24$ of $40$ pairs for the conditional median and $31$ of $40$ for its gradient. For $\varsigma=2$, the median gradient errors are nearly equal in one dimension ($0.090$ for NP and $0.091$ for WP), but differ more in two dimensions ($0.457$ and $0.312$, respectively; \cref{fig:quantile}).}
\end{exprevision}

\FloatBarrier

\begin{exprevision}
\designink
\paragraph{Robustness to heavy-tailed noise.}
\quantilechange{By symmetry, the conditional mean and median both equal $g_*$, but only the pinball loss has finite expectation. \wordedit{Holding the architecture and penalty coefficient fixed, we find smaller function errors with pinball loss than with least squares in $187$ of $200$ pairs. Across the $20$ settings, the median paired error ratio (least squares to pinball) ranges from $1.9$ to $7.7$.}}

\par \quantilechange{For the polynomial tuning rules, see \cref{table:quantile:sieves} in \cref{app:design}.}
\end{exprevision}

\subsection{\formalchange{Experiment 3: Logistic Regression}}\label{section:numerical:exp3}

\begin{figure}[!htbp]
\centering
\includegraphics[width=\textwidth]{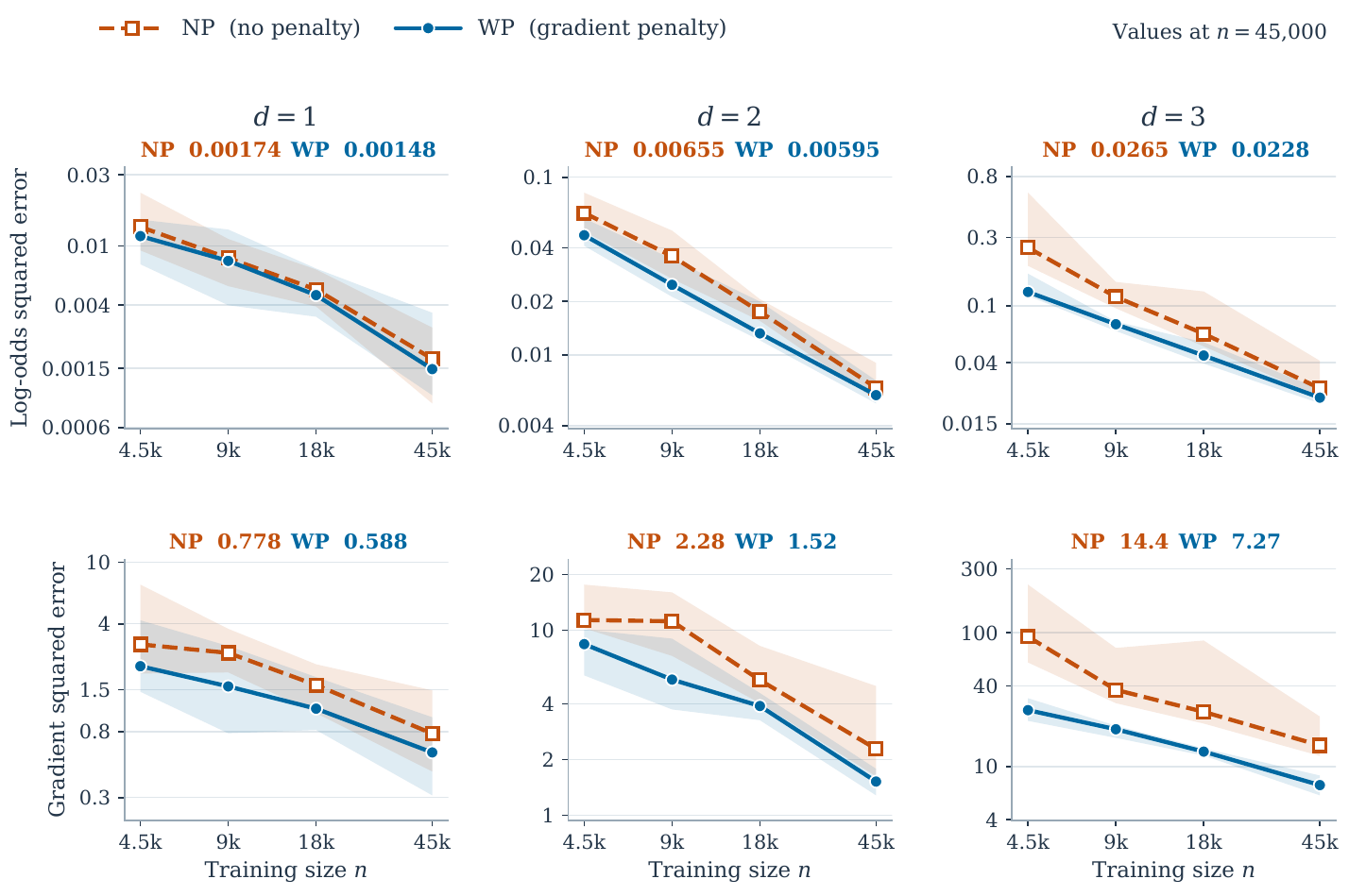}
\caption{\accuracychange{Supervised logistic regression, $\varsigma=2$. Each point summarizes $20$ paired runs. The training size excludes validation labels.}}
\label{fig:logistic}
\end{figure}

\begin{exprevision}\formalink
\wordedit{We first compare estimates of the conditional log-odds and its gradient when both networks use validation loss to select a checkpoint. We then vary the number of unlabeled covariates at a fixed label budget.}

\paragraph{Supervised estimation.}
We draw $5{,}000$, $10{,}000$, $20{,}000$ or $50{,}000$ labeled observations and reserve $10\%$ for validation. Both methods select the checkpoint with the lowest unpenalized validation loss. We run $20$ pairs at each size for $d=1,2,3$ and $\varsigma=2,3$.

\par \accuracychange{WP gives smaller squared errors in $350$ of $480$ pairs for the log-odds and $408$ of $480$ for the gradient. At $(d,\varsigma)=(3,2)$, WP has lower median gradient error at all four training sizes (\cref{fig:logistic}). The median falls from $93.28$ to $14.39$ for NP and from $26.38$ to $7.27$ for WP.}
\end{exprevision}

\FloatBarrier

\begin{figure}[!htbp]
\centering
\includegraphics[width=\textwidth]{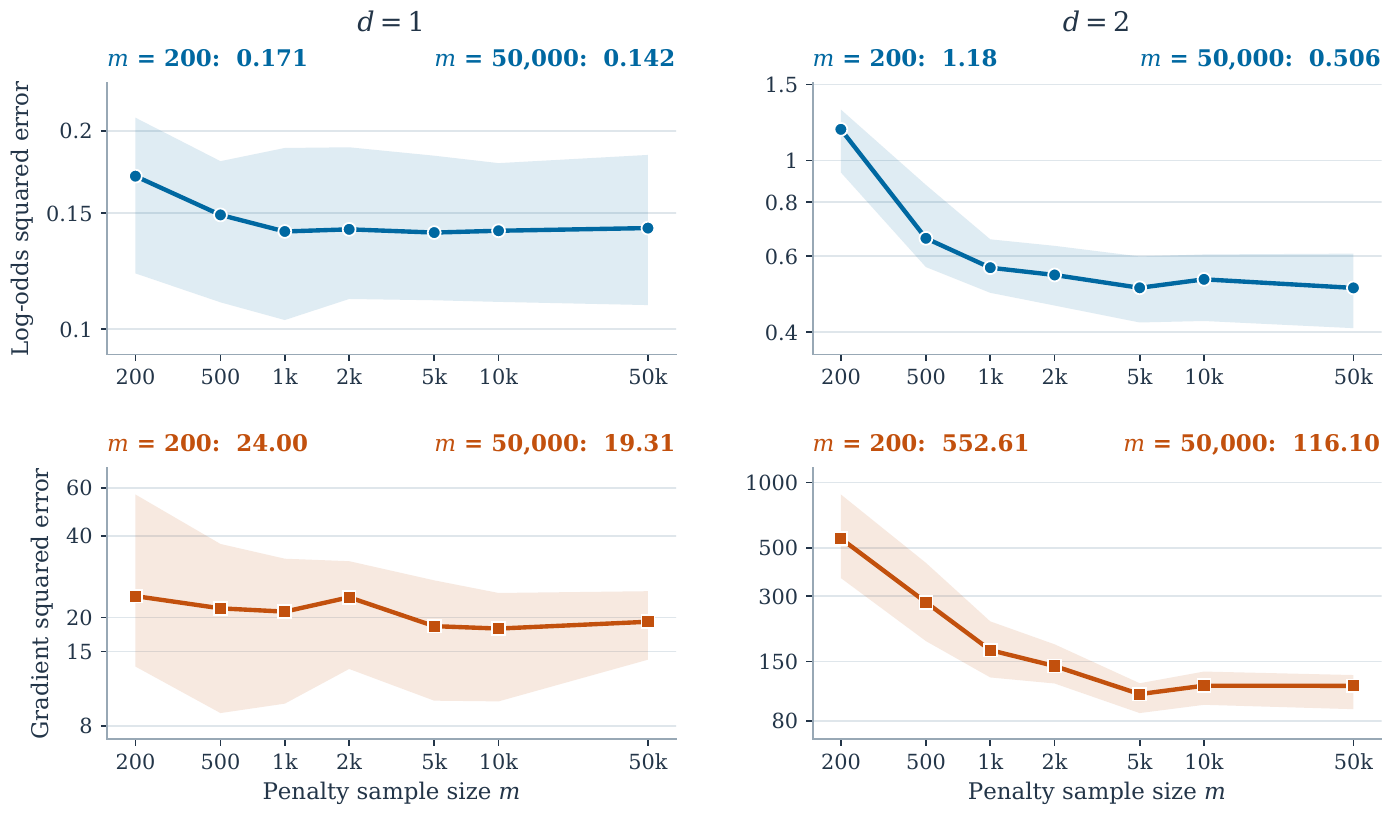}
\caption{\accuracychange{Semi-supervised logistic regression with $200$ labels and $\varsigma=2$. WP uses $m$ inputs to estimate the penalty, including the $200$ labeled inputs. Each dimension has $20$ paired runs.}}
\label{fig:ssl}
\end{figure}

\begin{exprevision}\formalink
\paragraph{Additional unlabeled data.}
\wordedit{At fixed $n$, increasing $m$ reduces only the penalty-estimation term in \cref{theorem:rate:lip}. Within each WP run, we hold the $200$ labeled observations and the penalty coefficient fixed. The $m-200$ additional covariates enter only the penalty. We use all labels for training and evaluate the final iterate for each $m$.}

\par \accuracychange{As $m$ increases from $200$ to $50{,}000$, the median gradient error falls from $24.00$ to $19.31$ in one dimension and from $552.61$ to $116.10$ in two (\cref{fig:ssl}). Most of the improvement in two dimensions occurs by $m=2{,}000$, where the median is $143.19$. Median log-odds error also falls in both dimensions.}
\end{exprevision}

\FloatBarrier

\begin{figure}[!htbp]
\centering
\includegraphics[width=0.90\textwidth]{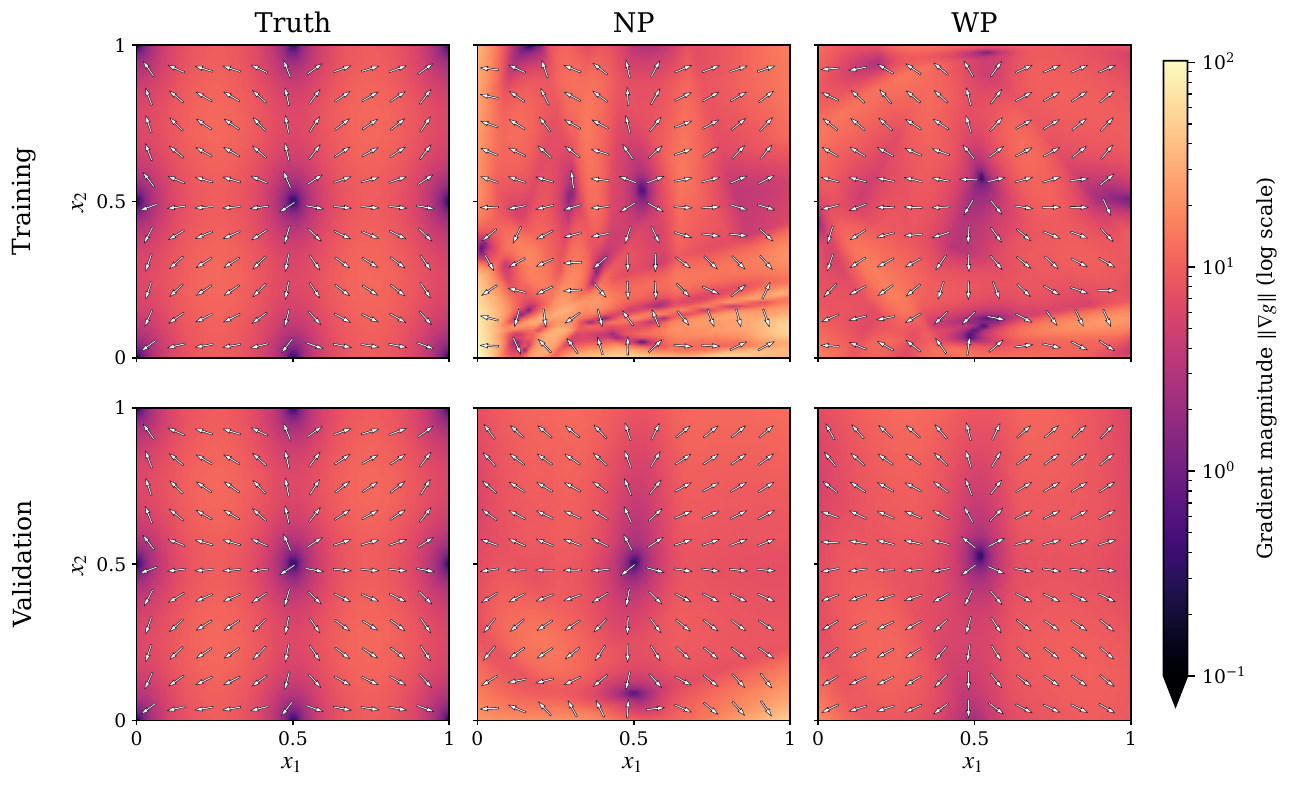}
\formalink
\caption{Log-odds gradients at $(d,\varsigma)=(2,2)$ for one illustrative split. Checkpoints are chosen by training objective (top) or validation loss (bottom). Color shows magnitude on a common log scale; arrows show direction.}
\label{fig:gradfield}
\end{figure}

\begin{exprevision}\formalink
\paragraph{Sensitivity to checkpoint selection.}
\wordedit{We also select checkpoints from the same supervised training runs by minimizing each method's training objective instead of its validation loss.} WP now has lower gradient error in $452$ of $480$ pairs, compared with $408$ under validation. Validation reduces gradient error more often for NP ($365$ pairs) than for WP ($339$). \Cref{fig:gradfield} illustrates the two rules on a separate split.
\end{exprevision}

\FloatBarrier

\subsection{\rankingchange{Experiment 4: Gradient-Based Variable Ranking in Median Regression}}\label{section:numerical:exp4}
\begin{exprevision}\formalink
\rankingchange{The conditional median has zero partial derivative with respect to any irrelevant variable. Motivated by the gradient bounds in \cref{section:app:quantile}, we ask whether penalization helps rank the active variables first. We compare NP and WP using the pinball loss at $\tau=1/2$.}

\par \rankingchange{One target involves a four-way interaction, the other overlapping pairwise interactions (\cref{app:ranking}). We chose both because the active variables have no main effects but have positive mean squared partial derivatives.}

\par \rankingchange{Each of $2{,}000$ observations has $20$ independent uniform covariates. Both methods use the first $n\in\{200,1{,}000,2{,}000\}$ responses. WP uses all $2{,}000$ covariate vectors for the penalty. We rank variables by their mean squared partial derivatives on independent test points:}
\[
 \mathrm{EMS}_k=\frac{1}{N_{\rm test}}\sum_{i=1}^{N_{\rm test}}
       \bigl|D_k\widehat g(X_i^{\rm test})\bigr|^2 .
\]
\rankingchange{Given that four variables are active, we count exact recovery only if all four score strictly above every inactive variable.}
\end{exprevision}

\begin{figure}[!htbp]
\centering
\includegraphics[width=\textwidth]{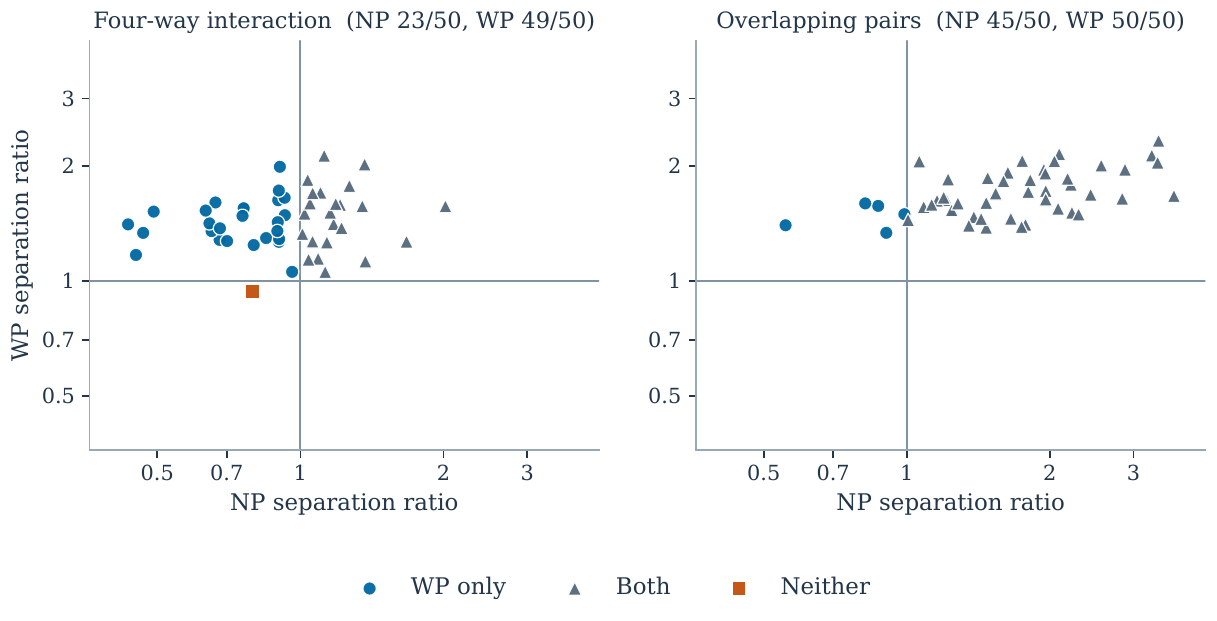}
\caption{\accuracychange{Variable ranking with $1{,}000$ labels. Each point represents one paired run. The separation ratio is the smallest active EMS divided by the largest inactive EMS. A ratio above one indicates exact recovery.}}
\label{fig:varsel}
\end{figure}
\FloatBarrier

\begin{table}[!htbp]
\centering
\formalink
\caption{Median regression with $50$ paired runs per setting. Recovery counts refer to the top four variables. Gradient errors are medians of squared errors.}
\label{table:selection:recovery}
\begin{tabular}{@{}lr@{\hspace{1.7em}}cc@{\hspace{1.7em}}rr@{}}
\toprule
& & \multicolumn{2}{c}{Exact recovery} & \multicolumn{2}{c}{Gradient error}\\
\cmidrule(lr){3-4}\cmidrule(lr){5-6}
Target & Labels & NP & WP & NP & WP\\
\midrule
Four-way & $200$ & $1/50$ & $3/50$ & $49.79$ & $33.08$\\
 & $1{,}000$ & $23/50$ & $49/50$ & $97.99$ & $35.81$\\
 & $2{,}000$ & $47/50$ & $50/50$ & $101.03$ & $30.34$\\
\addlinespace
Overlapping pairs & $200$ & $0/50$ & $3/50$ & $60.77$ & $39.95$\\
 & $1{,}000$ & $45/50$ & $50/50$ & $78.05$ & $37.95$\\
 & $2{,}000$ & $50/50$ & $50/50$ & $60.87$ & $35.01$\\
\bottomrule
\end{tabular}
\end{table}
\FloatBarrier

\begin{exprevision}\formalink
\begin{samepage}
Our primary comparison uses the four-way interaction with $1{,}000$ labels. WP recovers the active set in $49$ of $50$ runs, compared with $23$ for NP (\cref{fig:varsel}). In $26$ pairs WP succeeds and NP fails; the reverse never occurs. For overlapping pairs the gain is smaller, from $45$ to $50$ recoveries.

\par With $200$ labels, both methods rarely recover the active set. With $2{,}000$, both succeed in at least $47$ runs per target (\cref{table:selection:recovery}). \wordedit{WP has lower gradient error in all $50$ pairs in each setting. Even with accurate rankings, WP can underestimate gradient magnitudes, as the four-way interaction in \cref{app:ranking} illustrates.}
\par\end{samepage}
\end{exprevision}

\section{Conclusion}\label{section:conclusion}

\begin{optimalityrevision}
We have shown how a single gradient-penalized fit can estimate both a function and its gradient. A quadratic upper bound on the excess risk of a fixed approximant gives the faster rates. For quantile regression this bound comes from the conditional distribution, even though the check loss is nonsmooth. In the models of \cref{app:optimality}, the faster function rate matches the minimax lower bound up to logarithms. The gradient rate does so at smoothness $\varsigma=2$.
\end{optimalityrevision}

\par \wordedit{In the density experiment, penalization reduced local gradient spikes, although substantial derivative errors remained. Under heavy-tailed noise, median regression gave lower function errors than least squares in $187$ of $200$ pairs at the same penalty coefficient. With validation-based checkpoint selection, penalization reduced gradient error in $408$ of $480$ supervised logistic regression pairs. At a fixed label budget, additional covariates helped more in two dimensions than in one. The largest gain in variable ranking occurred for the four-way interaction with $1{,}000$ labels.}

\par \wordedit{Three questions remain open: whether the gradient bound can be sharpened for $\varsigma>2$, how to account for optimization over network weights, and how to allow nonzero normal derivatives at the boundary.}

\newpage

\appendix

\section{Supplemental Definitions and Lemmas}

\begin{lemma}\label{lemma:subgaussian:max}
Let $\xi_{j}$ be a $\sigma^{2}$-sub-Gaussian random variable for $1\leq j\leq N$. Then
\begin{equation*}
\bbE\Big[\max_{1\leq j\leq N}\xi_{j}^{2}\Big]\leq 4\sigma^{2}(\log N+1).
\end{equation*}
\end{lemma}

\begin{proof}[Proof of Lemma \ref{lemma:subgaussian:max}]
By Jensen's inequality, it is straightforward that
\begin{equation*}
\exp\Big(\frac{\lambda}{2\sigma^{2}}\bbE\Big[\max_{1\leq j\leq N}\xi_{j}^{2}\Big]\Big)
\leq\bbE\Big[\max_{1\leq j\leq N}\exp\Big(\frac{\lambda\xi_{j}^{2}}{2\sigma^{2}}\Big)\Big]
\leq \sum_{j=1}^{N}\bbE\Big[\exp\Big(\frac{\lambda\xi_{j}^{2}}{2\sigma^{2}}\Big)\Big]
\leq\frac{N}{\sqrt{1-\lambda}},
\end{equation*}
where the last inequality holds from~\citet[Theorem 2.6]{Wainwright2019High} for each $\lambda\in[0,1)$. Letting $\lambda=1/2$ yields the desired inequality.
\end{proof}

\begin{lemma}[Weighted Green identity]\label{lemma:Green}
Let $\Omega\subset\bbR^d$ be a bounded Lipschitz domain and let $\mu_X(dx)=p(x)\,dx$, where $p\in W^{1,\infty}(\Omega)$ and $0<p_{\min}\leq p\leq p_{\max}<\infty$ a.e. If $u\in H^1(\Omega)$ and $v\in H^2(\Omega)$ has normal trace $\partial_{\bm n}v=0$ on $\partial\Omega$, then
\[
-(\nabla u,\nabla v)_{L^2(\mu_X)}
=\bigl(\Delta v+\nabla v\cdot\nabla\log p,u\bigr)_{L^2(\mu_X)}.
\]
The same identity holds when the Sobolev spaces are written with the equivalent $\mu_X$-weighted norms.
\end{lemma}

\begin{proof}
First take $u$ smooth. The weak divergence theorem and the trace assumption give
\[
\int_\Omega p\,\nabla u\cdot\nabla v\,dx
=-\int_\Omega u\,\operatorname{div}(p\nabla v)\,dx
+\int_{\partial\Omega}up\,\partial_{\bm n}v\,dS
=-\int_\Omega u\,\operatorname{div}(p\nabla v)\,dx.
\]
Because $p\in W^{1,\infty}$ and $v\in H^2$,
$\operatorname{div}(p\nabla v)=p\Delta v+\nabla p\cdot\nabla v$ in $L^2(\Omega)$. Dividing the latter expression by $p$ gives $\Delta v+\nabla v\cdot\nabla\log p$. Density of smooth functions in $H^1(\Omega)$ and equivalence of the weighted and unweighted norms extend the identity to every $u\in H^1(\Omega)$.
\end{proof}

\begin{definition}[Empirical covering number]
Let $\calF$ be a class of functions from $\Omega$ to $\bbR$ and $\euX=\{X_{i}\}_{i=1}^{m}\subseteq\Omega$. Define the $L^{\infty}(\euX)$-norm as
\begin{equation*}
\|f\|_{L^{\infty}(\euX)}=\max_{1\leq i\leq m}|f(X_{i})|.
\end{equation*}
A function set $\calF_{\delta}\subseteq\calF$ is called a proper $L^{\infty}(\euX)$ $\delta$-cover of $\calF$ if for each $f\in\calF$, there exists $f_{\delta}\in\calF_{\delta}$ such that $\|f-f_{\delta}\|_{L^{\infty}(\euX)}\leq\delta$. Furthermore,
\begin{equation*}
N(\delta,\calF,\euX)=\inf\big\{|\calF_{\delta}|:\calF_{\delta}\text{ is a proper $L^{\infty}(\euX)$ $\delta$-cover of $\calF$}\big\}
\end{equation*}
is called the $L^{\infty}(\euX)$ $\delta$-covering number of $\calF$.
\end{definition}

\begin{lemma}[{\citet[Theorem 12.2]{Anthony1999neural}}]\label{lemma:cn:vcdim}
Let $\calF$ be a set of real functions from a domain $\Omega$ to the
bounded interval $[-B,B]$. Let $\delta\in(0,B)$ and $\euX=\{X_{i}\}_{i=1}^{m}\subseteq\Omega$. Then
\begin{equation*}
\log N(\delta,\calF,\euX)\leq\vcdim(\calF)\log\Big(\frac{4emB}{\delta}\Big),
\end{equation*}
provided that $m\geq\vcdim(\calF)$.
\end{lemma}

\prelimchange{Here and below, the VC dimension of a real-valued class is that of its subgraphs, as in \cref{def:vcdim}.} The factor $4$ rather than $2$ records the conversion from an external $\delta/2$-cover to a proper $\delta$-cover by selecting one member of $\calF$ from each nonempty covering cell.

\begin{lemma}[Polynomial-sieve capacity]\label{lemma:polynomial:capacity}
For the class in \cref{def:polynomial:sieve},
\[
\vcdim\{\scrP_N(G_0,\gradbounds)\}\leq D_N,
\qquad
\vcdim\{D_k\scrP_N(G_0,\gradbounds)\}\leq D_N,
\quad 1\leq k\leq d,
\]
where $D_N=\binom{N+d}{d}=\calO_d(N^d)$.
\end{lemma}

\begin{proof}
\prelimchange{A $J$-dimensional linear space of real-valued functions has subgraph VC dimension at most $J$~\citep[Chapter~11]{Anthony1999neural}.} The first class is contained in the $D_N$-dimensional space $\Pi_N^d$. Each derivative class is contained in the linear image $D_k\Pi_N^d$, whose dimension is at most $D_N$. \prelimchange{Restricting these spaces by the envelope bounds cannot increase their VC dimensions.}
\end{proof}

\begin{lemma}[Simultaneous polynomial approximation and ReQU realization]\label{lemma:polynomial:approximation}
Let $s\geq2$ be an integer, and let $\phi$ be the restriction to $\calX=[0,1]^d$ of a compactly supported $\widetilde\phi\in C^s(\bbR^d)$. For every integer $N\geq1$, there is a polynomial $p_N\in\Pi_N^d$ such that
\[
\|p_N-\phi\|_{L^\infty(\calX)}\leq C N^{-s}\|\widetilde\phi\|_{C^s(\bbR^d)},
\qquad
\max_{1\leq k\leq d}\|D_kp_N-D_k\phi\|_{L^\infty(\calX)}
\leq C N^{-(s-1)}\|\widetilde\phi\|_{C^s(\bbR^d)}.
\]
The same polynomial $p_N$ satisfies both bounds. Moreover, $p_N$ is represented exactly by a ReQU network of depth at most $d\lfloor\log_2N\rfloor+d$ and with $\calO_d(D_N)$ nonzero parameters.
\end{lemma}

\begin{proof}
First multiply $\widetilde\phi$ by a fixed smooth cutoff that equals one on a neighborhood of $[0,1]^d$ and is supported in a fixed larger cube. This leaves $\phi$ and its derivatives on $\calX$ unchanged and increases the $C^s$ norm by at most a constant depending on $d$, $s$, and the cutoff. The simultaneous polynomial-approximation result of \citet{bagby2002multivariate}, applied on this fixed cube, gives a single degree-$N$ polynomial with the two stated error bounds. Its constants are independent of $N$ and of $\phi$ after the displayed norm factor is included. The exact ReQU representation and its depth and parameter counts follow from \citet[Theorem~3.1]{li2019better}. For $s=2$, the bounds are $\calO(N^{-2})$ for the function and $\calO(N^{-1})$ for its first derivatives. \wordedit{The network represents a polynomial and hence a smooth function.}
\end{proof}

\begin{lemma}\label{lemma:Rademacher}
Let $Z=(X,U)$, where $U$ may be absent, and let $\euD=\{Z_i=(X_i,U_i)\}_{i=1}^n$ consist of i.i.d. copies of $Z$. Let $\scrG$ be a nonempty class of measurable functions mapping $\calX$ to $[-G,G]$, with $G>0$. Assume that every $z\mapsto\psi(g,z)$ and all random suprema appearing below are measurable, and that $\bbE|\psi(g_0,Z)|<\infty$ for some fixed $g_0\in\scrG$. Suppose $n\geq\vcdim(\scrG)\vee1$ and that there exists a constant $\varrho\geq0$ such that $|\psi(g_{1},z)-\psi(g_{2},z)|\leq\varrho|g_{1}(x)-g_{2}(x)|$ for every $z=(x,u)$ and $g_{1},g_{2}\in\scrG$. Then
\begin{equation*}
\bbE\Big[\sup_{g\in\scrG}\bbE_{Z}\big[\psi(g,Z)\big]-\frac{1}{n}\sum_{i=1}^{n}\psi(g,Z_{i})\Big]\lesssim \varrho G\left(\frac{(\vcdim(\scrG)\vee1)\prelimedit{\ell_n}}{n}\right)^{1/2}.
\end{equation*}
\end{lemma}

\begin{proof}[Proof of \cref{lemma:Rademacher}]
The bound $|\psi(g,Z)|\leq|\psi(g_0,Z)|+2\varrho G$ gives an integrable envelope for the class. We use symmetrization, anchored Ledoux--Talagrand contraction, and a finite empirical cover with Massart's lemma.

\emph{Step 1 (Symmetrization).} Let $\euD'=\{Z_{i}'\}_{i=1}^{n}$ be a ghost sample with $Z_{i}'\overset{\mathrm{iid}}{\sim}Z$, independent of $\euD$, and let $\varepsilon=\{\varepsilon_{i}\}_{i=1}^{n}$ be i.i.d.\ Rademacher variables independent of $(\euD,\euD')$. Since $\bbE_{Z}[\psi(g,Z)]=\bbE_{\euD'}[\frac{1}{n}\sum_{i=1}^{n}\psi(g,Z_{i}')]$, Jensen's inequality applied to the supremum gives
\begin{equation*}
\bbE_{\euD}\Big[\sup_{g\in\scrG}\bbE_{Z}[\psi(g,Z)]-\frac{1}{n}\sum_{i=1}^{n}\psi(g,Z_{i})\Big]\leq\bbE_{\euD,\euD'}\Big[\sup_{g\in\scrG}\frac{1}{n}\sum_{i=1}^{n}\bigl(\psi(g,Z_{i}')-\psi(g,Z_{i})\bigr)\Big].
\end{equation*}
By the exchangeability of $(Z_{i},Z_{i}')$, inserting Rademacher signs preserves the joint distribution; the triangle inequality then yields
\begin{equation}\label{eq:proof:lemma:Rademacher:1}
\bbE_{\euD}\Big[\sup_{g\in\scrG}\bbE_{Z}[\psi(g,Z)]-\frac{1}{n}\sum_{i=1}^{n}\psi(g,Z_{i})\Big]\leq 2\bbE_{\euD}\bbE_{\varepsilon}\Big[\sup_{g\in\scrG}\frac{1}{n}\sum_{i=1}^{n}\varepsilon_{i}\psi(g,Z_{i})\Big]=:2R.
\end{equation}

\emph{Step 2 (Decentering and Ledoux--Talagrand contraction).} Fix any $g_{0}\in\scrG$ and set $\bar{\psi}(g,z):=\psi(g,z)-\psi(g_{0},z)$. Splitting and taking $\bbE_{\varepsilon}$,
\begin{equation*}
\bbE_{\varepsilon}\Big[\sup_{g\in\scrG}\frac{1}{n}\sum_{i=1}^{n}\varepsilon_{i}\psi(g,Z_{i})\Big]=\bbE_{\varepsilon}\Big[\sup_{g\in\scrG}\frac{1}{n}\sum_{i=1}^{n}\varepsilon_{i}\bar{\psi}(g,Z_{i})\Big]+\bbE_{\varepsilon}\Big[\frac{1}{n}\sum_{i=1}^{n}\varepsilon_{i}\psi(g_{0},Z_{i})\Big],
\end{equation*}
and the second term vanishes since $\bbE\varepsilon_{i}=0$. Conditional on the sample, put $h_g=g-g_0$ and define the scalar map $\phi_i$ on the attained values by $\phi_i(h_g(X_i))=\bar\psi(g,Z_i)$. The Lipschitz assumption makes this assignment well defined, $\phi_i(0)=0$, and $\phi_i$ is $\varrho$-Lipschitz; extend it to $\bbR$ with the same Lipschitz constant. The Ledoux--Talagrand contraction inequality~\citep[Lemma 5.7]{mohri2018foundations} therefore gives
\begin{equation}\label{eq:proof:lemma:Rademacher:2}
\bbE_{\varepsilon}\Big[\sup_{g\in\scrG}\frac{1}{n}\sum_{i=1}^{n}\varepsilon_{i}\bar{\psi}(g,Z_{i})\Big]
\leq\varrho\,\bbE_{\varepsilon}\Big[\sup_{g\in\scrG}\frac{1}{n}\sum_{i=1}^{n}\varepsilon_{i}h_g(X_i)\Big]
=\varrho\,\bbE_{\varepsilon}\Big[\sup_{g\in\scrG}\frac{1}{n}\sum_{i=1}^{n}\varepsilon_{i}g(X_i)\Big],
\end{equation}
where the last equality follows because the subtracted $g_0$ term is common to the supremum and has conditional Rademacher expectation zero.

\emph{Step 3 (Discretization and Massart's lemma).} Let $\bm X=\{X_i\}_{i=1}^n$. Fix $\delta\in(0,G)$, and conditional on $\bm X$ let $\scrG_{\delta}$ be an $L^{\infty}(\bm X)$ $\delta$-cover of $\scrG$ with $|\scrG_{\delta}|=N(\delta,\scrG,\bm X)$. For each $g\in\scrG$ there exists $g_{\delta}\in\scrG_{\delta}$ with $\|g-g_{\delta}\|_{L^{\infty}(\bm X)}\leq\delta$, so
\begin{equation*}
\frac{1}{n}\sum_{i=1}^{n}\varepsilon_{i}g(X_{i})\leq\frac{1}{n}\sum_{i=1}^{n}\varepsilon_{i}g_{\delta}(X_{i})+\delta.
\end{equation*}
Massart's lemma, applied conditional on $\bm X$ to the finite class $\scrG_{\delta}\subseteq[-G,G]^{n}$, gives
\begin{equation*}
\bbE_{\varepsilon}\Big[\sup_{g_{\delta}\in\scrG_{\delta}}\frac{1}{n}\sum_{i=1}^{n}\varepsilon_{i}g_{\delta}(X_{i})\Big]\leq G\Big(\frac{2\log N(\delta,\scrG,\bm X)}{n}\Big)^{1/2}.
\end{equation*}
Combining with \cref{lemma:cn:vcdim} and choosing $\delta=G/(2\sqrt{n})$ yields
\begin{equation}\label{eq:proof:lemma:Rademacher:3}
\bbE_{\varepsilon}\Big[\sup_{g\in\scrG}\frac{1}{n}\sum_{i=1}^{n}\varepsilon_{i}g(X_{i})\Big]\leq C_{0}G\left(\frac{(\vcdim(\scrG)\vee1)\prelimedit{\ell_n}}{n}\right)^{1/2}
\end{equation}
for an absolute constant $C_{0}>0$.

\emph{Conclusion.} Combining \cref{eq:proof:lemma:Rademacher:1,eq:proof:lemma:Rademacher:2,eq:proof:lemma:Rademacher:3} gives
\begin{equation*}
\bbE_{\euD}\Big[\sup_{g\in\scrG}\bbE_{Z}[\psi(g,Z)]-\frac{1}{n}\sum_{i=1}^{n}\psi(g,Z_{i})\Big]\leq 2C_{0}\varrho G\left(\frac{(\vcdim(\scrG)\vee1)\prelimedit{\ell_n}}{n}\right)^{1/2}.
\end{equation*}
\wordedit{The common anchored term vanishes on averaging over the Rademacher signs conditional on the design.} This proves the stated bound, including the case $\varrho=0$.
\end{proof}

\begin{lemma}[Two-sided offset deviation]\label{lemma:offset:Rademacher}
Let $Z=(X,U)$, where $U$ may be absent, and let $\euD=\{Z_i=(X_i,U_i)\}_{i=1}^n$ consist of i.i.d. copies of $Z$. Let $\scrG$ be a measurable class of functions mapping $\calX$ to $[-G,G]$. Suppose $n\geq\vcdim(\scrG)\vee1$ and that there exist constants $K>0$ and $\varrho>0$ such that
\begin{enumerate}[(i)]
\item $0\leq\psi(g,z)\leq K$ for each $g\in\scrG$ and every $z$ in the support of $Z$, and
\item $|\psi(g_{1},z)-\psi(g_{2},z)|\leq\varrho|g_{1}(x)-g_{2}(x)|$ for every $z=(x,u)$ and $g_{1},g_{2}\in\scrG$.
\end{enumerate}
Then, with $r_n(\scrG):=((\vcdim(\scrG)\vee1)\prelimedit{\ell_n})/n$, it follows that
\begin{align*}
\bbE_{\euD}\sup_{g\in\scrG}\left\{\bbE_{Z}\psi(g,Z)-\frac{2}{n}\sum_{i=1}^{n}\psi(g,Z_{i})\right\}
&\leq C(K+\varrho G)r_n(\scrG),\\
\bbE_{\euD}\sup_{g\in\scrG}\left\{\frac{1}{n}\sum_{i=1}^{n}\psi(g,Z_{i})-2\bbE_{Z}\psi(g,Z)\right\}
&\leq C(K+\varrho G)r_n(\scrG).
\end{align*}
\end{lemma}

\begin{proof}[Proof of \cref{lemma:offset:Rademacher}]
We proceed in four steps: symmetrization with a key algebraic split, replacement of $\psi$ by a variance proxy via $\psi^{2}\leq K\psi$, discretization, and a self-bounded Hoeffding tail estimate over the cover.

\emph{Step 1 (Symmetrization and algebraic decomposition).} Let $\euD'=\{Z_{i}'\}_{i=1}^{n}$ be a ghost sample independent of $\euD$ with $Z_{i}'\overset{\mathrm{iid}}{\sim}Z$, and let $\varepsilon=\{\varepsilon_{i}\}_{i=1}^{n}$ be i.i.d.\ Rademacher variables independent of $(\euD,\euD')$. Since $\bbE_{Z}[\psi(g,Z)]=\bbE_{\euD'}[\frac{1}{n}\sum_{i=1}^{n}\psi(g,Z_{i}')]$, Jensen's inequality yields
\begin{equation*}
\bbE_{\euD}\Big[\sup_{g\in\scrG}\bbE_{Z}[\psi(g,Z)]-\frac{2}{n}\sum_{i=1}^{n}\psi(g,Z_{i})\Big]\leq\bbE_{\euD,\euD'}\Big[\sup_{g\in\scrG}\frac{1}{n}\sum_{i=1}^{n}\psi(g,Z_{i}')-\frac{2}{n}\sum_{i=1}^{n}\psi(g,Z_{i})\Big].
\end{equation*}
Using the algebraic identities $\frac{1}{n}=\frac{3}{2n}-\frac{1}{2n}$ and $\frac{2}{n}=\frac{3}{2n}+\frac{1}{2n}$, the integrand inside the supremum equals
\begin{equation*}
\frac{3}{2n}\sum_{i=1}^{n}\bigl[\psi(g,Z_{i}')-\psi(g,Z_{i})\bigr]-\frac{1}{2n}\sum_{i=1}^{n}\bigl[\psi(g,Z_{i}')+\psi(g,Z_{i})\bigr].
\end{equation*}

\emph{Step 2 (Variance proxy $\psi^{2}\leq K\psi$ and symmetrization).} By assumption~(i), $0\leq\psi\leq K$, so $\psi\geq\psi^{2}/K$ pointwise, and consequently $-\psi\leq-\psi^{2}/K$. Replacing both $-\frac{1}{2n}\psi$ terms accordingly,
\begin{equation*}
\bbE_{\euD,\euD'}\Big[\sup_{g\in\scrG}\frac{3}{2n}\sum_{i=1}^{n}\bigl[\psi(g,Z_{i}')-\psi(g,Z_{i})\bigr]-\frac{1}{2Kn}\sum_{i=1}^{n}\bigl[\psi^{2}(g,Z_{i}')+\psi^{2}(g,Z_{i})\bigr]\Big].
\end{equation*}
The linear difference $\psi(g,Z_{i}')-\psi(g,Z_{i})$ is symmetric in $(Z_{i},Z_{i}')$ and therefore has the same joint distribution as $\varepsilon_{i}[\psi(g,Z_{i}')-\psi(g,Z_{i})]$, while the quadratic part is invariant under this flip. Splitting the supremum across the $Z_{i}'$- and $Z_{i}$-pieces and using $\varepsilon\overset{d}{=}-\varepsilon$ together with $Z_{i}'\overset{d}{=}Z_{i}$, the two pieces have the same expectation; one obtains
\begin{equation*}
\bbE_{\euD,\euD'}[\cdots]\leq 2\bbE_{\euD}\bbE_{\varepsilon}\Big[\sup_{g\in\scrG}\frac{3}{2n}\sum_{i=1}^{n}\varepsilon_{i}\psi(g,Z_{i})-\frac{1}{2Kn}\sum_{i=1}^{n}\psi^{2}(g,Z_{i})\Big].
\end{equation*}
Define
\begin{equation*}
\Lambda(g):=\frac{3}{n}\sum_{i=1}^{n}\varepsilon_{i}\psi(g,Z_{i})-\frac{1}{Kn}\sum_{i=1}^{n}\psi^{2}(g,Z_{i}),
\end{equation*}
where the factor of $2$ has been absorbed into both the linear and quadratic terms.

\emph{Step 3 (Discretization).} Let $\bm X=\{X_i\}_{i=1}^n$. Fix $\delta\in(0,G)$, and conditional on $\bm X$ let $\scrG_{\delta}$ be an $L^{\infty}(\bm X)$ $\delta$-cover of $\scrG$ with $|\scrG_{\delta}|=N(\delta,\scrG,\bm X)$. For each $g\in\scrG$ pick $g_{\delta}\in\scrG_{\delta}$ with $\|g-g_{\delta}\|_{L^{\infty}(\bm X)}\leq\delta$. Assumption~(ii) yields $|\psi(g,Z_i)-\psi(g_{\delta},Z_i)|\leq\varrho\delta$, and since $|\psi|\leq K$,
\begin{equation*}
|\psi^{2}(g,Z_i)-\psi^{2}(g_{\delta},Z_i)|=|\psi(g,Z_i)+\psi(g_{\delta},Z_i)|\cdot|\psi(g,Z_i)-\psi(g_{\delta},Z_i)|\leq 2K\varrho\delta.
\end{equation*}
Hence
\begin{equation*}
\Lambda(g)\leq\Lambda(g_{\delta})+3\varrho\delta+2\varrho\delta=\Lambda(g_{\delta})+5\varrho\delta,
\end{equation*}
giving
\begin{equation}\label{eq:proof:lemma:offset:Rademacher:1}
\bbE_{\euD}\bbE_{\varepsilon}\Big[\sup_{g\in\scrG}\Lambda(g)\Big]\leq\bbE_{\euD}\bbE_{\varepsilon}\Big[\sup_{g_{\delta}\in\scrG_{\delta}}\Lambda(g_{\delta})\Big]+5\varrho\delta.
\end{equation}

\emph{Step 4 (Self-bounded tail estimate over the cover).} Fix $g_{\delta}\in\scrG_{\delta}$ and condition on $\euD$. Since $0\leq\psi(g_{\delta},Z_{i})\leq K$, the variables $\varepsilon_{i}\psi(g_{\delta},Z_{i})$ are independent and satisfy $|\varepsilon_{i}\psi(g_{\delta},Z_{i})|\leq\psi(g_{\delta},Z_{i})$. Put
\[
V:=\sum_{i=1}^{n}\psi^{2}(g_{\delta},Z_{i}),
\qquad a:=nt/3,
\qquad y:=V/(3K).
\]
Here $V$ is a total variance proxy, and the relevant threshold becomes $a+y$. \appchange{If $V=0$, all summands vanish and the upper-tail probability is zero for $t>0$. For $V>0$, Hoeffding's inequality gives, for $t>0$,}
\begin{equation*}
\pr_{\varepsilon}\Big\{\frac{3}{n}\sum_{i=1}^{n}\varepsilon_{i}\psi(g_{\delta},Z_{i})>t+\frac{1}{Kn}\sum_{i=1}^{n}\psi^{2}(g_{\delta},Z_{i})\Big\}\leq\exp\Big(-\frac{(a+y)^{2}}{6Ky}\Big).
\end{equation*}
The elementary AM--GM inequality $(a+y)^{2}\geq 4ay$ yields $(a+y)^{2}/(6Ky)\geq 4a/(6K)=2nt/(9K)$, hence
\begin{equation*}
\pr_{\varepsilon}\bigl\{\Lambda(g_{\delta})>t\bigr\}\leq\exp\Big(-\frac{2nt}{9K}\Big).
\end{equation*}
Integrating, for any $T>0$,
\begin{equation*}
\bbE_{\varepsilon}\Big[\sup_{g_{\delta}\in\scrG_{\delta}}\Lambda(g_{\delta})\Big]\leq T+|\scrG_{\delta}|\int_{T}^{\infty}\exp\Big(-\frac{2nt}{9K}\Big)dt=T+\frac{9K|\scrG_{\delta}|}{2n}\exp\Big(-\frac{2nT}{9K}\Big).
\end{equation*}
Choosing $T=9K\log|\scrG_{\delta}|/(2n)$,
\begin{equation}\label{eq:proof:lemma:offset:Rademacher:2}
\bbE_{\varepsilon}\Big[\sup_{g_{\delta}\in\scrG_{\delta}}\Lambda(g_{\delta})\Big]\leq\frac{9K\bigl(\log N(\delta,\scrG,\bm X)+1\bigr)}{2n}.
\end{equation}

\emph{Conclusion.} Combining \cref{eq:proof:lemma:offset:Rademacher:1,eq:proof:lemma:offset:Rademacher:2} with \cref{lemma:cn:vcdim} and choosing $\delta=G/(2n)$,
\begin{align*}
\bbE_{\euD}\bbE_{\varepsilon}\Big[\sup_{g\in\scrG}\Lambda(g)\Big]
&\leq\frac{9K\bigl(\vcdim(\scrG)\log(8en^{2})+1\bigr)}{2n}+\frac{5\varrho G}{2n}\\
&\leq C\bigl(K(\vcdim(\scrG)\vee1)\prelimedit{\ell_n}+\varrho G\bigr)\frac{1}{n}.
\end{align*}
Tracing back through Step~2,
\begin{equation*}
\bbE_{\euD}\Big[\sup_{g\in\scrG}\bbE_{Z}[\psi(g,Z)]-\frac{2}{n}\sum_{i=1}^{n}\psi(g,Z_{i})\Big]\leq C(K+\varrho G)\frac{(\vcdim(\scrG)\vee1)\prelimedit{\ell_n}}{n},
\end{equation*}
where $C>0$ is an absolute constant. For the reverse direction, Jensen's inequality gives
\[
\bbE\sup_g\{\bbP_n\psi_g-2\bbP\psi_g\}
\leq
\bbE\sup_g\{\bbP_n\psi_g-2\bbP_n'\psi_g\}.
\]
Writing $a-2b=\frac32(a-b)-\frac12(a+b)$ produces the same symmetrized offset process as above after exchanging the original and ghost samples. The discretization and self-bounded tail argument in Steps~2--4 is unchanged, which proves the second inequality.
\end{proof}

\begin{lemma}[Conditional multiplier bound]\label{lemma:conditional:multiplier}
Let $\xi_i=\xi_{*}(X_i,Y_i)$ satisfy \cref{item:condition:subgaussian}, and let $\scrG$ and $g_{*}$ take values in $[-G_0,G_0]$. Assume $n\geq\vcdim(\scrG)\vee1$ and set
\[
r_n(\scrG)=\frac{(\vcdim(\scrG)\vee1)\prelimedit{\ell_n}}{n}.
\]
For every measurable, sample-dependent $\widetilde g\in\scrG$, every $\eta>0$, and either choice of sign,
\[
\bbE\left[
 \pm\frac1n\sum_{i=1}^{n}
 \xi_i\{\widetilde g(X_i)-g_{*}(X_i)\}
\right]
\leq
\eta\bbE\|\widetilde g-g_{*}\|_n^2
+C\left(\frac{\sigma^2}{\eta}+\sigma^2+G_0^2\right)r_n(\scrG).
\]
\end{lemma}

\begin{proof}
Condition on the covariate design $\bm X=(X_1,\ldots,X_n)$. Construct an empirical $L^\infty(\bm X)$ $\delta$-cover $\scrG_\delta(\bm X)$ using only $\bm X$, not the responses or multipliers. For $g\in\scrG_\delta(\bm X)$, define
\[
\phi_g=
\frac{\sum_{i=1}^{n}\xi_i\{g(X_i)-g_{*}(X_i)\}}
{\sqrt n\,\|g-g_{*}\|_n},
\]
with $\phi_g=0$ when the denominator vanishes. Conditional on $\bm X$, every $\phi_g$ is $\sigma^2$-sub-Gaussian. Hence
\[
\bbE\left[
 \max_{g\in\scrG_\delta(\bm X)}\phi_g^2
 \middle|\bm X
\right]
\leq4\sigma^2\{\log|\scrG_\delta(\bm X)|+1\}.
\]
For a cover representative $g_\delta$ of $\widetilde g$,
\[
\left|\frac1n\sum_{i=1}^{n}\xi_i\{\widetilde g(X_i)-g_{*}(X_i)\}\right|
\leq
\frac{\|\widetilde g-g_{*}\|_n+\delta}{\sqrt n}
\max_{g\in\scrG_\delta(\bm X)}|\phi_g|
+\delta\frac1n\sum_{i=1}^{n}|\xi_i|.
\]
Let $A=\max_{g\in\scrG_\delta(\bm X)}|\phi_g|$ and $a=\|\widetilde g-g_*\|_n$. Young's inequality gives
\[
\frac{(a+\delta)A}{\sqrt n}
\leq \eta a^2+C\frac{A^2}{\eta n}+\delta^2+C\frac{A^2}{n}.
\]
Take conditional expectations, use the displayed maximal inequality and \cref{lemma:cn:vcdim}, and choose $\delta=G_0/(2n)$. Finally, $\bbE|\xi_i|\leq\sigma$ and Young's inequality absorb $\delta\sigma$ and $\delta^2$ into $C(\sigma^2+G_0^2)r_n(\scrG)$. This proves the result for both signs.
\end{proof}

\section{Proofs of Results in Section \ref{section:analysis}}

\begin{proof}[Proof of \cref{lemma:oracle:inequality:bound}]
Write $\bbP f=\bbE[f(X,Y)]$, $\bbP_n f=n^{-1}\sum_{i=1}^nf(X_i,Y_i)$, $\bbQ u=\bbE[u(X)]$, and $\bbQ_m u=m^{-1}\sum_{i=1}^mu(X_i)$. Put
\[
r_n=\frac{(\vcdim(\scrG)\vee1)\prelimedit{\ell_n}}{n},
\qquad
r_m=\frac{(\vcdim(\nabla\scrG)\vee1)\prelimedit{\ell_m}}{m}.
\]
Fix the measurable score selection $\xi_*$ from \cref{item:condition:subgaussian}. For $g\in\scrG$, define the loss Bregman remainder
\[
\calB_g(x,y)=L(g(x),y)-L(g_*(x),y)-\xi_*(x,y)\{g(x)-g_*(x)\}.
\]
Convexity gives $\calB_g\geq0$. By \cref{item:condition:bound},
\[
0\leq\calB_g(x,y)\leq M|g(x)-g_*(x)|\leq2G_0M
\]
and
\[
|\calB_{g_1}(x,y)-\calB_{g_2}(x,y)|
\leq M|g_1(x)-g_2(x)|.
\]
Indeed, every subgradient of the scalar convex function $t\mapsto L(t,y)-L(g_*(x),y)-\xi_*(x,y)\{t-g_*(x)\}$ has absolute value at most $M$. Conditional centering yields
\[
\bbP\calB_g=R(g)-R(g_*),
\]
and therefore
\begin{equation}
\kappa\|g-g_*\|_{L^2(\mu_X)}^2
\leq\bbP\calB_g
\leq M\|g-g_*\|_{L^2(\mu_X)}.
\label{eq:bregman:curvature:revised}
\end{equation}

Let $\what h=\what g_{\euS}^{\beta}-g_*$ and $h=g-g_*$, where $g\in\scrG$ is a fixed comparator. Global minimality of $\what g_{\euS}^{\beta}$ gives the exact basic inequality
\begin{align}
\bbP_n\calB_{\what g_{\euS}^{\beta}}
+\frac{\beta}{2}\|\nabla\what h\|_m^2
&\leq
\bbP_n\calB_g
+\frac{\beta}{2}\|\nabla h\|_m^2
-\beta\bbQ_m\langle\nabla g_*,\nabla(\what h-h)\rangle
\nonumber\\
&\quad+\bbP_n\{\xi_*(h-\what h)\}.
\label{eq:bregman:basic:revised}
\end{align}

Apply the first inequality of \cref{lemma:offset:Rademacher} to $\calB_g$. In view of \cref{eq:bregman:curvature:revised},
\begin{equation}
\bbE\bbP_n\calB_{\what g_{\euS}^{\beta}}
\geq\frac{\kappa}{2}\bbE\|\what h\|_{L^2(\mu_X)}^2-CG_0Mr_n.
\label{eq:bregman:lower:revised}
\end{equation}
For the multiplier term, use \cref{lemma:conditional:multiplier} with $\eta=(\kappa\wedge1)/16$. The reverse inequality in \cref{lemma:offset:Rademacher}, applied to $\psi(g,x)=\{g(x)-g_*(x)\}^{2}$, gives
\[
\bbE\|\what h\|_n^2
\leq2\bbE\|\what h\|_{L^2(\mu_X)}^2+CG_0^2r_n.
\]
Consequently,
\begin{equation}
-\bbE\bbP_n(\xi_*\what h)
\leq\frac{\kappa}{8}\bbE\|\what h\|_{L^2(\mu_X)}^2
+C\{(1+\kappa^{-1})\sigma^2+G_0^2\}r_n.
\label{eq:bregman:multiplier:revised}
\end{equation}

For each $k$, apply the first offset inequality to $\psi_k(g,x)=\{D_kg(x)-D_kg_*(x)\}^{2}$. Since $0\leq\psi_k\leq4G_{1,k}^2$ and $\psi_k$ is $4G_{1,k}$-Lipschitz in $D_kg$, summing over $k$ yields
\begin{equation}
\frac{\beta}{2}\bbE\|\nabla\what h\|_m^2
\geq\frac{\beta}{4}\bbE\|\nabla\what h\|_{L^2(\mu_X)}^2
-C\beta G_1^2r_m.
\label{eq:bregman:gradient:lower:revised}
\end{equation}

It remains to control
\[
T=-\beta\bbE\bbQ_m\langle\nabla g_*,\nabla(\what h-h)\rangle.
\]
Let $q_*=\Delta g_*+\nabla g_*\cdot\nabla\log p$ and $A_*=\|q_*\|_{L^2(\mu_X)}$. Adding and subtracting the population inner product, then applying \cref{lemma:Green}, gives
\begin{align*}
T
&=\beta\bbE\bbQ(q_*\what h)
+\beta\bbQ\langle\nabla g_*,\nabla h\rangle
+\beta\bbE(\bbQ-\bbQ_m)\langle\nabla g_*,\nabla\what h\rangle\\
&\leq\frac{\kappa}{8}\bbE\|\what h\|_{L^2(\mu_X)}^2
+C\alpha\beta^2
+\beta A_*\|h\|_{L^2(\mu_X)}
+CG_1^2r_m.
\end{align*}
Here the last empirical-process term follows by applying \cref{lemma:Rademacher} to both signs of $x\mapsto D_kg_*(x)\{D_kg(x)-D_kg_*(x)\}$ and then Young's inequality, which gives $CG_1^2(\beta^2+r_m)$. Separately, $0<\beta\leq1$ bounds the gradient-offset remainder $C\beta G_1^2r_m$ by $CG_1^2r_m$.

Taking expectations in \cref{eq:bregman:basic:revised}, using $\bbE\bbP_n\calB_g=\bbP\calB_g$, $\bbE\|\nabla h\|_m^2=\|\nabla h\|_{L^2(\mu_X)}^2$, $\bbE\bbP_n(\xi_*h)=0$, and combining the preceding displays, we obtain
\begin{align*}
&\frac{\kappa}{4}\bbE\|\what g_{\euS}^{\beta}-g_*\|_{L^2(\mu_X)}^2
+\frac{\beta}{4}\bbE\|\nabla(\what g_{\euS}^{\beta}-g_*)\|_{L^2(\mu_X)}^2\\
&\leq M\|g-g_*\|_{L^2(\mu_X)}
+\beta A_*\|g-g_*\|_{L^2(\mu_X)}
+\frac{\beta}{2}\|\nabla(g-g_*)\|_{L^2(\mu_X)}^2\\
&\quad+C\left[\alpha\beta^2+
\{(1+\kappa^{-1})\sigma^2+G_0^2+G_0M\}r_n+G_1^2r_m\right].
\end{align*}
Taking the infimum over the fixed comparator $g\in\scrG$ and absorbing numerical constants into $\calE_{1,\beta}^{\app}$ and $\calE_1^{\sta}$ proves both asserted inequalities.
\end{proof}

\begin{proof}[Proof of \cref{theorem:rate:bound}]
By \cref{lemma:polynomial:approximation} and the strict envelope margin in \cref{assumption:boundedness:hypothesis}, for all sufficiently large $N$ there is a single comparator $g_N\in\scrP_N(G_0,\gradbounds)$ such that
\[
\|g_N-g_*\|_{L^2(\mu_X)}\lesssim N^{-\varsigma},
\qquad
\|\nabla(g_N-g_*)\|_{L^2(\mu_X)}\lesssim N^{-(\varsigma-1)}.
\]
\prelimedit{Since $D_N\lesssim N^d$, \cref{lemma:polynomial:capacity,lemma:oracle:inequality:bound} give}
\[
\bbE\|\what g_{\euS}^{\beta}-g_*\|_{L^2(\mu_X)}^2
\lesssim
\beta^2+N^{-\varsigma}+\beta N^{-\varsigma}
+\beta N^{-2(\varsigma-1)}+\prelimedit{N^d\left(\frac{\ell_n}{n}+\frac{\ell_m}{m}\right)},
\]
and
\[
\bbE\|\nabla(\what g_{\euS}^{\beta}-g_*)\|_{L^2(\mu_X)}^2
\lesssim
\beta+\frac{N^{-\varsigma}}{\beta}+N^{-\varsigma}
+N^{-2(\varsigma-1)}+\prelimedit{\frac{N^d}{\beta}\left(\frac{\ell_n}{n}+\frac{\ell_m}{m}\right)}.
\]
Set $N\asymp n^{1/(d+\varsigma)}$ and $\beta\asymp N^{-\varsigma/2}$. Then
\[
\beta^2\asymp N^{-\varsigma}\asymp N^d/n
\asymp n^{-\varsigma/(d+\varsigma)}.
\]
Because $\varsigma\geq2$, both $\beta N^{-\varsigma}$ and $\beta N^{-2(\varsigma-1)}$ are no larger than a constant multiple of $N^{-\varsigma}$. \prelimedit{The sampling terms are of order $n^{-\varsigma/(d+\varsigma)}\ell_n$ and $n^{d/(d+\varsigma)}\ell_m/m$, respectively. Since $\ell_n\geq1$, this gives the function bound.}

For the gradient error,
\[
 \prelimedit{\frac{N^d\ell_n}{\beta n}\asymp N^{-\varsigma/2}\ell_n\asymp n^{-\varsigma/\{2(d+\varsigma)\}}\ell_n,}
\]
\prelimedit{which dominates the bias and approximation terms because $\beta\asymp N^{-\varsigma}/\beta\asymp N^{-\varsigma/2}$ and $\varsigma\geq2$. Finally,}
\[
 \prelimedit{\frac{N^d\ell_m}{\beta m}\asymp\frac{N^{d+\varsigma/2}\ell_m}{m}
 \asymp\frac{n^{(2d+\varsigma)/\{2(d+\varsigma)\}}\ell_m}{m}},
\]
which proves the asserted derivative bound.
\end{proof}

\begin{proof}[Proof of \cref{corollary:unlabeled:bound}]
\prelimedit{The function $t\mapsto\ell_t/t$ is decreasing for $t\geq1$. Since $m\geq n$, we have $\ell_m/m\leq\ell_n/n$. In each bound of \cref{theorem:rate:bound}, the second term is therefore at most the first.}
\end{proof}

\begin{proof}[Proof of \cref{lemma:oracle:inequality:lip}]
Use the same Bregman remainder $\calB_g$ and the same basic inequality as in the proof of \cref{lemma:oracle:inequality:bound}. \prelimedit{Taking $t_1=t_2=t$ in \cref{item:condition:lip} shows that $\partial L(t,y)$ is a singleton for $|t|\leq G_0$. Its unique element is the derivative of $L$ with respect to $t$.} The fundamental theorem for Lipschitz derivatives therefore gives, pointwise,
\[
0\leq\calB_g(x,y)\leq\frac{\gamma}{2}|g(x)-g_*(x)|^2,
\]
and, for $g_1,g_2\in\scrG$,
\[
|\calB_{g_1}(x,y)-\calB_{g_2}(x,y)|
\leq2\gamma G_0|g_1(x)-g_2(x)|.
\]
Consequently $\bbP\calB_g=R(g)-R(g_*)\geq\kappa\|g-g_*\|_{L^2(\mu_X)}^2$, while a fixed comparator satisfies
\[
\bbP\calB_g\leq\frac{\gamma}{2}\|g-g_*\|_{L^2(\mu_X)}^2.
\]
Apply the two-sided offset lemma to $\calB_g$, with envelope $2\gamma G_0^2$ and Lipschitz constant $2\gamma G_0$. The conditional multiplier bound, the squared-gradient offset bound, and the weighted Green cross-term estimate are unchanged from the proof under bounded subgradient differences. Combining them with the basic inequality gives, for every fixed $g\in\scrG$,
\begin{align*}
&\frac{\kappa}{4}\bbE\|\what g_{\euS}^{\beta}-g_*\|_{L^2(\mu_X)}^2
+\frac{\beta}{4}\bbE\|\nabla(\what g_{\euS}^{\beta}-g_*)\|_{L^2(\mu_X)}^2\\
&\leq C\gamma\|g-g_*\|_{L^2(\mu_X)}^2
+\beta A_*\|g-g_*\|_{L^2(\mu_X)}
+\frac{\beta}{2}\|\nabla(g-g_*)\|_{L^2(\mu_X)}^2\\
&\quad+C\left[\alpha\beta^2+
\{(1+\kappa^{-1})\sigma^2+(1+\gamma)G_0^2\}r_n
+G_1^2r_m\right].
\end{align*}
Taking the infimum over $g$ and absorbing numerical constants proves both inequalities in \cref{lemma:oracle:inequality:lip}.
\end{proof}

\begin{proof}[Proof of \cref{theorem:rate:lip}]
The same comparator $g_N$ used in the proof of \cref{theorem:rate:bound} satisfies the simultaneous approximation bounds from \cref{lemma:polynomial:approximation}. \prelimedit{Using $D_N\lesssim N^d$ in \cref{lemma:polynomial:capacity,lemma:oracle:inequality:lip} gives}
\[
\bbE\|\what g_{\euS}^{\beta}-g_*\|_{L^2(\mu_X)}^2
\lesssim\beta^2+N^{-2\varsigma}+\beta N^{-\varsigma}
+\beta N^{-2(\varsigma-1)}+\prelimedit{N^d\left(\frac{\ell_n}{n}+\frac{\ell_m}{m}\right)},
\]
and
\[
\bbE\|\nabla(\what g_{\euS}^{\beta}-g_*)\|_{L^2(\mu_X)}^2
\lesssim\beta+\frac{N^{-2\varsigma}}{\beta}+N^{-\varsigma}
+N^{-2(\varsigma-1)}+\prelimedit{\frac{N^d}{\beta}\left(\frac{\ell_n}{n}+\frac{\ell_m}{m}\right)}.
\]
Set $N\asymp n^{1/(d+2\varsigma)}$ and $\beta\asymp N^{-\varsigma}$. Then
\[
\beta^2\asymp N^{-2\varsigma}\asymp N^d/n,
\]
and all remaining approximation terms are no larger because $\varsigma\geq2$. \prelimedit{The sampling terms in the function bound are of order $n^{-2\varsigma/(d+2\varsigma)}\ell_n$ and $n^{d/(d+2\varsigma)}\ell_m/m$. For the gradient,}
\[
 \prelimedit{\frac{N^d\ell_n}{\beta n}\asymp N^{-\varsigma}\ell_n\asymp n^{-\varsigma/(d+2\varsigma)}\ell_n,}
\]
\prelimedit{which dominates the bias and approximation terms since $\beta\asymp N^{-2\varsigma}/\beta\asymp N^{-\varsigma}$. The penalty contributes}
\[
 \prelimedit{\frac{N^d\ell_m}{\beta m}\asymp\frac{N^{d+\varsigma}\ell_m}{m}
 \asymp\frac{n^{(d+\varsigma)/(d+2\varsigma)}\ell_m}{m}}.
\]
These are the asserted rates.
\end{proof}

\begin{proof}[Proof of \cref{corollary:unlabeled:lip}]
\prelimedit{In both bounds of \cref{theorem:rate:lip}, the ratio of the second term to the first is $n\ell_m/(m\ell_n)$. It is at most one because $m\geq n$ and $\ell_t/t$ decreases for $t\geq1$.}
\end{proof}

\section{Proofs of Results in Section \ref{section:applications}}

\subsection{Proofs in Section \ref{section:app:density}}

\begin{lemma}[Finite-dimensional density tangent process]\label{lemma:density:tangent}
Let $g_*$ be a density satisfying $g_*\geq\nu>0$ on $\calX=[0,1]^d$, let $X_1,\ldots,X_n$ be i.i.d. from $g_*$, and let $\widetilde g$ be any measurable, sample-dependent element of $\Pi_N^d$ satisfying $\int_{\calX}\widetilde g=1$. Then, for every $\eta>0$,
\[
\bbE\left|\frac1n\sum_{i=1}^n
\frac{\widetilde g(X_i)-g_*(X_i)}{g_*(X_i)}\right|
\leq
\eta\,\bbE\|\widetilde g-g_*\|_{L^2(\mu_X)}^2
+\frac{D_N+1}{4\eta\nu^2n}.
\]
\end{lemma}

\begin{proof}
\begin{apprevision}
Write $\bbP f=\int f\,d\mu_X$ and $\bbP_n f=n^{-1}\sum_{i=1}^n f(X_i)$. Let $\calV_N$ be the mean-zero subspace of the span of $1$ and the functions $x^\alpha/g_*(x)$ with $\|\alpha\|_1\leq N$. These functions belong to $L^2(\mu_X)$ since $g_*\geq\nu$. The dimension $J$ of $\calV_N$ is at most $D_N+1$. For every normalized $g\in\Pi_N^d$,
\[
f_g:=\frac{g-g_*}{g_*}\in\calV_N,
\qquad \bbP f_g=\int_{\calX}(g-g_*)\,dx=0.
\]
Choose an $L^2(\mu_X)$-orthonormal basis $e_1,\ldots,e_J$ of $\calV_N$ and set $Z_j=(\bbP_n-\bbP)e_j$. The basis expansions of the finitely many generators after centering hold outside a common null set. Thus, almost surely, the following bound holds simultaneously for all $f=\sum_jc_je_j\in\calV_N$, even with data-dependent coefficients:
\[
|(\bbP_n-\bbP)f|\leq\|f\|_{L^2(\mu_X)}
\left(\sum_{j=1}^JZ_j^2\right)^{1/2}.
\]
\end{apprevision}
Moreover,
\[
\|f_g\|_{L^2(\mu_X)}^2
=\int_{\calX}\frac{(g-g_*)^2}{g_*}\,dx
\leq\nu^{-2}\|g-g_*\|_{L^2(\mu_X)}^2,
\]
and orthonormality and mean zero give
\[
\bbE\sum_{j=1}^JZ_j^2
=\frac1n\sum_{j=1}^J\operatorname{Var}\{e_j(X)\}
\leq\frac{J}{n}.
\]
Young's inequality, applied pathwise to $f_{\widetilde g}$, now yields the claim.
\end{proof}

\begin{proof}[Proof of \cref{corollary:rate:density}]
\begin{apprevision}
Use $\bbP$ and $\bbP_n$ as in \cref{lemma:density:tangent}. Write $\|\cdot\|$ for the $L^2(\mu_X)$ norm and $\what g=\what g_{\euS}^{\beta}$. For $g\in\scrG=\scrP_N^{\mathrm{den}}(\nu,G_0,\gradbounds)$ define
\[
\calB_g(x)=-\log g(x)+\log g_*(x)+\frac{g(x)-g_*(x)}{g_*(x)}.
\]
Since $g(x),g_*(x)\in[\nu/2,G_0]$, Taylor's theorem for $t\mapsto-\log t$ gives, with $\kappa_0=1/(2G_0^2)$,
\[
\kappa_0|g(x)-g_*(x)|^2\leq\calB_g(x)
\leq\frac{2}{\nu^2}|g(x)-g_*(x)|^2.
\]
Normalization gives $\bbP\calB_g=R_0(g)-R_0(g_*)$. The remainder is uniformly bounded and Lipschitz in $g(x)$ since its derivative with respect to $g(x)$ is $1/g_*(x)-1/g(x)$.
\end{apprevision}

Let $\what h=\what g_{\euS}^{\beta}-g_*$ and $h=g-g_*$ for a fixed normalized comparator $g\in\scrG$, and put $\xi_*=-1/g_*$. Global minimality of \cref{eq:rerm:density} gives
\begin{align*}
\bbP_n\calB_{\what g_{\euS}^{\beta}}
+\frac{\beta}{2}\|\nabla\what h\|_n^2
&\leq
\bbP_n\calB_g+\frac{\beta}{2}\|\nabla h\|_n^2
-\beta\bbP_n\langle\nabla g_*,\nabla(\what h-h)\rangle
+\bbP_n\{\xi_*(h-\what h)\}.
\end{align*}
\begin{apprevision}
Set $r_n=D_N\prelimedit{\ell_n}/n$. By \cref{lemma:polynomial:capacity} and $n\geq D_N$, we can apply \cref{lemma:offset:Rademacher} to $\calB_g$ and to each squared partial derivative error $(D_kg-D_kg_*)^2$. The latter is bounded by $4G_{1,k}^2$ and $4G_{1,k}$-Lipschitz in $D_kg$. Evaluating the first offset bound at $\what g$ and summing the derivative bounds gives
\begin{align*}
\bbE\bbP_n\calB_{\what g}
&\geq \frac{\kappa_0}{2}\bbE\|\what h\|^2-Cr_n,\\
\frac{\beta}{2}\bbE\|\nabla\what h\|_n^2
&\geq\frac{\beta}{4}\bbE\|\nabla\what h\|^2-C\beta r_n.
\end{align*}
Normalization gives $\bbE\bbP_n(\xi_*h)=0$ for fixed $h$. For the fitted direction $\what h$, we use \cref{lemma:density:tangent} with $\eta=\kappa_0/8$ to obtain
\[
-\bbE\bbP_n(\xi_*\what h)
\leq \frac{\kappa_0}{8}\bbE\|\what h\|^2 + C D_N/n .
\]
For the gradient cross term, put $q_*=\Delta g_*+\nabla g_*\cdot\nabla\log g_*$ and $A_*=\|q_*\|$. With $p=g_*$, \cref{lemma:Green} gives
\begin{align*}
T&:=-\beta\bbE\bbP_n\langle\nabla g_*,\nabla(\what h-h)\rangle\\
&=\beta\bbE\bbP\{q_*(\what h-h)\}
+\beta\bbE(\bbP-\bbP_n)\langle\nabla g_*,\nabla\what h\rangle\\
&\leq\frac{\kappa_0}{8}\bbE\|\what h\|^2
+\beta A_*\|h\|+C(\beta^2+r_n).
\end{align*}
Indeed, the fixed comparator contributes no expected empirical fluctuation. For the fitted term, \cref{lemma:Rademacher} applied to each $D_kg_*(D_kg-D_kg_*)$ bounds the expected fluctuation by $C\sqrt{r_n}$ before multiplication by $\beta$. The last inequality follows from the Cauchy--Schwarz and Young inequalities.

\par Taking expectations in the basic inequality, we use $\bbE\bbP_n\calB_g\leq 2\|h\|^2/\nu^2$, $\bbE\|\nabla h\|_n^2=\|\nabla h\|^2$, and $\beta\leq1$ for sufficiently large $n$. Absorbing the two terms with coefficient $\kappa_0/8$ into the likelihood lower bound gives
\begin{align*}
&\frac{\kappa_0}{4}\bbE\|\what h\|_{L^2(\mu_X)}^2
+\frac{\beta}{4}\bbE\|\nabla\what h\|_{L^2(\mu_X)}^2\\
&\qquad\leq C\left[
\|h\|_{L^2(\mu_X)}^2
+\beta A_*\|h\|_{L^2(\mu_X)}
+\beta\|\nabla h\|_{L^2(\mu_X)}^2
+\beta^2+\frac{D_N\prelimedit{\ell_n}}{n}
\right].
\end{align*}
The bounds combine by linearity of expectation even though the likelihood and penalty use the same observations. With the normalized comparator constructed after \cref{eq:polynomial:density:class}, $\|h\|\lesssim N^{-\varsigma}$ and $\|\nabla h\|\lesssim N^{-(\varsigma-1)}$. Since $\beta\asymp N^{-\varsigma}$ and $\varsigma\geq2$, we have $\beta\|\nabla h\|^2\lesssim N^{-3\varsigma+2}\leq N^{-2\varsigma}$. Also $D_N/n\lesssim N^{-2\varsigma}$ for $N\asymp n^{1/(d+2\varsigma)}$. Thus the right-hand side is of order at most $N^{-2\varsigma}\prelimedit{\ell_n}$. Dividing by the respective coefficients on the left gives the claimed rates.
\end{apprevision}
\end{proof}

\subsection{Proofs in Section \ref{section:app:quantile}}

The proof of the quadratic margin for the population quantile risk is inspired by the local curvature argument in \citet[Lemma 15]{padilla2021risk}.

\begin{proof}[Proof of \cref{corollary:rate:quantile}]
For the loss $L(t,y)=\varrho_{\tau}(y-t)$, define the measurable subgradient selection
\begin{equation*}
\xi(t,y):=-\tau\chi\{y-t>0\}
 +(1-\tau)\chi\{y-t\leq0\}\in\prelimedit{\partial L(t,y)}.
\end{equation*}
\appchange{Every scalar subgradient at every prediction lies in $[-\tau,1-\tau]$, so \cref{item:condition:bound} holds with $M=1$.} At the target,
\begin{equation*}
\xi(g_{*}(x),y)=-\tau\chi\{\varepsilon>0\}
 +(1-\tau)\chi\{\varepsilon\leq0\}.
\end{equation*}
\appchange{This is $\chi\{\varepsilon\leq0\}-\tau$. By \cref{assumption:noise:quantile}, $F_X(0)=\tau$ almost surely, so}
\[
\bbE[\xi(g_{*}(X),Y)\mid X]=0.
\]
\appchange{The conditional range has length one, so Hoeffding's lemma gives \cref{item:condition:subgaussian} with $\sigma^2=1/4$. Convexity of the check loss implies convexity of $R$. It remains to prove the quadratic margin.}
\wordedit{The following quantile-loss version of the identity in \citet{Knight1998limiting} holds for all scalars $w$ and $v$ \citep[Eq.~(B.3)]{Belloni2011penalized}:}
\begin{align*}
&\varrho_{\tau}(w-v)-\varrho_{\tau}(w) \\
&=-v(\tau-\chi\{w\leq0\})+\int_{0}^{v}(\chi\{w\leq z\}-\chi\{w\leq0\})dz.
\end{align*}
By substituting $w=Y-g_{*}(X)$ and $v=g(X)-g_{*}(X)$ into the above equality, we have
\begin{equation}\label{eq:proof:application:quantile:1}
\begin{aligned}
&\varrho_{\tau}(Y-g(X))-\varrho_{\tau}(Y-g_{*}(X))  \\
&=-(g(X)-g_{*}(X))(\tau-\chi\{Y\leq g_{*}(X)\}) \\
&\quad+\int_{0}^{g(X)-g_{*}(X)}(\chi\{Y\leq g_{*}(X)+z\}-\chi\{Y\leq g_{*}(X)\})dz.
\end{aligned}
\end{equation}
By the model assumption $\pr\{\varepsilon\leq0\mid X\}=\tau$, we have
\begin{equation*}
\bbE\Big[\tau-\chi\{Y\leq g_{*}(X)\}\Big|X\Big]=0,
\end{equation*}
consequently,
\begin{equation}\label{eq:proof:application:quantile:2}
\bbE_{(X,Y)}\Big[(g_{*}(X)-g(X))(\tau-\chi\{Y\leq g_{*}(X)\})\Big]=0.
\end{equation}
Let $v=g(X)-g_*(X)$. By \cref{assumption:boundedness:hypothesis}, $|v|\leq2G_0$. Conditional Fubini applied to the integral remainder in \cref{eq:proof:application:quantile:1} shows that, when $0\leq v\leq B$, it is at least
\[
\int_0^v\kappa_q z\,dz=\frac{\kappa_q}{2}v^2.
\]
If $B<v\leq2G_0$, monotonicity of the conditional CDF shows that the same remainder is at least its integral over $[0,B]$, namely $\kappa_qB^2/2$. Since $v^2\leq4G_0^2$, this is at least
\[
\frac{\kappa_qB^2}{8G_0^2}v^2.
\]
\appchange{For $v<0$ the conditional expectation of the integral is $\int_0^{|v|}\{F_X(0)-F_X(-z)\}\,dz$. The second inequality in \cref{assumption:noise:quantile} gives the same lower bound after truncating the integral at $B$. Consequently, for every $g\in\scrG$, the conditional expected remainder is at least}
\[
\kappa_{\mathrm{eff}}v^2,
\qquad
\kappa_{\mathrm{eff}}
=\frac{\kappa_q}{2}\min\left\{1,\frac{B^2}{4G_0^2}\right\}.
\]
Combining this bound with \cref{eq:proof:application:quantile:1,eq:proof:application:quantile:2} and integrating over $X$ gives
\[
R(g)-R(g_*)\geq\kappa_{\mathrm{eff}}\|g-g_*\|_{L^2(\mu_X)}^2.
\]
Thus all conditions of \cref{theorem:rate:bound} hold with $\kappa=\kappa_{\mathrm{eff}}$, and \prelimedit{the two bounds follow with $\ell_n$ and $\ell_m$ as in that theorem.}
\end{proof}

\begin{apprevision}
\begin{proof}[Proof of \cref{corollary:rate:quantile:fast}]
Write $\|\cdot\|_2$ for the $L^2(\mu_X)$ norm. Fix a deterministic $g\in\scrG$ and let $h=g-g_*$. By \cref{eq:proof:application:quantile:1,eq:proof:application:quantile:2} and conditional integration,
\[
 R(g)-R(g_*)=\bbE\int_0^{h(X)}\{F_X(t)-F_X(0)\}\,dt.
\]
With $L_q=\max\{C_q,1/b\}$ we have $|F_X(t)-F_X(0)|\leq L_q|t|$ for all $t$: use \cref{assumption:quantile:upper} inside $[-b,b]$ and the bound by one outside it. For either sign of $h(X)$, integration gives
\[
 0\leq \bbP\calB_g=R(g)-R(g_*)\leq \frac{L_q}{2}\|h\|_2^2.
\]
Here $\calB_g$ is the loss remainder from the proof of \cref{lemma:oracle:inequality:bound}. We use this upper bound only for the fixed comparator on the right of \cref{eq:bregman:basic:revised}, where $\bbE\bbP_n\calB_g=\bbP\calB_g$. For the fitted function the previous proof still gives $M=1$, $\sigma^2=1/4$ and $\kappa=\kappa_{\mathrm{eff}}$. Thus \cref{eq:bregman:lower:revised,eq:bregman:multiplier:revised,eq:bregman:gradient:lower:revised} and the weighted Green estimate apply without change. With $\what h=\what g_{\euS}^{\beta}-g_*$ and the capacity bound in \cref{lemma:polynomial:capacity}, this yields
\begin{align*}
 \bbE\|\what h\|_2^2+\beta\bbE\|\nabla\what h\|_2^2
 &\lesssim \|h\|_2^2+\beta A_*\|h\|_2+\beta\|\nabla h\|_2^2+\beta^2\\
 &\quad +D_N\left\{\frac{\prelimedit{\ell_n}}{n}+\frac{\prelimedit{\ell_m}}{m}\right\}.
\end{align*}
By \cref{lemma:polynomial:approximation} and the strict margins in \cref{assumption:boundedness:hypothesis}, we can choose a single $g=g_N\in\scrG$ with $\|h\|_2\lesssim N^{-\varsigma}$ and $\|\nabla h\|_2\lesssim N^{-(\varsigma-1)}$. Since $\beta\asymp N^{-\varsigma}$ and $\varsigma\geq2$,
\[
 \beta N^{-2(\varsigma-1)}\lesssim N^{-2\varsigma},
 \qquad N^d/n\asymp N^{-2\varsigma}.
\]
The right-hand side is therefore at most a constant times
$N^{-2\varsigma}\prelimedit{\{\ell_n+(n/m)\ell_m\}}$. This gives the function bound and, after division by $\beta$, the gradient bound. Since \prelimedit{$\ell_t/t$} decreases for $t\geq1$, the penalty term is no larger in order for any $m\geq n$.
\end{proof}
\end{apprevision}

\subsection{Proofs in Section \ref{section:app:logit}}

\begin{apprevision}
\begin{proof}[Proof of \cref{corollary:rate:logit}]
For $y\in\{-1,1\}$, differentiation in the first argument gives
\[
L'(t,y)=\sigmoid(t)-\mathbf{1}\{y=1\},
\qquad L''(t,y)=\frac{e^t}{(1+e^t)^2}.
\]
Thus $\xi_*=L'(g_*(X),Y)=\pi(X)-\mathbf{1}\{Y=1\}$ satisfies $\bbE[\xi_*\mid X]=0$. Given $X$, its range lies in an interval of length one. Hoeffding's lemma~\citep[Lemma D.1]{mohri2018foundations} gives $\bbE[\exp(\lambda\xi_*)\mid X]\leq\exp(\lambda^2/8)$, so we may take $\sigma^2=1/4$.

The loss is convex and $L''(t,y)\leq1/4$ for every $t$, giving $\gamma=1/4$. By \cref{assumption:boundedness:hypothesis}, the segment joining $g_*(X)$ and $g(X)$ lies in $[-G_0,G_0]$, where $L''(t,y)\geq e^{G_0}/(1+e^{G_0})^2$. Taylor's theorem and conditional centering therefore give
\[
R(g)-R(g_*)\geq
\underbrace{\bbE[\xi_*\{g(X)-g_*(X)\}]}_{=0}
+\frac{e^{G_0}}{2(1+e^{G_0})^2}\|g-g_*\|_{L^2(\mu_X)}^2.
\]
This verifies the quadratic margin with $\kappa=e^{G_0}/[2(1+e^{G_0})^2]$. By \cref{lemma:polynomial:capacity}, $n\geq D_N$ suffices for both dimension requirements. Applying \cref{theorem:rate:lip} with $m=n$ proves the two bounds.
\end{proof}

\begin{proof}[Proof of \cref{corollary:logit:classification}]
Since $\sigmoid'(t)\leq1/4$ and $\sigmoid$ is increasing, $|\what\pi(x)-\pi(x)|\leq|\what g(x)-g_*(x)|/4$. Squaring, integrating and applying \cref{corollary:rate:logit} proves the probability bound.

Conditional on the training sample and $X$, predicting $1$ incurs error $1-\pi(X)$ and predicting $-1$ incurs error $\pi(X)$. When the two classifiers disagree, $1/2$ lies between $\pi(X)$ and $\what\pi(X)$, including the endpoints. Hence
\begin{align*}
R_{01}(\what C)-R_{01}(C_*)
&=\int_{\calX}|2\pi(x)-1|\,\mathbf{1}\{\what C(x)\ne C_*(x)\}\,d\mu_X(x)\\
&\leq 2\|\what\pi-\pi\|_{L^1(\mu_X)}
\leq 2\|\what\pi-\pi\|_{L^2(\mu_X)}.
\end{align*}
Taking expectations and applying Cauchy--Schwarz bounds the expected excess risk by twice the square root of the first bound\prelimedit{, which accounts for the factor $\sqrt{\ell_n}$}.
\end{proof}
\end{apprevision}

\subsection{\optimalitychange{Minimax lower bounds}}\label{app:optimality}
\begin{optimalityrevision}
\setlength{\emergencystretch}{2em}
Fix $d$ and an integer $s=\varsigma\geq2$. In each of the first three models below we observe $n$ labeled pairs with a uniform covariate distribution on $\calX$:
\begin{enumerate}[(i)]
\item Gaussian regression with squared loss, $Y=g(X)+Z$, where $Z\sim\mathcal N(0,1)$ is independent of $X$;
\item conditional quantile regression at fixed $\tau\in(0,1)$ under both growth conditions in \cref{corollary:rate:quantile:fast};
\item binary regression with $\pr(Y=1\mid X)=\sigmoid(g(X))$;
\item density estimation from $n$ independent draws with density $g$ on $\calX$.
\end{enumerate}
In each case let $\calP$ consist of the laws satisfying the model assumptions of \cref{theorem:rate:lip} in (i), \cref{corollary:rate:quantile:fast} in (ii), \cref{corollary:rate:logit} in (iii) or \cref{corollary:rate:density} in (iv), with common bounds within each model. The target $g=g_P$ varies over the smoothness class, not the polynomial sieve used for fitting. Fix the bounds with slack at the constant target $b=0$ in (i)--(iii) and $b=1$ in (iv): $G_0-\eta>|b|$, $\min_k G_{1,k}>\eta$, and $C_{\mathrm{ext}}$ exceeds the norm of a smooth compactly supported extension of $b$. In (iv) take $\max\{\nu,p_{\min}\}<1<p_{\max}$ and fix a positive upper bound on $\|\nabla g\|_\infty$. In (ii) take the constants to admit the noise $Z-\Phi^{-1}(\tau)$, with $\Phi$ the standard normal distribution function. This noise has quantile zero and a density bounded above and away from zero near zero. In (i)--(iii) the data may include any number of additional independent uniform covariates.

\par Write $T_0g=g$, $T_1g=\nabla g$ and let $\mu_{X,P}$ be the input law under $P$. For $r=0,1$, the infimum over all estimators based on the available sample satisfies
\begin{equation}\label{eq:minimax:joint}
 \inf_{\widehat T}\sup_{P\in\calP}
 \bbE_P\|\widehat T-T_rg_P\|_{L^2(\mu_{X,P})}^2
 \ \gtrsim\ n^{-2(s-r)/(2s+d)}.
\end{equation}
The constants in the upper bounds are uniform for these fixed model bounds: \cref{lemma:polynomial:approximation} uses the common extension norm, and the strict envelope margins give a common threshold for sieve feasibility.

\par In model (iii) write $\pi_P=\sigmoid(g_P)$ and let $C_P$ be the Bayes classifier. In addition to \cref{eq:minimax:joint}, we have
\begin{align*}
 \inf_{\what\pi}\sup_{P\in\calP}\bbE_P\|\what\pi-\pi_P\|_{L^2(\mu_{X,P})}^2
 &\gtrsim n^{-2s/(2s+d)},\\
 \inf_{\what C}\sup_{P\in\calP}\bbE_P\big[R_{01}(\what C)-R_{01}(C_P)\big]
 &\gtrsim n^{-s/(2s+d)}.
\end{align*}
Here the infima range over probability estimators and classifiers, respectively. The risks in the second line are evaluated under $P$.

\begin{proof}
We use the hypercube argument of \citet[Chapter~2]{tsybakov2009lower}. Let $h=c n^{-1/(2s+d)}$ and place $J\asymp h^{-d}$ disjoint cubes $Q_j=x_j+h(0,1)^d$ inside $\calX$. Choose a nonzero $\psi\in C_c^\infty((0,1)^d)$ with $\int\psi=0$. For $\theta\in\{-1,1\}^J$ put
\[
 g_\theta(x)=b+a h^s\sum_{j=1}^J\theta_j\psi((x-x_j)/h).
\]
The supports are disjoint, so the perturbation and its derivatives of order $k\leq s$ are bounded by $C a h^{s-k}$. It vanishes near the boundary and extends by zero. Adding this extension to the extension of $b$ verifies the smoothness and Neumann conditions for fixed small $a>0$. In (iv) each $g_\theta$ integrates to one and stays above $\nu$. In (ii) use $Y=g_\theta(X)+Z-\Phi^{-1}(\tau)$.

\par Let $P_\theta^{\mathrm{obs}}$ denote the law of all observations. For two vertices differing only in bit $j$,
\[
 \mathrm{KL}(P_\theta^{\mathrm{obs}}\,\|\,P_{\theta'}^{\mathrm{obs}})
 \leq Cn\|g_\theta-g_{\theta'}\|_{L^2(dx)}^2
 =4Cna^2h^{2s+d}\|\psi\|_{L^2(dx)}^2.
\]
In (i) and (ii) the Gaussian shift gives $C=1/2$. In (iii) the log-partition function $t\mapsto\log(1+e^t)$ has second derivative at most $1/4$, giving $C=1/8$. In (iv) use $\mathrm{KL}(p\,\|\,q)\leq\int(p-q)^2/q$ with $q\geq\nu$. In (i)--(iii), the additional unlabeled covariates contribute zero divergence because their law is common to all vertices. Choosing $c$ small makes the divergence at most $1/2$, so Pinsker's inequality bounds the total variation distance by $1/2$.

\par On $Q_j$, decode bit $j$ by the nearer of the two possible values of $T_rg_\theta$ in $L^2(Q_j,dx)$. A wrong bit costs at least one quarter of the squared separation, namely $a^2 h^{2(s-r)+d}\|T_r\psi\|_{L^2(dx)}^2$. Pairing neighbors gives average error probability at least $1/4$ for each bit under the uniform prior on the vertices. Since $d\mu_{X,P}/dx$ is uniformly bounded below, summing over the cubes bounds the worst-case risk from below by a constant times $Jh^{2(s-r)+d}\asymp h^{2(s-r)}$. This proves \cref{eq:minimax:joint}.

\par In (iii), the sigmoid derivative is bounded below by a positive constant on $[-G_0,G_0]$. Hence the two probabilities on each cube are separated in $L^2$ by at least a constant times the logit separation. The argument for $r=0$ therefore gives the same lower bound for squared probability error. For classification, the two Bayes decisions on $Q_j$ are opposite wherever $\psi((x-x_j)/h)\ne0$. At each such $x$, the average probability of a wrong decision for neighboring vertices is at least $1/4$. The excess risk weights that error by
\[
 |2\sigmoid(g_\theta(x))-1|
 \ \gtrsim\ a h^s|\psi((x-x_j)/h)|.
\]
Integrating over each cube and averaging over the vertices gives a worst-case expected excess risk of at least a constant times $Jh^{s+d}\asymp n^{-s/(2s+d)}$ for every classifier.
\end{proof}
\end{optimalityrevision}

\clearpage
\section{Experimental Details and Supplementary Results}\label{app:experiments}
\subsection{Training and evaluation}\label{app:training}
\begin{exprevision}
\paragraph{Penalties.}
We write the training objective as
\[
 \widehat R(g)+\beta_{\rm code}\widehat J_m(g),\qquad
 \widehat J_m(g)=m^{-1}\sum_{i=1}^m\|\nabla g(X_i)\|^2.
\]
Thus $\beta_{\rm code}=\beta/2$ in the notation of \cref{section:applications}. \formalchange{Below, $\beta$ denotes the implemented coefficient. \accuracychange{For the neural fits in Experiments~1--3} we use $\beta=c_\beta n^{-a}$, where $n$ is the number of fitting observations. We use $c_\beta=0.005$ for density estimation, $0.001$ for Experiment~2 and supervised logistic regression, and $0.002$ for \cref{fig:ssl}. We take $a=\varsigma/(d+2\varsigma)$ except in Experiment~2, where $a=\varsigma/[2(d+\varsigma)]$. Experiment~4 uses a fixed coefficient (\cref{app:ranking}).} The constants were fixed after preliminary runs, and $\varsigma$ is supplied. Unless otherwise noted, $m=n$.

\paragraph{Networks.}
Each pair shares its initialization and training seed. We use three ReQU hidden layers, Adam with initial learning rate $0.003$, cosine annealing and gradient clipping at $5$. The density network has width $32$ and uses all observations for $2{,}000$ epochs. Other networks have width $\min\{128+32(d-1),256\}$. Epoch limits are $2{,}500$ for \formalchange{Experiment~2}, $8{,}000$ for supervised and low-dimensional semi-supervised logistic regression, $4{,}000$ for high-dimensional semi-supervised learning and $5{,}000$ for variable ranking.

\par \formalchange{When $m>2{,}000$, the logistic and median regression networks use $2{,}000$ randomly sampled penalty inputs per update, except for the illustration in \cref{fig:gradfield}. Experiment~2 monitors the full objective at every epoch for $m\le 2{,}000$ and at epoch $1$, every $50$ epochs and the final scheduled epoch otherwise.}

\paragraph{Evaluation.}
We average squared function errors and squared Euclidean gradient errors over $10{,}000$ independent uniform test points. For density estimation we weight each error by $g_*(X)$ to estimate the squared $L^2(\mu_X)$ errors. \accuracychange{\wordedit{\Cref{table:accuracy} compares NP and WP at the largest training size in Experiments~1 and~2 and in the supervised part of Experiment~3.}}
\end{exprevision}

\begin{table}[!htbp]
\centering
\accuracyink
\caption{Median squared errors at the largest training size: $10{,}000$ for density and quantile regression and $45{,}000$ for logistic regression. Wins count pairs with smaller WP error.}
\label{table:accuracy}
\small
\setlength{\tabcolsep}{5pt}
\begin{tabular}{@{}lcrrrrrr@{}}
\toprule
 & & \multicolumn{3}{c}{Function} & \multicolumn{3}{c}{Gradient}\\
\cmidrule(lr){3-5}\cmidrule(l){6-8}
Task & $(d,\varsigma)$ & NP & WP & Wins & NP & WP & Wins \\
\midrule
Density & $(3,2)$ & $0.0578$ & $0.0256$ & $20/20$ & $57.7$ & $14.1$ & $20/20$ \\
\addlinespace[3pt]
Quantile & $(1,2)$ & $0.000213$ & $0.000166$ & $3/10$ & $0.09$ & $0.091$ & $7/10$ \\
 & $(1,3)$ & $0.000203$ & $0.000145$ & $7/10$ & $0.115$ & $0.0904$ & $9/10$ \\
 & $(2,2)$ & $0.000983$ & $0.000762$ & $9/10$ & $0.457$ & $0.312$ & $10/10$ \\
 & $(2,3)$ & $0.00127$ & $0.0012$ & $5/10$ & $0.62$ & $0.556$ & $5/10$ \\
\addlinespace[3pt]
Logistic & $(1,2)$ & $0.00174$ & $0.00148$ & $8/20$ & $0.778$ & $0.588$ & $16/20$ \\
 & $(1,3)$ & $0.00245$ & $0.00239$ & $14/20$ & $1.32$ & $0.832$ & $13/20$ \\
 & $(2,2)$ & $0.00655$ & $0.00595$ & $14/20$ & $2.28$ & $1.52$ & $18/20$ \\
 & $(2,3)$ & $0.00825$ & $0.00657$ & $15/20$ & $2.91$ & $2.17$ & $17/20$ \\
 & $(3,2)$ & $0.0265$ & $0.0228$ & $15/20$ & $14.4$ & $7.27$ & $19/20$ \\
 & $(3,3)$ & $0.0293$ & $0.0204$ & $15/20$ & $15$ & $7.86$ & $19/20$ \\
\bottomrule
\end{tabular}
\end{table}
\FloatBarrier

\clearpage
\subsection{Test functions and numerical checks}\label{app:design}
\begin{exprevision}
\paragraph{Density.}
We use a nonseparable target on $[0,1]^d$,
\[
g_*(\vx)=Z^{-1}\left[
1-\frac{0.2}{d}\sum_{k=1}^d\cos(4\pi x_k)
+0.1\prod_{k=1}^d\cos(2\pi x_k)
+0.25\left|\frac1{\sqrt d}\sum_{k=1}^d\cos(\pi x_k)\right|^{\varsigma+1/2}
\right].
\]
\densityreview{We approximate the normalizing constant $Z$ using a fixed Sobol rule.} The target is positive, has zero normal derivative on the boundary and is $C^{\varsigma}$ but not $C^{\varsigma+1}$ across its interior ridge. The factor $d^{-1/2}$ keeps the ridge argument on a comparable scale across dimensions.

\par In \cref{fig:density}, we set $h_\theta(x)=10^{-3}+\log(1+\exp(f_\theta(2x-1)))$ and divide by the mean of $h_\theta$ on $32{,}768$ fixed scrambled Sobol points. The likelihood and penalty use the same normalized output. Its denominator is differentiated with respect to all network parameters. We evaluate the final iterate without imposing the polynomial constraints of \cref{eq:polynomial:density:class}.

\par We check the fitted mass without renormalizing, using two independent scrambled Sobol rules of $131{,}072$ points each. We also inspect the gradient norm on these points and a $65\times65$ grid on each face. Across the $100$ pairs, the largest observed mass deviations are $4.66\%$ for NP and $0.044\%$ for WP. The most extreme NP fit at $n=1{,}000$ reaches a gradient norm above $135{,}000$ on the interior probes. \wordedit{We include this run and report the largest values observed on the probes rather than global bounds.}

\par \densityreview{At $n=10{,}000$, the median squared error falls from $0.0578$ to $0.0256$ for the density and from $57.7$ to $14.1$ for its gradient when we add the penalty. The median maximum gradient norm on the interior probes is $325$ for NP, $38.0$ for WP and $2.67$ for the true density. Thus WP reduces but does not eliminate the spikes.}

\paragraph{Conditional median.}
With $X$ uniform on the unit cube, we set $Y=g_*(X)+\varepsilon$, where $\varepsilon\sim0.3t_2$ independently of $X$. Write $\phi_\varsigma(x)=\sin^2(\pi x)|x-0.5|^{\varsigma+1/2}$. The conditional median is
\[
g_*(\vx)=
\begin{cases}
\cos(2\pi x_1)+\phi_\varsigma(x_1),&d=1,\\
\cos(2\pi x_1)+0.5\cos(2\pi x_2)+\phi_\varsigma(x_1),&d=2.
\end{cases}
\]

\par \quantilechange{The noise density is bounded above and away from zero near its median, so both growth conditions hold. On each sample we fit two penalized median regressions in a polynomial basis. \wordedit{We set $N=\lceil1.5n^b\rceil$ and $\beta_{\rm code}=0.001n^{-a}$. The two exponent pairs $(b,a)$ come from \cref{corollary:rate:quantile,corollary:rate:quantile:fast}, respectively:}}
\[
 (b,a)=\left(\frac1{d+\varsigma},\frac{\varsigma}{2(d+\varsigma)}\right)
 \quad\text{and}\quad
 (b,a)=\left(\frac1{d+2\varsigma},\frac{\varsigma}{d+2\varsigma}\right).
\]
\quantilechange{We solve both problems by quadratic programming in a shifted Legendre basis, with coefficient bounds ensuring $|g|\le12$ and $|D_jg|\le500$. All $400$ objective values were within $1.5\times10^{-8}$ of a dual lower bound for the problem without these bounds.}

\par \accuracychange{The second rule reduces both the polynomial degree and the penalty coefficient. It gives smaller errors for both the conditional median and its gradient in $184$ of $200$ paired fits. \Cref{table:quantile:sieves} reports the errors at $n=10{,}000$.}
\end{exprevision}

\begin{table}[!htbp]
\centering
\accuracyink
\caption{Penalized polynomial median regression. Each entry is the mean squared error over $10$ runs at $n=10{,}000$. The columns identify the corollary used to choose the degree and penalty coefficient.}
\label{table:quantile:sieves}
\small
\setlength{\tabcolsep}{7pt}
\begin{tabular}{@{}crrrr@{}}
\toprule
& \multicolumn{2}{c}{Function} & \multicolumn{2}{c}{Gradient}\\
\cmidrule(lr){2-3}\cmidrule(l){4-5}
$(d,\varsigma)$ & Cor.~\ref{corollary:rate:quantile} & Cor.~\ref{corollary:rate:quantile:fast} & Cor.~\ref{corollary:rate:quantile} & Cor.~\ref{corollary:rate:quantile:fast} \\
\midrule
$(1,2)$ & $0.0003903$ & $0.0002297$ & $0.8637$ & $0.2564$ \\
$(1,3)$ & $0.0002543$ & $0.0001205$ & $0.2965$ & $0.02298$ \\
$(2,2)$ & $0.001666$ & $0.0006210$ & $1.850$ & $0.2815$ \\
$(2,3)$ & $0.001051$ & $0.0008274$ & $0.9110$ & $0.5020$ \\
\bottomrule
\end{tabular}
\end{table}
\FloatBarrier

\begin{exprevision}

\paragraph{Logistic regression.}
We sample $X$ uniformly and $Y=2\Ber(\sigmoid(g_*(X)))-1$. For $d=1,2,3$ we use
\[
g_*(\vx)=g_{\mathrm{base}}(\vx)+2\phi_\varsigma(x_1),
\]
where the bases in dimensions one, two, and three are, respectively,
\[
2\cos(2\pi x_1),\qquad
1.5\cos(2\pi x_1)+\cos(2\pi x_2),\qquad
1.5\cos(2\pi x_1)+\cos(2\pi x_2)+0.8\cos(4\pi x_3).
\]
\wordedit{The additive median and log-odds functions satisfy the Neumann condition. The bump has integer smoothness $\varsigma$ with an additional half-order of H\"older regularity.}

\par \formalchange{For \cref{fig:logistic}, $n=4{,}500,9{,}000,18{,}000,45{,}000$ and $m=n$. Each fit uses all training labels per update and runs for $8{,}000$ epochs. We compare $161$ pre-update checkpoints (epoch $1$ and every $50$ epochs). The primary rule minimizes unpenalized validation loss; the alternative minimizes the full training objective, including the penalty for WP. We break ties in favor of the earlier checkpoint. The illustration in \cref{fig:gradfield} uses a separate split (seed $225042$; $4{,}500$ training and $500$ validation observations) with all training covariates in each WP update.}
\end{exprevision}

\subsection{\rankingchange{Variable ranking in median regression}}\label{app:ranking}
\begin{exprevision}\formalink
With $X$ uniform on $[0,1]^{20}$, let $Y=g_*(X)+\varepsilon$, where $\varepsilon\sim N(0,0.5^2)$ is independent of $X$. \rankingchange{For $j=1,\ldots,4$, set $a_j=\sqrt{2}\cos(\pi x_j)$ and $b_j=\sqrt{2}\cos(2\pi x_j)$. Use the cyclic convention $b_5:=b_1$ and let $V=19/24$.} The conditional medians are
\[
 g_{\rm four}(\vx)=\sqrt V\,a_1a_2a_3a_4,\qquad
 g_{\rm overlap}(\vx)=\sqrt{V/4}\sum_{j=1}^4 a_j b_{j+1}.
\]
Both have variance $V$, satisfy the Neumann boundary condition and have no main effects: $\bbE[g_*(X)\mid X_k]=0$ for every $k$. Matching the signal variances does not match the derivative energies.

\par A separate ten-seed pilot informed the choice of coefficient and the primary comparison. We fixed $\beta_{\rm code}=0.01\,200^{-2/24}\simeq0.00643$ for WP at all three label counts and used $50$ new seeds. Within a seed, we reuse the input pool, noise, initialization and test inputs across settings. We minimize the empirical check loss at $\tau=1/2$ plus the penalty, retaining the best training objective for each method with patience $1{,}500$ epochs. Neither the active set nor the true derivatives enter training.

\par \wordedit{For the four-way interaction at $n=1{,}000$, the median estimated energy $\sum_{k=1}^4\mathrm{EMS}_k$ across WP fits is $3.78$, compared with the population value $4V\pi^2\simeq31.25$.}

\par As a secondary measure, following \citet[Example~2]{ding2024semi}, we select scores strictly above the empirical $75$th percentile and compute $\mathrm{SE}=(\mathrm{FP}/16+\mathrm{FN}/4)/2$, with false positive and false negative counts $\mathrm{FP}$ and $\mathrm{FN}$. All fits have distinct scores. The rule therefore selects five variables and the minimum SE is $1/32$, even with a perfect ranking.
\end{exprevision}

\begin{table}[!htbp]
\centering
\formalink
\caption{Secondary measures for the same $50$ pairs per setting as in \cref{table:selection:recovery}. RMSE is computed against the noise-free conditional median.}
\label{table:selection:supp}
\begin{tabular}{@{}lr@{\hspace{1.8em}}rr@{\hspace{1.8em}}rr@{}}
\toprule
& & \multicolumn{2}{c}{Mean SE} & \multicolumn{2}{c}{Median RMSE}\\
\cmidrule(lr){3-4}\cmidrule(lr){5-6}
Target & Labels & NP & WP & NP & WP\\
\midrule
Four-way & $200$ & $0.34063$ & $0.26250$ & $1.182$ & $0.921$\\
 & $1{,}000$ & $0.12188$ & $0.03125$ & $1.406$ & $0.926$\\
 & $2{,}000$ & $0.04063$ & $0.03125$ & $1.272$ & $0.798$\\
\addlinespace
Overlapping pairs & $200$ & $0.39375$ & $0.27813$ & $1.226$ & $0.919$\\
 & $1{,}000$ & $0.04063$ & $0.03125$ & $1.209$ & $0.878$\\
 & $2{,}000$ & $0.03125$ & $0.03125$ & $0.926$ & $0.791$\\
\bottomrule
\end{tabular}
\end{table}
\FloatBarrier

\subsection{Constrained polynomial density fits}\label{app:polyden}
\begin{exprevision}
For comparison, we fit the density directly in a polynomial basis with $d=1,2,3$ and $\varsigma=2,3$ instead of training hidden layers. Both methods impose the same constraints. With $B_{j,K}(t)=\binom Kj t^j(1-t)^{K-j}$, write
\[
 g_c(x)=\sum_{\alpha\in\{0,\ldots,K\}^d} c_\alpha
              \prod_{j=1}^d B_{\alpha_j,K}(x_j).
\]
We require
\[
 \frac{\sum_\alpha c_\alpha}{(K+1)^d}=1,\qquad
 \tfrac14\le c_\alpha\le4,\qquad
 K|c_{\alpha+e_j}-c_\alpha|\le8
\]
for all adjacent indices, where $e_j$ is the $j$th coordinate vector. Each basis product integrates to $(K+1)^{-d}$. Values of $g_c$ are convex combinations of the coefficients, and $D_jg_c$ is a convex combination of the scaled differences. Thus the integral is one, $1/4\le g_c\le4$ and $|D_jg_c|\le8$ everywhere, including between observations.

\par We take $K=\lceil 2n^{1/(d+2\varsigma)}\rceil$, reducing it if necessary until $D_{dK}\le n$. The total degree is at most $dK$. These coefficient constraints define a subset of the density sieve; the approximation rate for the full class need not carry over. NP and WP solve \cref{eq:rerm:density} over this same subset by constrained Newton steps, using all $n$ observations and no numerical integration in fitting. Across $1{,}200$ fits the largest mass discrepancy was below $3\times10^{-15}$ and the computed objective gaps were below $10^{-6}$.
\end{exprevision}

\begin{figure}[!htbp]
\centering
\includegraphics[width=\textwidth]{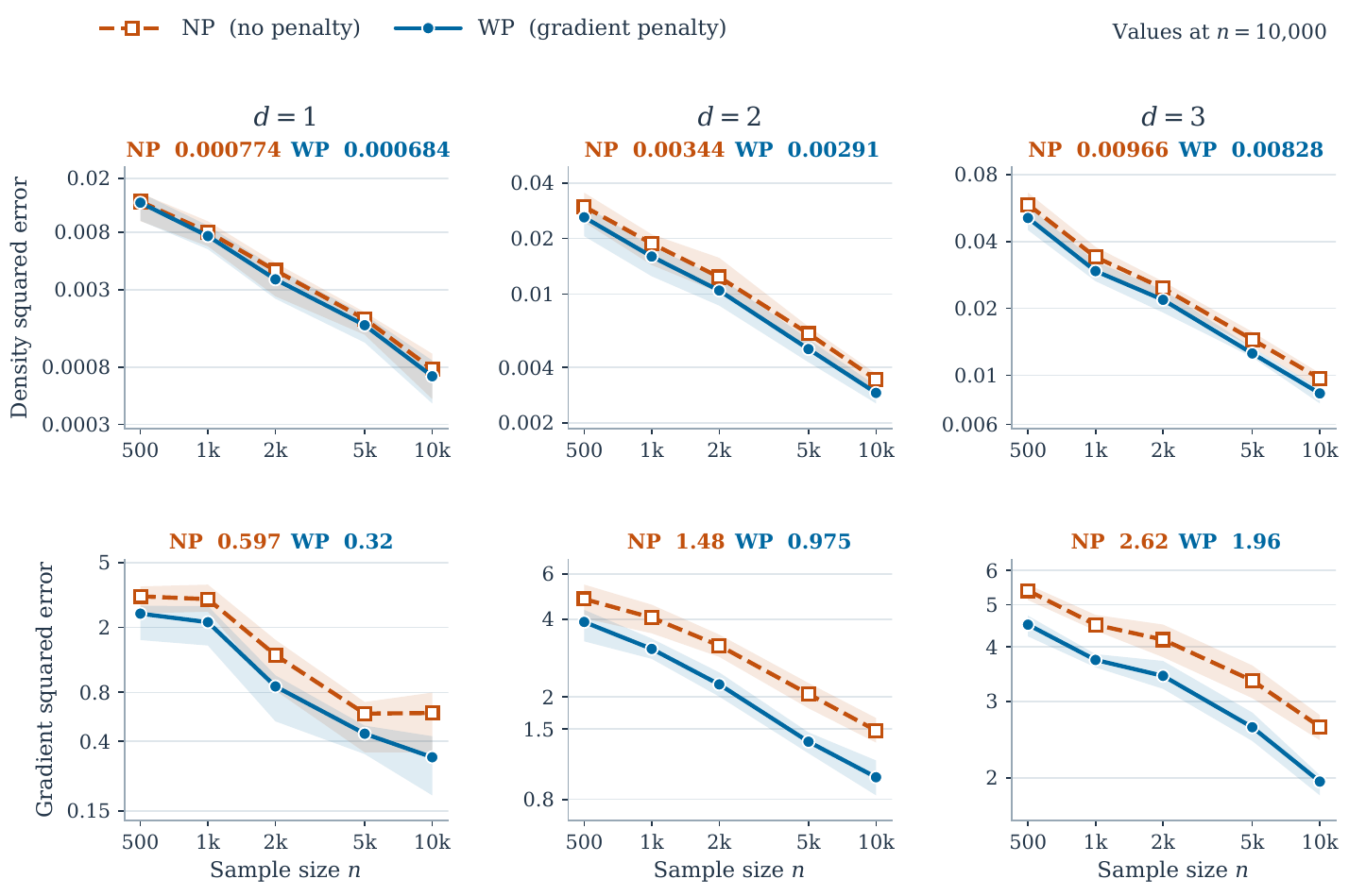}
\caption{\accuracychange{Constrained polynomial densities, $\varsigma=2$. Curves show mean density-weighted squared errors over $20$ paired runs. Bands show the interquartile range.}}
\label{fig:polyden}
\end{figure}

\begin{table}[!htbp]
\centering
\caption{\expchange{Density estimation at $n=10{,}000$. Entries are mean density-weighted squared errors over $20$ paired runs. NP and WP share the same density and derivative bounds; only WP includes the gradient penalty.}}
\label{table:density:paired}
\expteal
\begin{tabular}{@{}crrrr@{}}
\toprule
& \multicolumn{2}{c}{Function} & \multicolumn{2}{c}{Gradient} \\
$(d,\varsigma)$ & NP & WP & NP & WP \\
\midrule
$(1,2)$ & 0.00077 & 0.00068 & 0.597 & 0.320 \\
$(1,3)$ & 0.00361 & 0.00352 & 1.566 & 1.302 \\
$(2,2)$ & 0.00344 & 0.00291 & 1.481 & 0.975 \\
$(2,3)$ & 0.00396 & 0.00365 & 1.447 & 1.139 \\
$(3,2)$ & 0.00966 & 0.00828 & 2.621 & 1.960 \\
$(3,3)$ & 0.00879 & 0.00795 & 2.385 & 1.981 \\
\bottomrule
\end{tabular}
\end{table}
\FloatBarrier
\begin{exprevision}
\par At $n=10{,}000$, WP has lower function error in $111$ of $120$ pairs and lower gradient error in all $120$ (\cref{table:density:paired}). The largest remaining mean gradient errors occur in three dimensions. For example, at $(d,\varsigma)=(3,2)$, penalization reduces the mean gradient error from $2.62$ to $1.96$ at this sample size.
\end{exprevision}

\subsection{Additional covariates in logistic regression}\label{app:ssl}
\begin{exprevision}\formalink
For \cref{fig:ssl}, we fix the $200$ labeled observations, initialization and test inputs within each run and use nested penalty samples of size $m=200,500,1{,}000,2{,}000,5{,}000,10{,}000,50{,}000$. \wordedit{For each $m$, the fits with $c_\beta=0.001$ and $c_\beta=0.002$ use the same penalty subsamples.} We evaluate the network after the final update at epoch $8{,}000$.

\par We chose $c_\beta=0.002$ in a separate one-dimensional pilot by averaging validation logistic loss across six seeds and $m=200,500,2{,}000$. We considered $0.0005$, $0.001$, $0.002$ and $0.004$ and retained the same choice in two dimensions. With $c_\beta=0.002$, increasing $m$ from $200$ to $50{,}000$ reduces log-odds and gradient errors in $14$ and $15$ of $20$ runs in one dimension and in $19$ runs each in two dimensions.
\end{exprevision}

\begin{table}[!htbp]
\centering
\formalink
\caption{Median errors over the same $20$ runs per dimension at the two endpoints of \cref{fig:ssl}. The smaller coefficient is the supervised default.}
\label{table:ssl:coefficients}
\begin{tabular}{@{}cc@{\hspace{1.8em}}rr@{\hspace{1.8em}}rr@{}}
\toprule
& & \multicolumn{2}{c}{Log-odds error} & \multicolumn{2}{c}{Gradient error}\\
\cmidrule(lr){3-4}\cmidrule(lr){5-6}
$d$ & $c_\beta$ & $m=200$ & $50{,}000$ & $m=200$ & $50{,}000$\\
\midrule
$1$ & $0.001$ & $0.200$ & $0.173$ & $58.86$ & $39.51$\\
    & $0.002$ & $0.171$ & $0.142$ & $24.00$ & $19.31$\\
$2$ & $0.001$ & $1.616$ & $0.853$ & $1{,}078.58$ & $262.69$\\
    & $0.002$ & $1.180$ & $0.506$ & $552.61$ & $116.10$\\
\bottomrule
\end{tabular}
\end{table}
\FloatBarrier

\begin{figure}[!htbp]
\centering
\includegraphics[width=\textwidth]{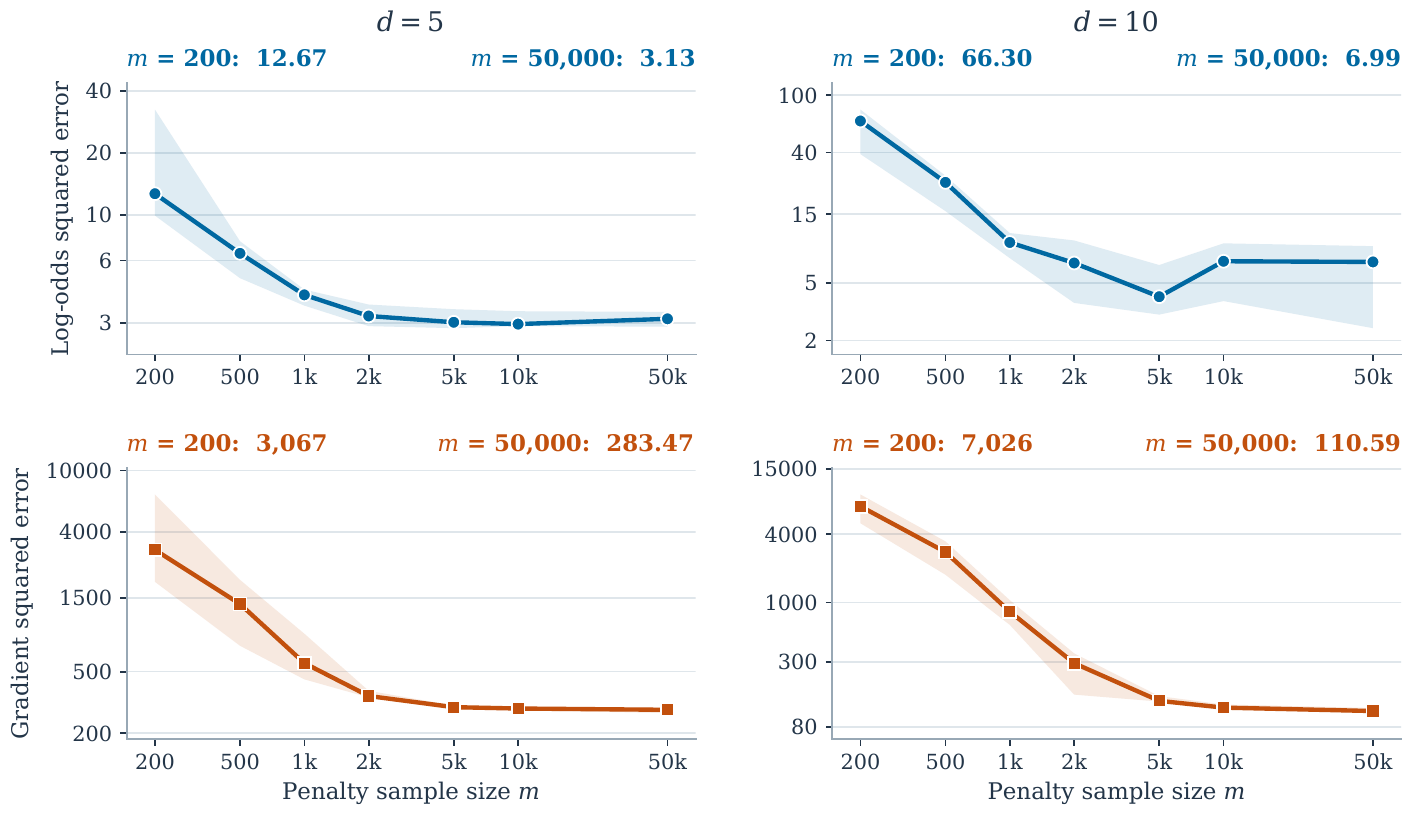}
\caption{\accuracychange{Semi-supervised logistic regression with $200$ labels. Medians and interquartile ranges use $8$ paired runs per dimension.}}
\label{fig:ssl:highdim}
\end{figure}

\begin{exprevision}
\formalchange{The separate $d=5,10$ experiment uses $n=200$, $c_\beta=0.001$ and the best full training objective over $4{,}000$ epochs, monitored as in Experiment~2. It changes both the target and training protocol, so it does not isolate the effect of dimension.} For $\varsigma=2$ the log-odds function is
\[
g_*(\vx)=\sum_{k=1}^{d}0.7^{k-1}\cos(2\pi x_k)+2\phi_2(x_1).
\]
\accuracychange{All eight runs in each dimension have lower log-odds and gradient errors at $m=50{,}000$ than at $m=200$ (\cref{fig:ssl:highdim}). The smallest median log-odds error occurs earlier, at $m=10{,}000$ for $d=5$ and $m=5{,}000$ for $d=10$.}
\end{exprevision}

\FloatBarrier

\par \accuracychange{For comparison, we fit a degree-five polynomial logit in $d=2$ with $c_\beta=0.001$ and all $m$ penalty inputs. At $n=200$, increasing $m$ from $200$ to $50{,}000$ lowers mean gradient error from $47.68$ to $43.48$ ($11$ of $20$ nested designs improve). \wordedit{At fixed $m=50{,}000$, we increase $n$ from $200$ to $2{,}000$ and rescale $\beta$. Gradient error falls in all $20$ paired runs, with the mean decreasing from $43.48$ to $8.07$.}}

\subsection{Sensitivity to the regularization parameter}\label{section:numerical:beta}
\begin{exprevision}
\par \accuracychange{For logistic regression at $(d,\varsigma)=(1,2)$, we vary $\beta$ at $n_0=2{,}000$ and separately compare three schedules:}
\[
\beta_p(n)=\beta_0(n/n_0)^p,\qquad \beta_0=0.001n_0^{-0.4}.
\]
\accuracychange{Gradual decay, constant and rapid decay use $p=-0.4,0,-1$, respectively. Within each experiment, fits at a given sample size share the data, initialization, training seed and test points in each run.}
\end{exprevision}

\begin{figure}[!htbp]
\centering
\includegraphics[width=\textwidth]{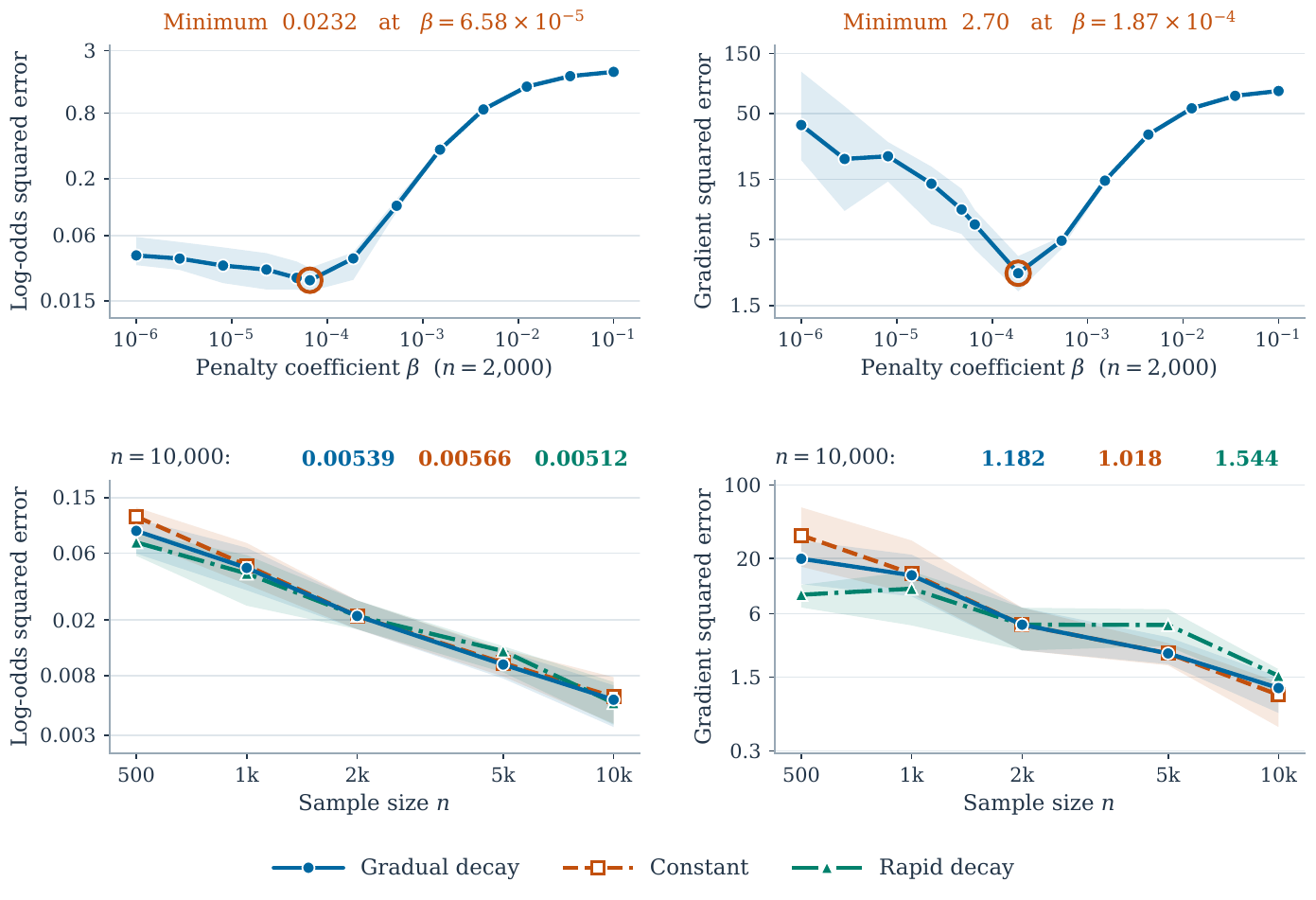}
\caption{\accuracychange{Logistic regression: median squared errors over $20$ paired runs with pointwise $95\%$ bootstrap intervals. Rings mark the smallest medians on the grid.}}
\label{fig:beta}
\end{figure}
\FloatBarrier

\begin{exprevision}
\par \accuracychange{The median log-odds error is lowest at $\beta=6.58\times10^{-5}$ (\cref{fig:beta}). Increasing $\beta$ to $1.87\times10^{-4}$ minimizes the median gradient error on the grid ($2.70$) but raises the log-odds error from $0.0232$ to $0.0368$.}

\par \accuracychange{Rapid decay gives the lowest median gradient error at $n=500$ and $1{,}000$. At $n=10{,}000$, the constant coefficient gives the lowest median gradient error ($1.018$) and rapid decay the lowest median log-odds error ($0.00512$).}
\end{exprevision}

\end{document}